\documentclass[11pt,A4Paper]{article}
\usepackage{fullpage}
\usepackage{hyperref}
\hypersetup{colorlinks=true, linkcolor=blue, citecolor=blue}
\usepackage{graphicx}
\usepackage[labelsep=period]{caption}
\usepackage[utf8]{inputenc}
\usepackage{amsmath}
\usepackage{amsfonts}
\usepackage{gensymb}
\usepackage{authblk}
\usepackage{rotating}
\usepackage{xcolor}
\usepackage{ulem}
\usepackage{import}
\usepackage{svg}

\def\Xint#1{\mathchoice
   {\XXint\displaystyle\textstyle{#1}}%
   {\XXint\textstyle\scriptstyle{#1}}%
   {\XXint\scriptstyle\scriptscriptstyle{#1}}%
   {\XXint\scriptscriptstyle\scriptscriptstyle{#1}}%
   \!\int}
\def\XXint#1#2#3{{\setbox0=\hbox{$#1{#2#3}{\int}$}
     \vcenter{\hbox{$#2#3$}}\kern-.5\wd0}}

\def\dashint{\Xint-}

\newcommand{\no}{\noindent}
\newcommand{\la}[1]{\label{#1}}

\newcommand{\beq}{\begin{equation}}
\newcommand{\eeq}{\end{equation}}
\newcommand{\csch}{\text{csch}}
\newcommand{\sign}{\text{sign}}

\newcommand{\violet}[1]{\textcolor{violet}{#1}} 
\newcommand{\blue}[1]{\textcolor{blue}{#1}}     

\title{Instabilities of Finite-Depth Stokes Waves}
\author[1]{\Large Eleanor Byrnes\thanks{Corresponding author}}
\author[2]{\Large Bernard Deconinck}
\author[3]{\Large Sergey Dyachenko}
\author[4]{\Large Anastassiya Semenova}
\affil[$$]{\textit{\small \centerline{$^{1,2}$ Department of Applied Mathematics, University of Washington, Seattle, WA 98195-3925}
\small \newline \centerline{$^3$ Department of Mathematics, State University of New York, Buffalo, NY, 14260-1660} 
\small \newline \centerline{$^4$ Department of Applied Mathematics, Rochester Institute of Technology, Rochester, NY, 14624}}}
\affil[$$]{\textit{\small $^1$elbyrnes@uw.edu, $^2$deconinc@uw.edu, $^3$sergeydy@buffalo.edu,
$^4$axssma@rit.edu}}

\date{\today}
\begin{document}

\maketitle

\begin{abstract}

We study the stability of nonlinear periodic traveling waves on {the} surface of an ideal fluid with flat bottom. The steepness of these so-called Stokes waves ranges from almost zero to almost maximal, {\it i.e.}, the Stokes waves that are close to the limiting wave that has a 120$\degree$ corner at the crest. The stability of such $2\pi$-periodic waves with respect to subharmonic perturbations is studied and results are presented as case studies in water of dimensionless depths $d=10$, $d=1.5$, $d = 1.0$, and $d=0.5$. 

\end{abstract}

\section{Introduction}\label{sec:Introduction}

    The two-dimensional Euler water wave problem relates the surface elevation $\eta(x,t)$ and velocity potential $\phi(x,y,t)$ of a two-dimensional incompressible, inviscid, and irrotational fluid of undisturbed depth $d$ evolving under the effects of gravity $g$. The behavior of $\eta$ and $\phi$ is governed by the system 

    \begin{eqnarray}
\nabla^2\phi=0,&& ~~~~-d<y<\eta(x,t),\label{eq:Laplace}\\
\phi_y=0, && ~~~~ y=-d,\label{eq:noPenetration}\\
\eta_t+\phi_x\eta_x=\phi_y, && ~~~~y=\eta(x,t),\label{eq:KinematicEuler}\\
\phi_t+\frac{1}{2}\left(\phi_x^2+\phi_y^2\right)+g\eta=
0, && ~~~~y=\eta(x,t).\label{eq:dynamicEuler}
\end{eqnarray}

    \no Despite the simple physical assumptions leading to \eqref{eq:Laplace}-\eqref{eq:dynamicEuler}, this system is a complicated free-boundary value problem where the nonlinear kinematic and dynamic boundary conditions \eqref{eq:KinematicEuler}-\eqref{eq:dynamicEuler} are posed on the time-dependent free boundary. For this reason, many reformulations of the problem have been developed. 
    In this paper, we use the conformal mapping reformulation \cite{aghaev2027,zakharov1996dynamics}  of the Euler water wave problem, which relates the system \eqref{eq:Laplace}-\eqref{eq:dynamicEuler} to a pair of implicit, non-local equations, given below, that describe the evolution of the surface variables $\eta(x,t)$ and $\phi(x,\eta(x,t),t)$. 
    In this formulation, the Bernoulli constant is non-zero, see~\cite{vasan2013bernoulli} for a discussion on the Bernoulli constant in Eqn.~\eqref{eq:dynamicEuler}. 
    We use this formulation to study the spectral stability of periodic traveling surface water waves of permanent form, hereafter called Stokes waves. This is a rich problem with a long history, which we now proceed to review.

    \subsection{Stokes Waves of Small Amplitude} \label{sec:SmallAmplitude}

    In 1843, Stokes studied the waves that now bear his name using a formal cosine expansion~\cite{stokes1847theory}. The existence of such waves was proven by both Nekrasov~\cite{nekrasov1921waves} and Levi-Civita~\cite{levi1925determination} in infinite depth. Struik~\cite{struik1926determination} later generalized these results to water of finite depth. Several decades later, Benjamin and Feir observed the modulational instability of the Stokes waves now named for them in~\cite{benjamin1967instability}.  Following formal calculations by Benjamin~\cite{benjamin1967disintegration} and Whitham \cite{whitham1967non}, which demonstrated that asymptotically small waves in non-dimensionalized depth $d > 1.363...$ were susceptible to this instability (see also Zakharov's classic work~\cite{zakharov1968stability}),  the existence of this instability for small-amplitude waves was proven for a finite-depth fluid by Bridges and Mielke in 1995 \cite{bridges1995proof}, and for finite and infinite depth by Nguyen and Strauss in 2023 \cite{nguyen2023proof}. Both \cite{bridges1995proof} and \cite{nguyen2023proof} demonstrate the existence of a cross of eigenvalues centered at the origin in the spectral problem obtained by linearizing the water wave problem about the Stokes wave. The corresponding eigenfunctions are either quasiperiodic or have a period many times greater than that of the underlying Stokes wave. Perturbations of a wavelength that is an integer multiple of the Stokes wave wave length are known as subharmonic perturbations. 
    
    It was not until the numerical work of Deconinck and Oliveras in 2011 \cite{deconinck2011instability} that {the} Benjamin-Feir {(BF)} cross at the origin was observed to be part of a figure-eight curve. They also discovered the existence of localized isole of instabilities along the imaginary axis, which they referred to as high-frequency instabilities. These instabilities have been studied extensively in their own right \cite{berti2025higher,creedon2022high}, but throughout the rest of this paper we focus our attention to those components of the stability spectrum which emerge or split from the origin. Creedon and Deconinck \cite{creedon2023BF} provided a high-order asymptotic approximation of these curves in 2023, as did Hur and Yang in finite depth, using a rigorous Evans function approach \cite{hur2023unstable}. Contemporaneously, Berti \textit{et al} produced rigorous proofs of the presence of the BF instability figure eight (in finite and infinite depth) and the high-frequency isole (in finite depth) in the spectrum \cite{berti2025higher,berti2022deep,berti2023shallow,berti2023critical}. 

    \subsection{Stokes Waves of Large Amplitude}
    \label{sec:LargeAmplitude}

When studying traveling wave solutions of (\ref{eq:Laplace}-\ref{eq:dynamicEuler}), Stokes \cite{stokes1847theory,stokes1880supplement} conjectured that there exists a wave of maximum amplitude or steepness $\mathcal{S}$ (defined here as amplitude divided by the period $2\pi$) that has a 120$\degree$ corner at its crest. This was further studied by Nekrasov in 1921 \cite{nekrasov1921waves},  Krasovskii in 1962 \cite{krasovskii1962theory}, and Keady and Norbury in 1978 \cite{keady_norbury_1978}. Toland \cite{toland1978existence} improved upon the works of these authors, proving the existence of a steepest wave in 1978, also proven independently by Plotnikov~\cite{plotnikov1982proof,plotnikov2002proof} in 1982. That same year, the 120$\degree$-conjecture was proven by Amick \textit{et al} \cite{amick1982stokes}. Asymptotic and numerical evidence has been presented in both infinite \cite{longuet1977theory,longuet1978theory,Dyachenko2023Almost} and finite \cite{aghaev2027,byrnes2025stokes} depth that the speed and Hamiltonian oscillate an infinite number of times as the steepness of the wave is increased and the limiting wave is approached.
    
Compared to small amplitude, results on the stability of high-steepness (i.e., high-amplitude) Stokes waves are more limited. Instabilities corresponding to co-periodic perturbations of Stokes waves (that is, perturbations of the same wave length as the Stokes wave) in {infinitely} deep water were studied by Longuet-Higgins, both numerically \cite{longuet1978instabilities,longuet1986bifurcation} and asymptotically \cite{longuet1984stability}, and numerically by both Tanaka \cite{tanaka1983stability,tanaka1985stability} and {Murashige and Choi \cite{choi2020}}. A heuristic explanation for their observations was provided by Saffman \cite{saffman1985superharmonic}. Shortly after, Saffman and Zufiria \cite{zufiria1986superharmonic} extended the results of \cite{saffman1985superharmonic} to finite depth. Recently, Dyachenko and Pelinovsky \cite{dyachenkoBifurc} {provided normal forms describing the birth of these co-periodic eigenvalues from the origin of the complex plane, in infinite depth. Numerical results have demonstrated that the real eigenvalue born at the first extremizer of the Hamiltonian becomes unbounded as the steepest wave is approached~\cite{korotkevich2023superharmonic,longuet1997crest}.}

    Even less is known about the subharmonic instabilities of high-steepness Stokes waves.    
    Recently, infinite-depth instability results have begun to emerge. Using a new numerical method \cite{dyachenko2023canonical}, the full spectrum in a neighborhood of the origin, including subharmonic and quasiperiodic perturbations was examined~\cite{dyachenko2023quasiperiodic}. It was found that for sufficiently high steepness, the BF figure eight splits from the origin into two components centered on the imaginary axis, before an oval of unstable eigenvalues emerges from the origin. This oval merges with the split-off remnants of the BF figure eight and deforms to a figure infinity, centered at the origin~\cite{deconinck2023instability}. This figure infinity then separates into two components, which travel along the real axis. The emergence of the figure infinity is connected with the birth of the real, superharmonic instabilities discussed in \cite{dyachenkoBifurc,longuet1997crest,longuet1978instabilities,longuet1984stability,saffman1985superharmonic,tanaka1983stability,tanaka1985stability,zufiria1986superharmonic}. It is also indicated in \cite{deconinck2024Recurrence} that for infinite depth, this entire process recurs between each extremizer of the speed. It is conjectured that this recurrence repeats ad infinitum. Recent work \cite{dyachenko2026recurrent} extends \cite{dyachenkoBifurc} to provide normal forms describing each of these bifurcations in the spectrum near the origin. Specifically, these normal forms provide first-order polynomial relationships between the speed of the stokes wave, the eigenvalue, and its Floquet exponent near each bifurcation point in the spectrum. The bifurcations discussed in \cite{dyachenko2026recurrent} correspond to the Bifurcations (A-D) discussed in Section \ref{sec:Benjamin-Feir in Deep Water}.
    
    In this article, we extend the methods of \cite{dyachenko2023quasiperiodic} to the finite-depth case and generalize the results of \cite{deconinck2023instability,deconinck2024Recurrence}. In Section \ref{sec:Numerical Method}, we introduce and verify our numerical method. Sections \ref{sec:Benjamin-Feir in Deep Water} and \ref{sec:Benjamin-Feir in Moderate Depths} present two case studies of the evolution of the BF instability in fluids of depth 10 and depth 1.5 respectively. Section \ref{sec:Shallow Water} discusses the behavior of the subharmonic instabilities nearest to the origin in fluid more shallow than the critical BF depth $kd = 1.363...$.

\vspace*{0.1in}

   \noindent  {\bf Remarks.} 
   
   \begin{itemize}
   
   \item An important realization of our work is that the threshold $kd=1.363\ldots$ that distinguishes deep and shallow water for small-amplitude waves is less relevant for steep waves. 
   This cutoff refers to a comparison of wave length and depth. For steep waves, the steepness or amplitude provides an additional scale.  Therefore, we prefer to refer to water of small or large depth. 
   Indeed, we find in Section \ref{sec:Shallow Water} that the BF instability occurs before the first extremizer of the speed in each depth $d$ investigated. Further, there are smooth transitions between the various bifurcations observed in the spectrum as depth $d$ decreases, as shown in Section \ref{sec:Benjamin-Feir in Deep Water}. For this reason, we try to avoid the terminology ``deep" and ``shallow" water. 
   
   \item In what follows, all waves studied have period $2\pi$, so that the dimensionless depth $kd=d$. 

\end{itemize}

\section{Numerical Method} \label{sec:Numerical Method}

We use the conformal mapping reformulation of the Euler water wave problem \cite{aghaev2027,byrnes2025stokes,dyachenko1996analytical,dyachenko2016branch,semenova2024Steady,tanveer1991singularities,zakharov1968stability,zakharov1996dynamics}. This reformulation consists of a pair of implicit, non-local partial differential equations that relate a parameterization of the free surface $(x,\eta(x,t))=(x(u,t),y(u,t))$ and the velocity potential at the free surface $\psi(u,t)=\phi(x(u,t),y(u,t),t)$. The parameter $u$ is the coordinate of a conformal variable $w=u+iv$ along the real axis, and $z(w)=x(w)+iy(w)$ is a conformal mapping from a rectangular domain of height $h$ to the fluid domain of depth $d$. 

By defining $\psi \to \psi + \int B dt$ via the gauge invariance of the potential function with $B=B(t)$ being the Bernoulli constant, the system~\eqref{eq:Laplace}-\eqref{eq:dynamicEuler} in conformal variables yields

\begin{align}
y_t x_u -y_u x_t &=-\hat R \psi_u, \label{eq:conf_kin} \\
\psi_u x_t - (\psi_t+B) x_u - g y x_u &=\hat T ((\psi_t+B)\, y_u - \psi_u\, y_t + g y \,y_u) - B, \label{eq:conf_dyn}
\end{align}

\no 
and $B$ is determined by
\begin{equation}
\label{time-constraint}
2 \pi B = \frac{1}{2} \langle \psi, (\partial_h \hat R)\,\psi_u \rangle 
+ \langle (\psi_t\, y_u - \psi_u\, y_t + (B+y)\, y_u), (\partial_h \hat T) y \rangle.
\end{equation}
Here, $\langle\cdot,\cdot\rangle$ is the standard $L^2[0,2\pi]$ inner product.
The operators $\hat{R}$ and $\hat T$ are defined by 
\begin{align}
(\hat{T}f)_k &= \begin{cases}-i\coth(kh)f_k, & k \neq 0,\\
0,& k = 0,\end{cases}\label{eq:ThatFourier} \\
(\hat{R}f)_k &= i\tanh(kh)f_k. \label{eq:RhatFourier}
\end{align}
\no where $h$ is the conformal depth. The operator $\hat{R}$ generalizes the Hilbert transform 

\begin{align}\label{eq:HilbertDefFourier}
    (\hat{H}f)_k=\begin{cases}
        i\,\sign(k), & k\neq 0,\\
        0,&k=0,
    \end{cases}
\end{align}
and has inverse $\hat{T}$.

The elevation of a Stokes wave $y(u)$ satisfies the Babenko equation,

\begin{align}\label{eq:babenkoOp}
\hat{S}y := (\gamma^2\hat{K}-g)y-g\left(y\hat{K}y+\frac{1}{2}\hat{K}y^2\right) = 0,
\end{align}
where $\hat{K}=\hat{T}\partial_u$. Here $\hat{S}$ is the finite-depth generalization of the Babenko operator from \cite{byrnes2025stokes,semenova2024Steady} and $\gamma$ is the bifurcation parameter discussed in {\cite{aghaev2027}}. In the infinite-depth limit, $\gamma$ tends to the speed $c$ of the Stokes wave. 
%
%
%
%
The bifurcation parameter $\gamma^2$ in the Babenko equation \eqref{eq:babenkoOp} is defined by 

\beq
\gamma^2=c^2-2B, \label{eq:gcB}
\eeq 

\no where $c$ is the speed of the Stokes wave and $B$ is the Bernoulli constant, fixed for Stokes waves in the conformal mapping approach by the integral constraint \cite{aghaev2027}

\begin{align}
    \label{eq:BernoulliConstraint}
    B&=\frac{1}{4\pi}\langle \gamma^2y-gy^2,(\partial_h\hat{K})y\rangle.
\end{align}

\no Here, the Fourier symbol of the operator $\partial_h\hat{K}$ is given by

\begin{align}
    ((\partial_h\hat{K})f)_k = \begin{cases}
        -k^2\csch^2(kh)f_k, & k\neq 0,\\
        0, & k=0.
    \end{cases}
\end{align}

\noindent More generically, the Equation~\eqref{eq:babenkoOp} is solved for $y(u)$ using $\gamma^2$ as the continuation parameter using a
Newton-Conjugate Residual method, see also~\cite{byrnes2025stokes}. After the solution has been determined, the values of $c^2$ and $B$ are found from \eqref{eq:gcB} and~\eqref{eq:BernoulliConstraint} as in \cite{aghaev2027}. Associated with each wave is its Hamiltonian or energy,

\begin{equation}
\label{energy-wave}
\mathcal{H}(c,h) = \frac{c^2}{2} \langle \hat{K} y, y \rangle + \frac{g}{2}\langle y^2, (1+\hat{K} y) \rangle.
\end{equation}

\no The surface elevation $y$ is also related to the surface potential $\psi(u,t)$ through 

\begin{align}
cy_u=\hat{R}\psi_u.\label{eq:phitoy}
\end{align}

The operators $\hat{T}$ and $\hat{R}$ also connect the surface elevation $y(u)$ to the horizontal position $x(u)$ along the surface. Specifically, $\tilde x = x-u$ and $y$ are the real and imaginary parts of a complex-analytic function which satisfies a no-penetration condition at the bottom boundary. They are related through 

\begin{align}\label{eq:TilbertRelation}
    \hat{T}y &= \tilde{x},\\\label{eq:RilbertRelation}
   \hat{R}\tilde x & = y - \langle y \rangle,
\end{align}

The inclusion of $\gamma$ as a bifurcation parameter over $c$ is necessitated by the relationship between the physical depth $d$ and the conformal depth $h$,

\beq 
h = d + \langle y \rangle, \label{eq:DepthRel}
\eeq 

\no where $\langle \cdot \rangle$ is the average of a function with respect to $u$, see also Dyachenko \& Hur \cite{dyachenko2019stokes}. This modification arises incorporating the constraint \eqref{eq:DepthRel} into the system's Lagrangian. This calculation is presented in \cite{aghaev2027}.
A generalized spectral problem determining the perturbations $\delta \phi(u,t)$ and $\delta y(u,t)$ of $\psi$ and $y$, respectively, is also presented:

\begin{align}\label{genev1}
    -\hat{R}\partial_u \delta \phi &= \lambda (\hat{\Omega}_{21}\delta y-\langle \delta y \rangle y'(\partial_h\hat{T})y),\\\label{genev2}
    \hat{S}_1(y)\delta y + \langle \delta y\rangle \partial_h\hat{S}y-2b\hat{K}y&=\lambda(\hat{\Omega}_{12}\delta \phi + 2c\hat{T}\delta y + c\langle \delta y \rangle (\partial_h \hat{T}) y.
\end{align}

\no The operator $\hat{S}_1(y)\delta y$ is the Jacobian of $\hat{S}$ with respect to $y$, defined by

\begin{align}
    \hat{S}_1(y)\delta y = (-g-g\hat{K}y)\delta y+(\gamma^2-gy)\hat{K}\delta y-g\hat{K}(y\delta y).\label{eq:BabenkoLin}
\end{align}

\no The operators $\partial_h\hat{T}$ and $\partial_h \hat S$ are defined similarly to $\partial_h\hat{K}$. The operator $\partial_h\hat{T}$ has Fourier symbol

\begin{align}\label{eq:TderivDef}
    (\partial_h\hat{T})f_k = \begin{cases}
        ik~\csch(kh)^2f_k, & k \neq 0,\\
        0, & k = 0, 
    \end{cases}
\end{align}

\no while $\partial_h \hat S$ (the Babenko operator with each $\hat{K}$ operator replaced with its derivative $\partial_h\hat{K}$) is applied via

\begin{align}\label{eq:SderivDef}
    (\partial_h\hat{S})y &= \gamma^2(\partial_h\hat{K})y-y(\partial_h\hat{K})y-\frac{1}{2}(\partial_h\hat{K})y^2.
\end{align}

\no In \eqref{genev1}-\eqref{genev2}, $b$ is the linearized contribution to the Bernoulli constant, $B=B_0+\epsilon b+\mathcal{O}(\epsilon^2)$. It satisfies the constraint

\begin{align}\nonumber 
    2\pi b\left(1 + \frac{1}{2\pi}\langle y,(\partial_hK)y\rangle\right) =& \langle \delta y,(\partial h \hat{S})y\rangle +\frac{1}{2}\langle \delta y \rangle \langle\gamma^2y-y^2,(\partial_h^2\hat{K})y\rangle\\\label{eq:linearizedBabenkoConstraint}
    &+\lambda \left(\langle \delta \phi, y_u(\partial_h \hat{T})y\rangle + c\langle \delta y,(\partial_h\hat{T})y \right).
\end{align}

\no Here $\partial_h^2\hat{K}$ is the second derivative of $\hat{K}$ with respect to $h$, with Fourier symbol

\begin{align}\label{eq:Kderiv2Def}
    (\partial_h^2\hat{K})f_k = \begin{cases}
        2k^3\csch(kh)^2\coth(kh)f_k, & k \neq 0,\\
        0, & k = 0.
    \end{cases}
\end{align}

\no Finally, the operators $\hat{\Omega}_{12}$ and $\hat{\Omega}_{21}$ are defined by

\begin{align}
    \hat{\Omega}_{12}f &= -x_uf - \hat{T}(y_uf) \label{eq:Omega12},\\
    \hat{\Omega}_{21}f &= x_uf - y_u\hat{T} f.\label{eq:Omega21}
\end{align}

\no The operators $\hat{\Omega}_{12}$ and $\hat{\Omega}_{21}$  are negative adjoints of each other: $\hat{\Omega}_{21}^\dagger = -\hat{\Omega}_{12}.$

We write the eigenvalue problem \eqref{genev1}-\eqref{genev2} as

\begin{align}\lambda \begin{bmatrix}
    0 && \hat{\Omega}_{21} \\
    -\hat{\Omega}_{12} && 2c\hat{T}
\end{bmatrix} \begin{bmatrix} \delta \phi \\ \delta y \end{bmatrix} + \lambda \langle \delta y\rangle \begin{bmatrix}-y_u(\partial_h\hat{T})y\\c(\partial_h\hat{T})y \end{bmatrix}= \begin{bmatrix} -\hat{R}\partial_u && 0 \\ 0 && \hat{S}_1(y)
\end{bmatrix}\begin{bmatrix}\delta \phi \\ \delta y \end{bmatrix}+ \begin{bmatrix}  0 \\ \langle \delta y\rangle (\partial_h\hat{S})y-2b\hat{K}y\end{bmatrix}.\label{eq:MatrixLinearizedEquations}\end{align}

\no Defining

\begin{align}
    \hat{L}=\begin{bmatrix}
    0 && \hat{\Omega}_{21} \\
    -\hat{\Omega}_{12} && 2c\hat{T}
    \end{bmatrix}, ~~~ \hat{M}=\begin{bmatrix} -\hat{R}\partial_u && 0 \\ 0 && \hat{S}_1(y)
    \end{bmatrix},~~~ v=\begin{bmatrix} \delta \phi \\ \delta y 
    \end{bmatrix},
\label{eq:LhatDef}
\end{align} 



\no the generalized eigenvalue problem is written as 

\begin{align}
    \lambda \hat L v + \lambda \langle \delta y\rangle \begin{bmatrix}-y_u(\partial_h\hat{T})y\\c(\partial_h\hat{T})y \end{bmatrix} = \hat{M} v+\begin{bmatrix}  0 \\ \langle \delta y\rangle (\partial_h\hat{S})y-2b\hat{K}y\end{bmatrix}. \label{eq:genEvalProb}
\end{align}

\no 
Since $b$ is the image of a linear operator applied to $\delta y$ and $\delta \phi$, the term $2b\hat K y$ in \eqref{eq:genEvalProb} is homogeneous, and \eqref{eq:genEvalProb} is indeed a generalized eigenvalue problem. 
Equation \eqref{eq:genEvalProb} gives $2N$ equations for $2N+1$ unknowns. Adding \eqref{eq:linearizedBabenkoConstraint}, which determines $b$ in terms of the unknowns $\delta y$ and $\delta \phi$, we obtain a closed system.

\subsection{Fourier-Floquet-Hill and Allowed Perturbations} \label{sec:FFH and Allowed Perturbations}

We use the Fourier-Floquet-Hill Method~\cite{deconinck2006computing} to solve \eqref{eq:genEvalProb}. This method is straightforward\violet{\sout{s}} to implement, as all operators are applied spectrally. To consider perturbations $\delta y$ with a period which is an integer multiple $n$ of the period of the underlying Stokes waves, we select a coprime integer $m<n$ and define the Floquet exponent $\mu = m/n.$  Through Bloch-Floquet theory, the eigenfunction $ w(u)$ can be expressed as $ w(u)=\exp({i\mu u}) \tilde w(u)$, where $ \tilde w$ is co-periodic with the Stokes wave $y(u)$ \cite{deconinck2006computing,dyachenko2023quasiperiodic}. Eigenfunctions with irrational Floquet exponent $\mu$ correspond to quasi-periodic perturbations of the solution, already considered by Deconinck and Oliveras \cite{oliveras2009stability} and Dyachenko and Semenova \cite{dyachenko2023quasiperiodic}. We solve for the perturbation $ \tilde w(u)$ by modifying the eigenvalue problem to account for the exponential $\exp({i\mu u}).$ This results in the application of each pseudo-differential operator in Fourier space evaluated at a Fourier mode shifted by $\mu$ \cite{dyachenko2023quasiperiodic}. These \violet{``}Floquetized" operators are denoted with a subscript $\mu$ corresponding to their Floquet exponent. 
For instance, the operator $\hat{T}$ becomes $\hat T_\mu$ and is applied via multiplication by $-i\coth(h(k+\mu))$. 

There are terms in the generalized eigenvalue problem (\ref{eq:genEvalProb}) that depend on the average of the perturbation $\langle \delta y \rangle$ or on an inner product of this perturbation with an operator applied to $y$. It is a fortunate simplification that perturbations that are not co-periodic have zero average, and that their inner product with any function of the Stokes wave $y(u)$ is zero. Indeed, consider an eigenfunction $\delta y(u)$ with Floquet exponent $\mu\in(0,1)$, {\it i.e.}, $\mu\neq 0$. We write $\delta y(u) = \delta \tilde{y}(u) \exp({i\mu u}),$ where $\delta \tilde{y}(u)$ is periodic with period $2\pi$. It follows from 

\begin{align}
\label{eq:OrthogonalAverage}
\lim_{A\to\infty}\frac{1}{2A}\int_{-A}^Ae^{i\alpha x}e^{-i\beta x}dx=0, ~~~ \beta\neq \alpha,
\end{align}

\noindent that $\langle \delta y(u)\rangle = \langle\delta \tilde{y}(u) \exp({i\mu u})\rangle$ is zero as well. Thus, the co-periodic part $\tilde v$ of a perturbation $v$ with $\mu\neq 0$ satisfies the generalized eigenvalue problem

\begin{align}\label{eq:genEvalProbFloq1}
    \lambda \hat{L}_\mu \tilde{v}=\hat{M}_\mu \tilde v, ~~~\mu\in (0, 1).
\end{align}

Since the water wave problem is real and Hamiltonian, and the Stokes waves under consideration are $2\pi$-periodic, eigenvalues corresponding to a Floquet exponent $\mu$ are the complex conjugates of the eigenvalues corresponding to a Floquet parameter $1-\mu$. Furthermore, their corresponding eigenfunctions are the complex conjugates of the eigenfunctions with Floquet exponent $\mu.$ This allows us to consider Floquet exponents $\mu\in (0,0.5]$ only, so that we consider

\begin{align}\label{eq:genEvalProbFloq}
    \lambda \hat{L}_\mu \tilde{v}=\hat{M}_\mu \tilde v, ~~~\mu\in (0, 0.5].
\end{align}

\vspace{0.1in}

\no {\bf Remark.} The problem \eqref{eq:genEvalProbFloq} is the same generalized eigenvalue problem that is solved by subharmonic perturbations of the Stokes wave solutions of the classical Babenko equation, see \cite{byrnes2025stokes,semenova2024Steady}. The only difference is that the parameter $c^2$ in the operator $\hat{S}_{1}(y)$ is replaced by $\gamma^2.$

\vspace{0.1in}

The above argument fails for co-periodic perturbations, {\it i.e.,} for $\mu=0$. Any such perturbation $ \delta \tilde{y}(u)$ may have non-zero average over $\mathbb{R}$, complicating adding in the additional terms of (\ref{eq:genEvalProb}). Notably, including these terms complicates the adjointness properties that we leverage to compute the stability spectrum of  high-steepness waves. However, since the spectrum of a problem with analytic coefficients has continuous dependence on its parameters \cite{kapitula2013spectral} and other formulations of the stability problem are known to have analytic dependence on the Floquet exponent \cite{creedon2023BF}, we can understand the eigenvalues corresponding to co-periodic perturbations by studying perturbations with small Floquet exponents. Thus any mention of co-periodic perturbations in Sections \ref{sec:Benjamin-Feir in Deep Water}-\ref{sec:Shallow Water} is understood as discussing the computed subharmonic perturbations with the smallest Floquet exponent, which through continuity give information about the co-periodic instabilities of the problem with fixed physical depth.

\subsection{Eigenvalue Algorithm}\label{sec:Eigenvalue Algorithm}

We present the numerical method used to solve the generalized eigenvalue problem (\ref{eq:genEvalProbFloq}). We show that $\hat{M}_\mu$ is self adjoint in Appendix \ref{sec:Self-Adjoint Operators}. Further, $\hat{\Omega}_{21,\mu}$, $\hat{\Omega}_{12,\mu},$ and $\hat L_\mu$ are explicitly invertible. We define the operators $\hat{A}_{12,\mu}$ and $\hat{A}_{21,\mu}$ by

\begin{align}\hat{A}_{12,\mu}f &=\hat{\Omega}_{21,\mu}^{-1}\tilde f= \frac{x_u}{|z_u|^2}\tilde f + y_u\hat{T}_\mu\left( \frac{\tilde f}{|z_u|^2}\right),\label{eq:A12Def} \\\hat{A}_{21,\mu}\tilde f &=\hat{\Omega}_{12,\mu}^{-1}\tilde f= \frac{-1}{|z_u|^2}\left(x_u\tilde f-\hat{T}_\mu(y_u\tilde f) \right).\label{eq:A21def}\end{align}

\no Using \eqref{eq:A12Def}-\eqref{eq:A21def}, $\hat{L}_\mu$ is inverted as

\begin{align}
\hat{L}_\mu^{-1} = \begin{bmatrix} 2c\hat{A}_{21,\mu}\hat{T}_\mu\hat{A}_{12,\mu} && -\hat{A}_{21,\mu}\\ \hat{A}_{12,\mu} && 0 \end{bmatrix}=\hat{A}_\mu^\dagger \hat{J}_\mu^{-1}\hat{A}_\mu,\label{eq:LinvDef} 
\end{align}

\no with 

\begin{align}  
\hat{J}_\mu &= \begin{bmatrix}0 && 1 \\ 1 && 2c\hat{T}_\mu\end{bmatrix},  \quad \hat{J}_\mu^{-1} = \begin{bmatrix}-2c\hat{T}_\mu && 1 \\ 1 && 0\end{bmatrix},\quad \hat{A}_\mu = \begin{bmatrix} \hat{A}_{12,\mu} && 0 \\ 0 && 1\end{bmatrix}. \label{eq:Jdef}
\end{align}

Note that $\hat{A}_{12,\mu}^\dagger = -\hat{A}_{21,\mu}$. These inverses and the factorization of $\hat{L}_\mu^{-1}$ are proven in Appendix \ref{sec:Operator Inverses}. The generalized eigenvalue problem  (\ref{eq:genEvalProb}) may be transformed into a standard eigenvalue problem,

\begin{align}\hat{A}_\mu^{\dagger} \hat{J}_\mu^{-1} \hat{A}_\mu\hat{M}_\mu \tilde v = \hat{L}_\mu^{-1}\hat{M}_\mu \tilde v = \lambda \tilde v.\label{eq:OGEigProb}
\end{align}

\no We define 

\begin{align}
    \tilde w = (\hat{A}_\mu^{-1})^\dagger \tilde v,\label{eq:wDef}
\end{align}

\no so that $\tilde v = \hat{A}_\mu^\dagger \tilde w$. Using the factorization of $\hat{L}_\mu$, the eigenvalue problem is written as

\begin{align}\hat{J}_\mu^{-1}\hat{A}_\mu\hat{M}_\mu\hat{A}_\mu^\dagger \tilde w = \lambda w.\label{eq:ExpandedEigenvalueAlg}
\end{align}

To use a shift-invert method \cite{trefethen1997numerical}, we write (\ref{eq:ExpandedEigenvalueAlg}) as

\begin{align}
\hat{J}_\mu^{-1}(\hat{A}_\mu\hat{M}_\mu\hat{A}_\mu^\dagger-i\omega \hat{J}_\mu)\tilde w = (\lambda - i\omega)\tilde w.\label{eq:ShiftInvertEigenvalueProb}
\end{align}

\no The shift $\omega$ is chosen to be real to ensure that the operator $\hat{S}_{2,\mu}(y)$ defined in (\ref{eq:S2Def}) is self adjoint. Since we are interested in the behavior of eigenvalues near the origin, $\omega$ is typically chosen to be small. The choice of $\omega$ can change the numerical stability of our algorithm significantly. Typically, we use values $\omega \in[10^{-5},10^{-1}]$, depending on our needs. Following \cite{deconinck2023instability,deconinck2024Recurrence,dyachenko2023quasiperiodic}, the eigenvalue problem is rewritten as 

\begin{align}\label{J}
\frac{1}{\lambda-i\omega}\tilde w = (\hat{A}_{\mu}\hat{M}_{\mu}\hat{A}_{\mu}^\dagger-i\omega \hat{J}_{\mu})^{-1}\hat J_\mu\tilde w.
\end{align}

\no Using (\ref{eq:Jdef}), $\hat J_\mu$ may be applied in a matrix-free way via 

\begin{align} 
J_{\mu}\begin{bmatrix} \tilde f \\ \tilde g \end{bmatrix} = \begin{bmatrix} \tilde g \\ \tilde f +2c\hat{T}_{\mu}\tilde g\end{bmatrix}.\label{eq:JMatrixFreeDefn}
\end{align}

\no We factor the matrix of operators $\hat{A}_\mu\hat{M}_\mu\hat{A}_\mu^\dagger - i \omega \hat J_\mu$. With 

\begin{align}\nonumber
    \hat{A}_\mu\hat{M}_\mu\hat{A}_\mu^\dagger - i \omega \hat J_\mu &=  \begin{bmatrix} \hat{A}_{12,\mu} && 0 \\ 0 && 1\end{bmatrix}\begin{bmatrix} -\hat{R}_\mu\partial_{u,\mu} && 0 \\ 0 && \hat{S}_1(y)
\end{bmatrix} 
\begin{bmatrix} \hat{A}_{12,\mu}^\dagger && 0 \\ 0 && 1\end{bmatrix}-i\omega \begin{bmatrix}0 && 1 \\ 1 && 2c\hat{T}_\mu
\end{bmatrix} 
\\
&= \begin{bmatrix}\hat{A}_{12,\mu}(-\hat{R}_\mu\partial_{u,\mu})\hat{A}_{12,\mu}^\dagger & -i\omega \\ -i\omega &\hat{S}_{1,\mu}(y)-2i\omega c\hat{T}_\mu \end{bmatrix}.\label{eq:explicitShiftInverse}
\end{align}

\no We have

\begin{align}
(\hat{A}_\mu\hat{M}_\mu\hat{A}_\mu^\dagger - i \omega \hat J_\mu)^{-1} = \begin{bmatrix}\hat{Q}_\mu-\omega^2\hat{Q}_\mu\hat{S}_{2,\mu}^{-1}\hat{Q}_\mu & i\omega\hat{Q}_\mu\hat{S}_{2,\mu}^{-1}\\
i\omega\hat{S}_{2,\mu}^{-1}\hat{Q}_\mu & \hat{S}_{2,\mu}^{-1}\end{bmatrix},\label{eq:AMAdagger Inverse}
\end{align}

\no where

\begin{align}\hat{Q}_\mu = \Omega_{21,\mu}^\dagger(-\hat{R}_\mu\partial_{u,\mu})^{-1}\hat{\Omega}_{21,\mu},\label{eq:QhatDef} \end{align}

\no and

\begin{align}\hat{S}_{2,\mu} = \hat{S}_{1,\mu}(y) - 2ic\omega\hat{T}_\mu+\omega^2\hat{Q}_\mu.\label{eq:S2Def}\end{align}

\no We have suppressed the $y$ dependence of $\hat{S}_{2,\mu}$. The derivation of (\ref{eq:AMAdagger Inverse}) is included in Appendix \ref{sec:Operator Inverses} as well. Further, both $\hat{Q}_\mu$ and $\hat{S}_{2,\mu}$ are self adjoint, see Appendix \ref{sec:Self-Adjoint Operators}. Thus, even though we do not have an analytical expression for the inverse of $\hat{S}_{2,\mu}$, we invert it efficiently numerically \violet{by} using MINRES, the minimum residual algorithm \cite{paige1975solution}. Similarly, the operator $\hat{R}_\mu\partial_{u,\mu}$ is inverted directly in Fourier space. Its inverse has a second-order pole as $\mu \to 0$, which requires care with accuracy issues for perturbations with small Floquet exponents. Lastly, 

\begin{align}\nonumber
    ( \hat{A}_\mu\hat{M}_\mu\hat{A}_\mu^\dagger - i \omega \hat J_\mu)^{-1}\begin{bmatrix} \tilde f\\\tilde g\end{bmatrix} &= \begin{bmatrix}\hat{Q}_\mu-\omega^2\hat{Q}_\mu\hat{S}_{2,\mu}^{-1}\hat{Q}_\mu & i\omega\hat{Q}_\mu \hat{S}_{2,\mu}^{-1}\\
i\omega\hat{S}_{2,\mu}^{-1}\hat{Q}_\mu & \hat{S}_{2,\mu}^{-1}\end{bmatrix}\begin{bmatrix} \tilde f\\\tilde g\end{bmatrix}\\\nonumber
&=\begin{bmatrix}\hat{Q}_\mu \tilde f \\ 0\end{bmatrix} +\begin{bmatrix}-\omega^2\hat{Q}_\mu\hat{S}_{2,\mu}^{-1}\hat{Q}_\mu & i\omega\hat{Q}_\mu\hat{S}_{2,\mu}^{-1}\\
i\omega\hat{S}_{2,\mu}^{-1}\hat{Q}_\mu & \hat{S}_{2,\mu}^{-1}\end{bmatrix}\begin{bmatrix} \tilde f\\\tilde g\end{bmatrix}\\\nonumber
&=\begin{bmatrix}\hat{Q}_\mu \tilde f \\ 0\end{bmatrix} +\begin{bmatrix}i\omega\hat{Q}_\mu\hat{S}_{2,\mu}^{-1}i\omega\hat{Q}_\mu\tilde f + i\omega \hat{Q}_\mu\hat{S}_{2,\mu}^{-1}\tilde g\\
\hat{S}_{2,\mu}^{-1}i\omega\hat{Q}_\mu \tilde f + \hat{S}_{2,\mu}^{-1}\tilde g\end{bmatrix}\\
&=\begin{bmatrix}\hat{Q}_\mu \tilde f \\ 0\end{bmatrix} + \begin{bmatrix} i\omega \hat{Q}_\mu \\ 1 \end{bmatrix}\hat{S}_{2,\mu}^{-1}(\tilde g+i\omega\hat{Q}_\mu\tilde f).\label{eq:ExplicitEigenvalueForm}
\end{align}

It is critical for our method that the above application of $( \hat{A}_{\mu}\hat{M}_{\mu}\hat{A}_{\mu}^\dagger - i \omega J_{\mu})^{-1}$  avoids storing and inverting a matrix. Recall that Amick \textit{et al} \cite{amick1987behavior} proved that in every depth, the steepest wave forms a 120$\degree$ corner at its crest. Thus, as Stokes waves increase in steepness, they approach a function that is not differentiable at its crest. This implies that an accurate spectral representation of high-steepness Stokes waves requires an ever-increasing number of Fourier modes. The steepest waves we consider require in excess of $10^6$ Fourier modes for accurate representation. In order to store an operator matrix acting on a vector of this dimension, one would need to store more than $10^{12}$ entries. The fact that we are able to determine the action of the inverse operator in a matrix-free manner allows for significant and needed efficiency in terms of storage space and run time. This feature of our method is what enables us to explore the spectra of high-steepness waves as Dyachenko and Semenova did for the infinite depth problem \cite{dyachenko2023canonical,dyachenko2023quasiperiodic}.

\section{General Methodology} \label{sec:Error Analysis}

In the next sections, we examine waves in different depths, with an emphasis on the stability spectrum near the origin, including the BF instability figure eight. In this section we begin by comparing with known theoretical results for low-steepness waves and reporting on the growth of the residuals of our numerical results. This is followed in Sections \ref{sec:Benjamin-Feir in Deep Water}-\ref{sec:Shallow Water} by detailing the sequence of bifurcations of the stability spectrum that occurs as wave steepness is increased, especially in relation to the extrema of the wave speed and the Hamiltonian. As in infinite depth~\cite{deconinck2023instability,deconinck2024Recurrence}, both these quantities display oscillations as a function of the wave steepness, as the steepest wave is approached. For all depths, we witness indications of recurrence as in infinite depth~\cite{deconinck2024Recurrence}, although this is not the main concern of our investigations here. 

\begin{figure}
    \centering
    \includegraphics[width=\linewidth]{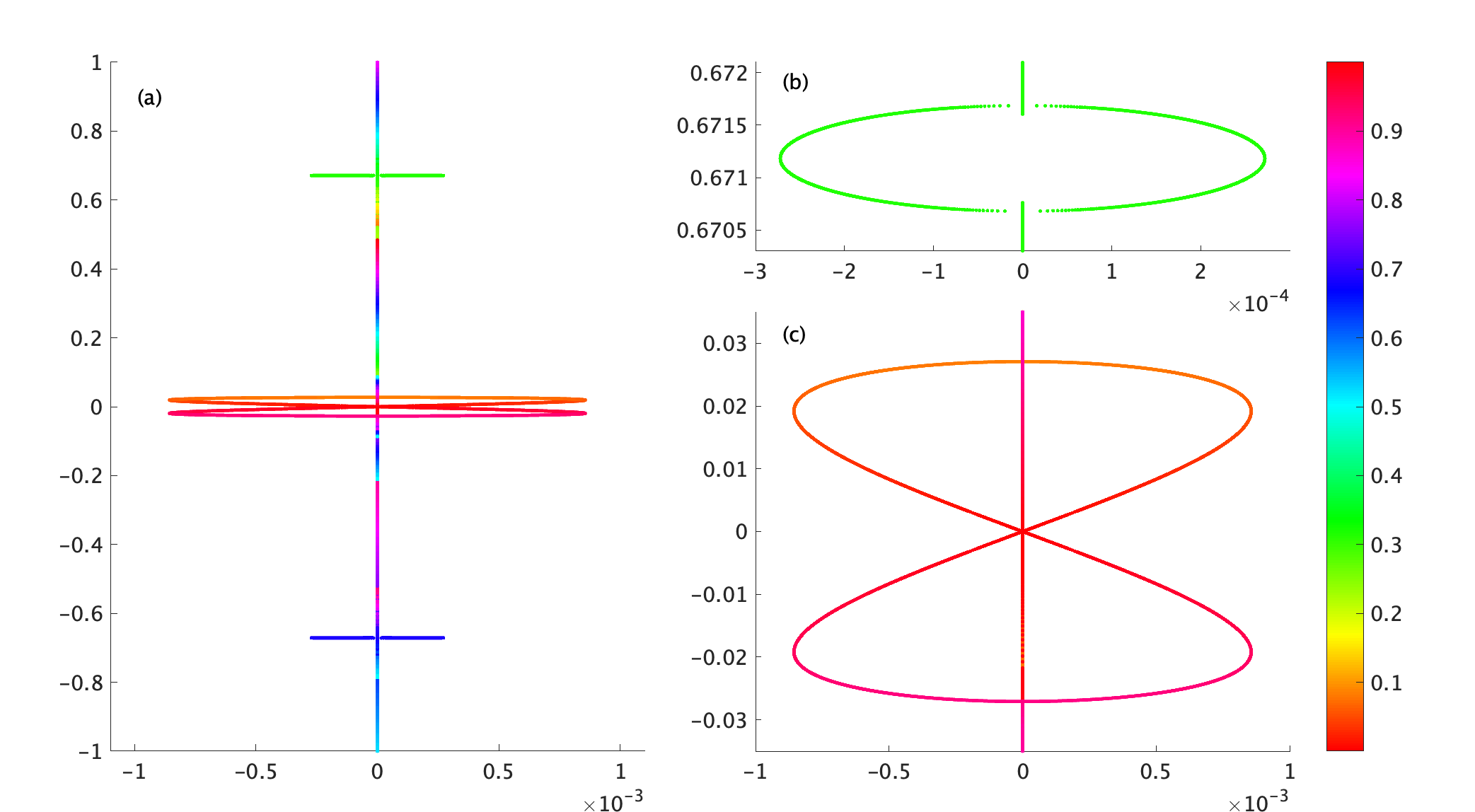}
    \caption{The stability spectrum of a low-steepness $2\pi$-periodic wave in a fluid of depth $d=1.5$. Clearly visible is a figure eight at the origin, as well as the first high-frequency instability isole above and below it on the imaginary axis. Note the dominance of the BF instability over the high-frequency instabilities at this steepness.}
    \label{fig:LowAmpSpectrumPic}
\end{figure}

\begin{figure}
    \centering
    \includegraphics[width=\linewidth]{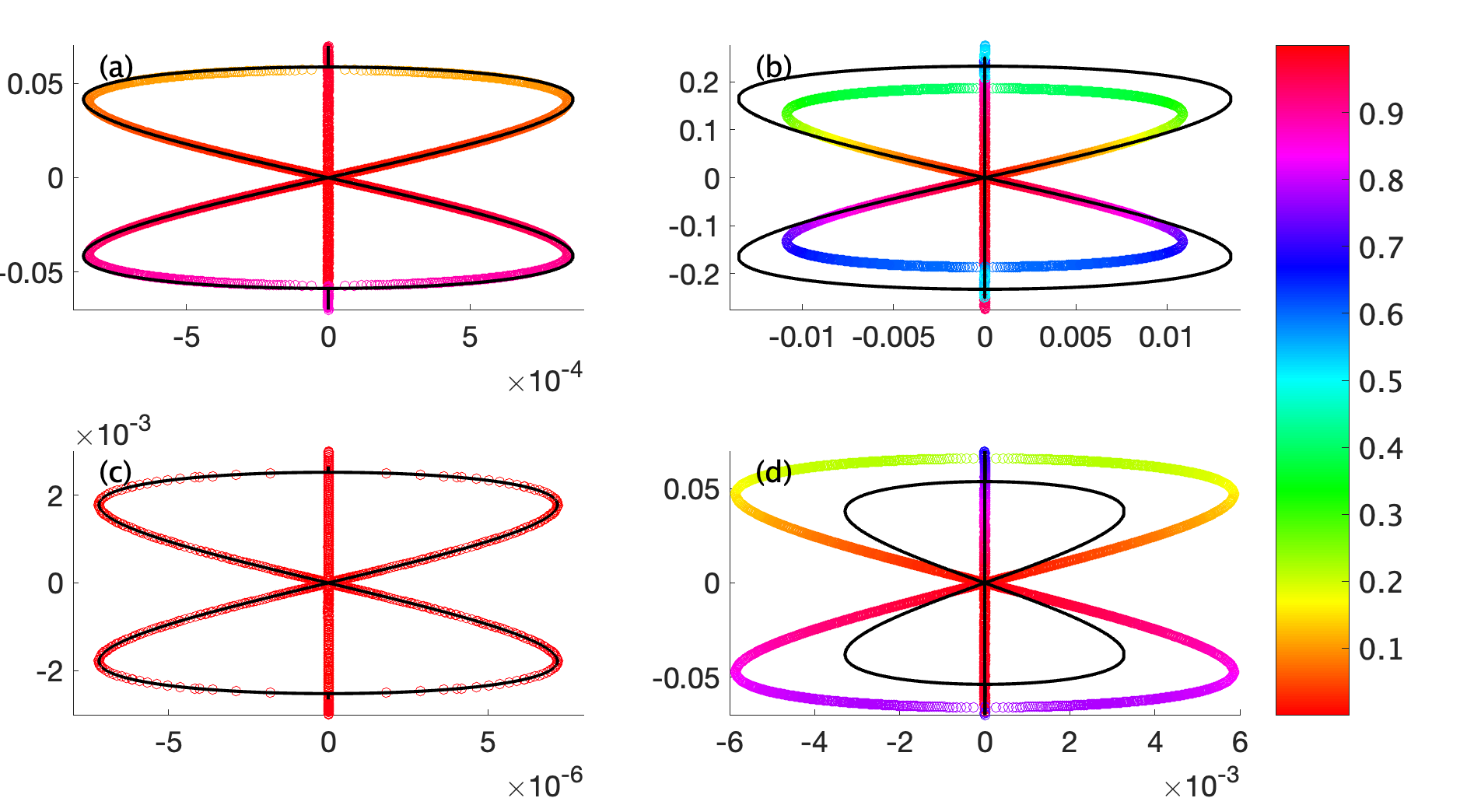}
    \caption{Numerics (colored circles) versus asymptotics (black curves) in depths $d= 10$ (Panels (a), (b)) and $d = 1.5$ (Panels (c), (d)) at low steepnesses (Panels (a), (c)) and high steepnesses (Panels (b), (d)). 
    There is excellent agreement between the asymptotics and the numerics at low steepness, but noticeable differences are visible for higher steepness. Interestingly, the asymptotics seem to overestimate the magnitude of the eigenvalues for large $d$, whereas in low depth $d$ they underestimate the magnitude of eigenvalues. The scales of the x and y axes changes in each panel.}
    \label{fig:BFtheoryerror}
\end{figure}

A plot of the stability spectrum for a generic low-steepness wave is shown in Fig.~\ref{fig:LowAmpSpectrumPic}. 
This shows a figure eight of eigenvalues centered at the origin, as expected from the numerical results presented by Deconinck and Oliveras \cite{deconinck2011instability} and a number of analytical results \cite{berti2023shallow,bridges1995proof,creedon2023BF,nguyen2023proof}. The width of this instability figure eight decreases with depth as the instability threshold $kd = 1.363...$ is approached, consistent with results in \cite{berti2023critical}. We compare with asymptotic expressions given in the literature as well in Fig.~\ref{fig:BFtheoryerror}. 

Figures~\ref{fig:LowAmpSpectrumPic} and \ref{fig:BFtheoryerror} demonstrate the features of many of the figures throughout Sections \ref{sec:Benjamin-Feir in Deep Water}-\ref{sec:Shallow Water}. These figures show eigenvalues in the complex plane as points colored by their Floquet exponent ($\mu = 0$ and $\mu = 0.5$ correspond to red and cyan colors respectively). A color bar on the right of each figure shows this correspondence. This coloring is continuous numerically, however it may not appear to be in the plots. This is an artifact of the order in which the various Floquet bands are plotted. An example of this is seen in Panel (b) of Fig.~\ref{fig:BFtheoryerror}: at the top of the colored figure eight the greenish blue eigenvalues associated with Floquet exponents near 0.4 are continuous with red eigenvalues on the imaginary axis associated with Floquet exponents near 1. This is because this interval on the imaginary axis is double-covered by eigenvalues, and we are plotting eigenvalues with Floquet exponents $\mu \in (0.5,1)$ \textit{after} those with $\mu \in (0,0.5)$

Unless explicitly discussed in the figure caption, the scale of the axes is consistent between panels, which are all labeled with a letter. Appendix \ref{sec:Verification} includes the steepness $\mathcal{S}$, bifurcation parameter $\gamma$, conformal depth, and physical depth of the Stokes wave whose spectrum is shown in that panel.

\begin{figure}
    \centering
    \includegraphics[width=\linewidth]{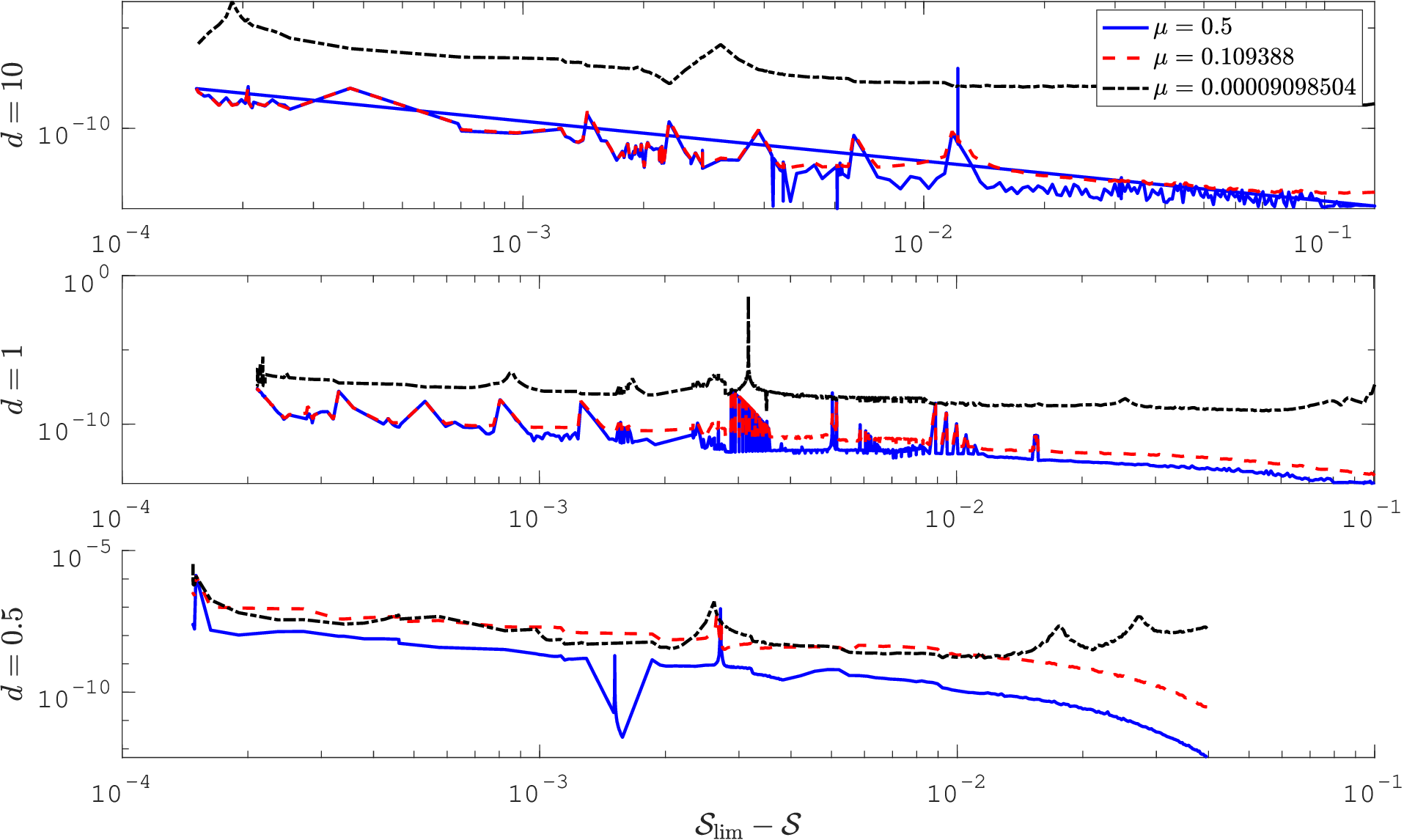}
    \caption{Growth of the residual $\|(\hat{L}_\mu-\lambda \hat M_\mu )v\|_2$ as a function of the amplitude of a Stokes wave in physical depths $d=10$ (top), $d=1$ (middle), and $d=0.5$ (bottom) for three values of the Floquet exponent, {$\mu = 0.5$ (blue), $\mu = 0.109388$ (dashed red), and $\mu = 0.00009098504$ (dash-dotted black)}.}
    \label{fig:residualGrowth}
\end{figure}

In this section we also confirm that the eigenpairs we compute correspond to actual eigenfunctions and eigenvalues of the original equations by computing the norm of the residual of the original generalized eigenvalue problem (\ref{eq:genEvalProb}). For depths $d = 10$, $d = 1$, and $d = 0.5$, the $L^2$ norm of the maximum residual as a function steepness for multiple Floquet parameters $\mu$ is shown in Fig.~\ref{fig:residualGrowth}.

\section{The Benjamin-Feir Instability in Deep Water}\label{sec:Benjamin-Feir in Deep Water} 

We begin with a comparison with numerical results for the spectral stability problem in {\it infinite} depth. In the Babenko equation for a finite depth Stokes wave, the Hilbert transform $\hat{H}$ is replaced with the operator $\hat T$. It is natural that the difference between the Fourier symbol of the two operators measures the ``proximity'' of the two problems. We have

\begin{align*}
    &&\hat T_k - \hat{H}_k &= -i\coth{(kh)} + i\,\sign \,{k}, \quad &k\neq 0&,\\ 
    &\Rightarrow& |\hat T_k - \hat{H}_k|&\sim e^{-2|k|h}, &k\neq 0&. 
\end{align*}

\noindent Our first case study considers waves traveling on a fluid of depth $d = 100$ where $\exp(-2|k|d)<2\cdot 10^{-87}$ for $k \neq 0$. 
The $L^2$ norm of the difference between the wave profiles in infinite depth and in depth $d = 100$ fluids is on the order of machine precision.

Despite the numerical equivalence of the Stokes wave solutions in depth $d=100$ and in infinite depth, the spectral stability of these waves with respect to subharmonic perturbations may differ. Specifically, if $\mu d = \mathcal O(\epsilon)$, $|\hat{T}_{\mu,0}-\hat{H}_{\mu,0}|\sim1/\epsilon$. For Floquet exponents $\mu > 0.1$, the infinity norm is bounded above by $\|\hat{T}_{\mu,k}-\hat{H}_{\mu,k}\|_\infty<4\cdot 10^{-9}$, and the difference between $\hat{H}_{0.01,k}$ and $\hat{T}_{0.01,k}$ is as large as $0.31$. Thus, we encounter differences between the infinite depth stability spectra and those of waves in depth $d = 100$, particularly for perturbations associated with small Floquet exponents. These are expected to be more pronounced as the depth $d$ decreases. 

We recap the changes in the stability spectra which occur between each local extremizer of the speed in infinite depth, and report comparisons with finite-depth waves below 

\begin{enumerate}
    \item All deep water waves of small steepness are susceptible to the BF instability. The presence of this instability has been confirmed thoroughly in multiple depths in Figs. \ref{fig:LowAmpSpectrumPic}-\ref{fig:BFtheoryerror}. We refer to this as Bifurcation A in the stability spectrum near the origin.
    
    \item As steepness increases, the BF instability growth rate increases as eigenvalues with higher Floquet-exponents leave the imaginary axis. 
    
    \item Eventually, the BF instability figure eight splits from the origin. When this occurs, the tangents of the nearly co-periodic eigenvalues near the origin coincide and become vertical, in what we call the hourglass stage. Here, as in infinite depth, the upper lobe has expanded enough that it contains eigenvalues with each Floquet exponent $\mu \in (0, 0.5]$, as well some instabilities with Floquet exponent $\mu > 0.5.$  After the hourglass stage, the BF remnants no longer include co-periodic instabilities. We compare the stability spectrum of these waves in depth $d=100$ and infinite depth in Fig. \ref{fig:deepBFSplit}. We refer to the hourglass stage as Bifurcation B.

    \begin{figure}
    \centering
    \includegraphics[width=\linewidth]{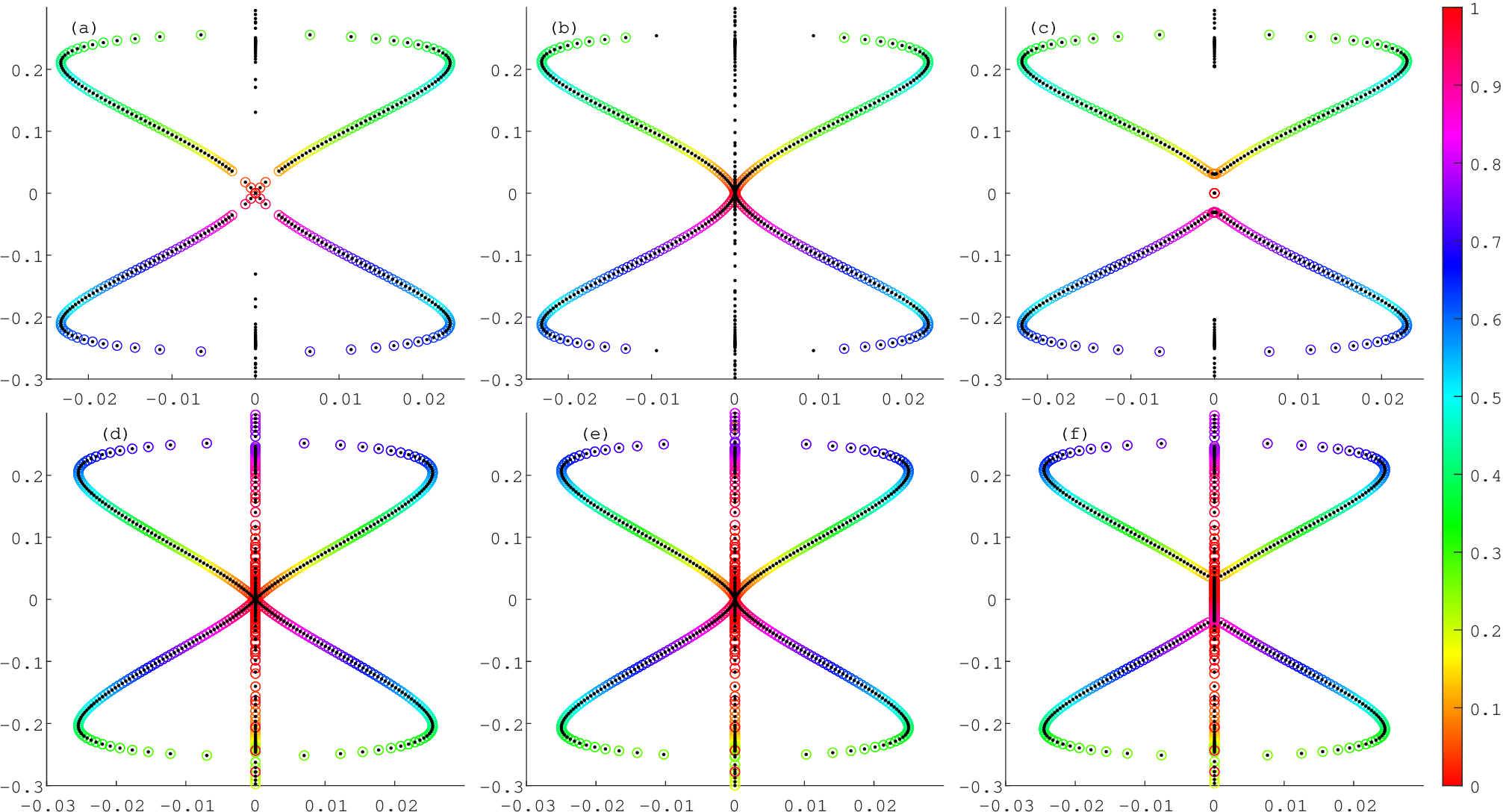}
    \caption{Bifurcation B , the splitting of the BF instability from the origin, in depth 100 (black dots) and infinite depth (circles colored by Floquet exponent). The top row (Panels (a), (b) and (c)) show the first occurrence of this split, and the bottom row (Panels (d), (e), and (f)) shows the second occurrence of this split. Once the characteristic BF figure eight has grown, its tangents at the origin coincide on the imaginary axis (the hourglass stage, shown in Panels (b) and (e)) before the two halves split (in Panels (c) and (f)), separating along the imaginary axis. The axis scale changes between Panels (c) and (d)}
    \label{fig:deepBFSplit}
\end{figure}

    \item After the hourglass stage, the figure-eight remnants travel in opposite direction along the imaginary axis while shrinking. As this occurs the two eigenvalues in each lobe with $\mu=0.5$, corresponding to anti-periodic perturbations on the BF remnants, collide and are absorbed onto the imaginary axis in a Hamiltonian Hopf bifurcation. For the top (bottom) lobe, one of these two eigenvalues travels towards the origin, the other travels away from the bottom (top) of the lobe, inside of it. We do not perform a comparison with infinite depth, but  this is a necessary precursor for Bifurcation C in sufficiently deep water.
    
    \item While the BF remnants continue to shrink, the two anti-periodic eigenvalues closest to the origin approach each other along the imaginary axis, colliding at the origin in a period-doubling bifurcation. This gives rise to the birth of an isola of instabilities parameterized by Floquet exponents near $\mu = 0.5$ centered at the origin. A comparison between this bifurcation in a fluid of infinite depth and depth $100$ is shown in Fig.~\ref{fig:DeepPeriodDoubleBif}. We refer to this as Bifurcation C.

    \begin{figure}
    \centering
    \includegraphics[width=\linewidth]{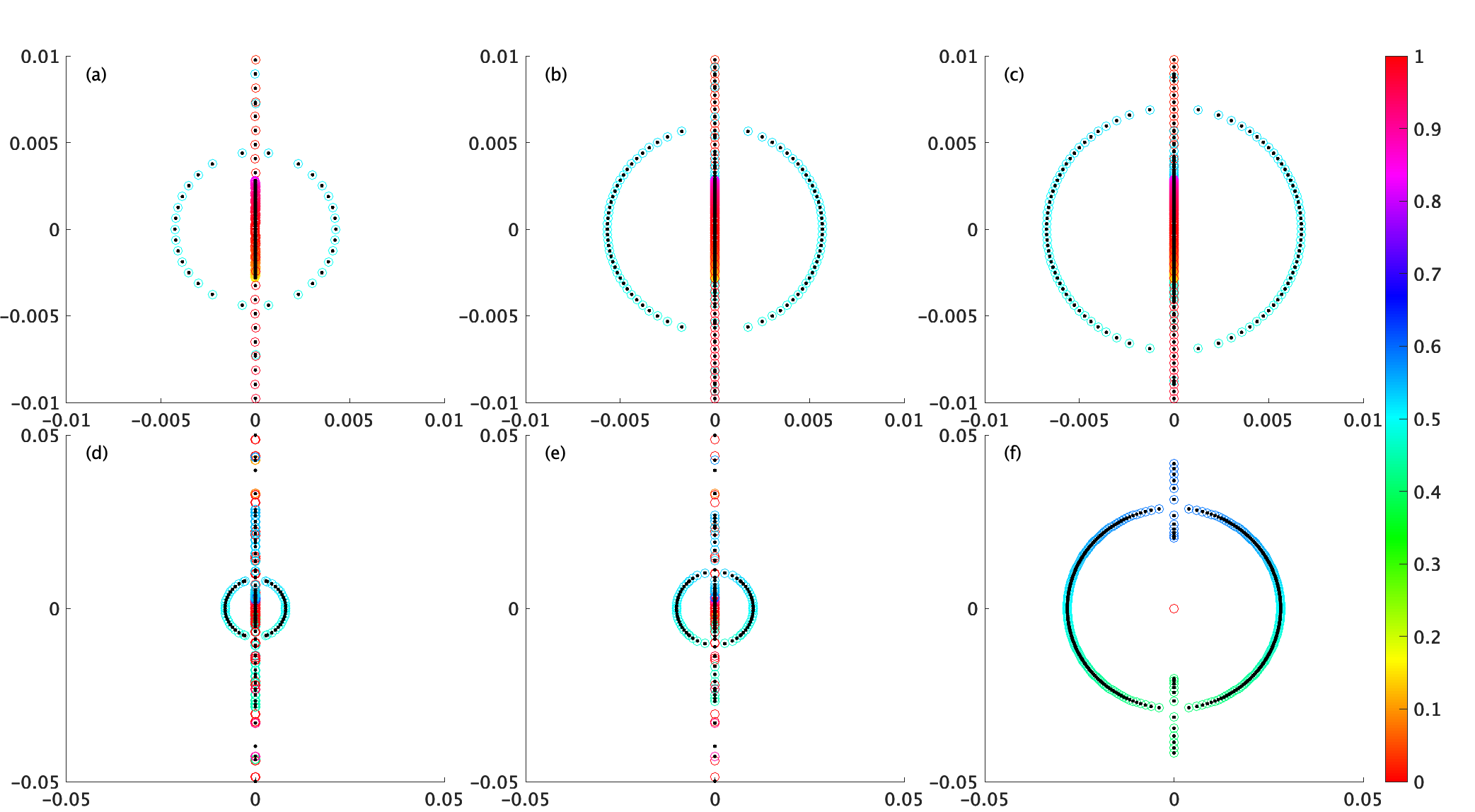}
    \caption{Bifurcation C, the emergence of nearly anti-periodic instabilities from the origin at a period-doubling bifurcation point, shown in both an infinite depth fluid (circles colored by Floquet exponent) and a fluid of depth 100 (black dots).  The top row (Panels (a), (b) and (c)) shows the first occurrence of this bifurcation, and the bottom row (Panels (d), (e), and (f)) shows the second occurrence of this bifurcation. Axes change between Panels (c) and (d)
    }
    \label{fig:DeepPeriodDoubleBif}
\end{figure}

    \item Once it is born, the isola of near-anti-periodic instabilities grows before eventually absorbing the BF remnant lobes.

    \item This merged isola 
    forms a peanut shape. As steepness increases further, this shape pinches off at the origin to form a figure infinity, when the steepness reaches a local extremizer of the Hamiltonian \eqref{energy-wave}. The comparison of the stability spectrum near this steepness in infinite depth and depth $d= 100$ at the first two extremizers of the Hamiltonian is included in Fig. \ref{fig:DeepHamiltonianExtremizer}. 
    Each lobe of the figure infinity in the stability spectrum is parameterized by an interval of Floquet exponents $\mu \in [0,1)$. Further, the algebraic multiplicity of eigenvalues at the origin corresponding to co-periodic perturbations is $6$ at this steepness \cite{dyachenkoBifurc,zufiria1986superharmonic,saffman1985superharmonic}. We refer to this as Bifurcation D in the stability spectrum. 

\begin{figure}
    \centering
    \includegraphics[width=\linewidth]{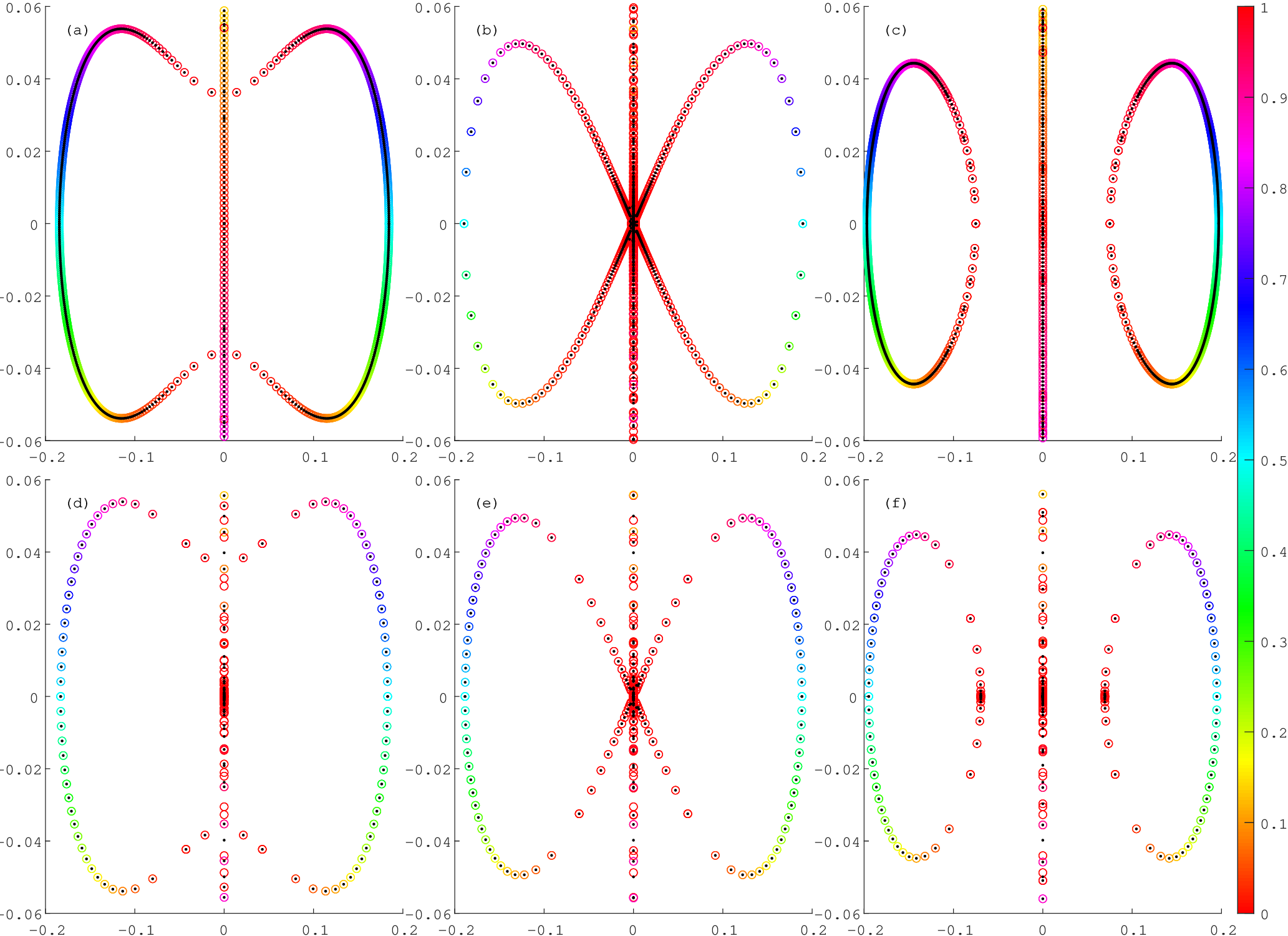}
    \caption{Bifurcation D, the formation of a figure infinity centered at the origin at each extremizer of the Hamiltonian and the subsequent split of eigenvalues with $\mu=0$ from the origin, shown in infinite depth (circles colored by Floquet exponent) and depth $d=100$ (black dots). Top row (Panels (a), (b), and (c)): stability spectrum passing through the first extremizer of the Hamiltonian. Bottom row (Panels (d), (e), and (f)): stability spectrum passing through the second extremizer of the Hamiltonian in both infinite depth  and depth 100. In each row, the stability spectrum of the wave with steepness given by an extremizer of the Hamiltonian is shown in the middle column (Panels (b) and (e)).}
    \label{fig:DeepHamiltonianExtremizer}
\end{figure}

    \item As the steepness increases, this figure infinity splits immediately ({\it i.e.}, it exists at an isolated value of the steepness, the extremizer of the Hamiltonian), sending two isole of unstable eigenvalues traveling in opposite directions away from the origin along the real axis. Each of these two isole of instability are parameterized by the full range of Floquet exponents $\mu \in [0,1)$. They also contain two persistent real eigenvalues, one corresponding to a co-periodic perturbation ($\mu=0$) and one corresponding to an anti-periodic perturbation ($\mu=0.5$). One or both of these eigenvalues appears to always be dominant (that is, it has the largest real part of any eigenvalue in the stability spectrum), and these eigenvalues exchange dominance repeatedly as steepness increases. Fig.~\ref{fig:DeepDominanceExchange} compares the first full exchange of dominance in depth $d=100$ with the first exchange in infinite depth. For every other Floquet exponent, there exists precisely one steepness in each exchange-of-dominance interval, for which its eigenvalue on the isola is real. Due to the system's Hamiltonian symmetry, this occurs when complex conjugate eigenvalues with Floquet exponents $\mu$ and $1-\mu$ collide on the real axis. 

    \begin{figure}
    \centering
    \includegraphics[width=\linewidth]{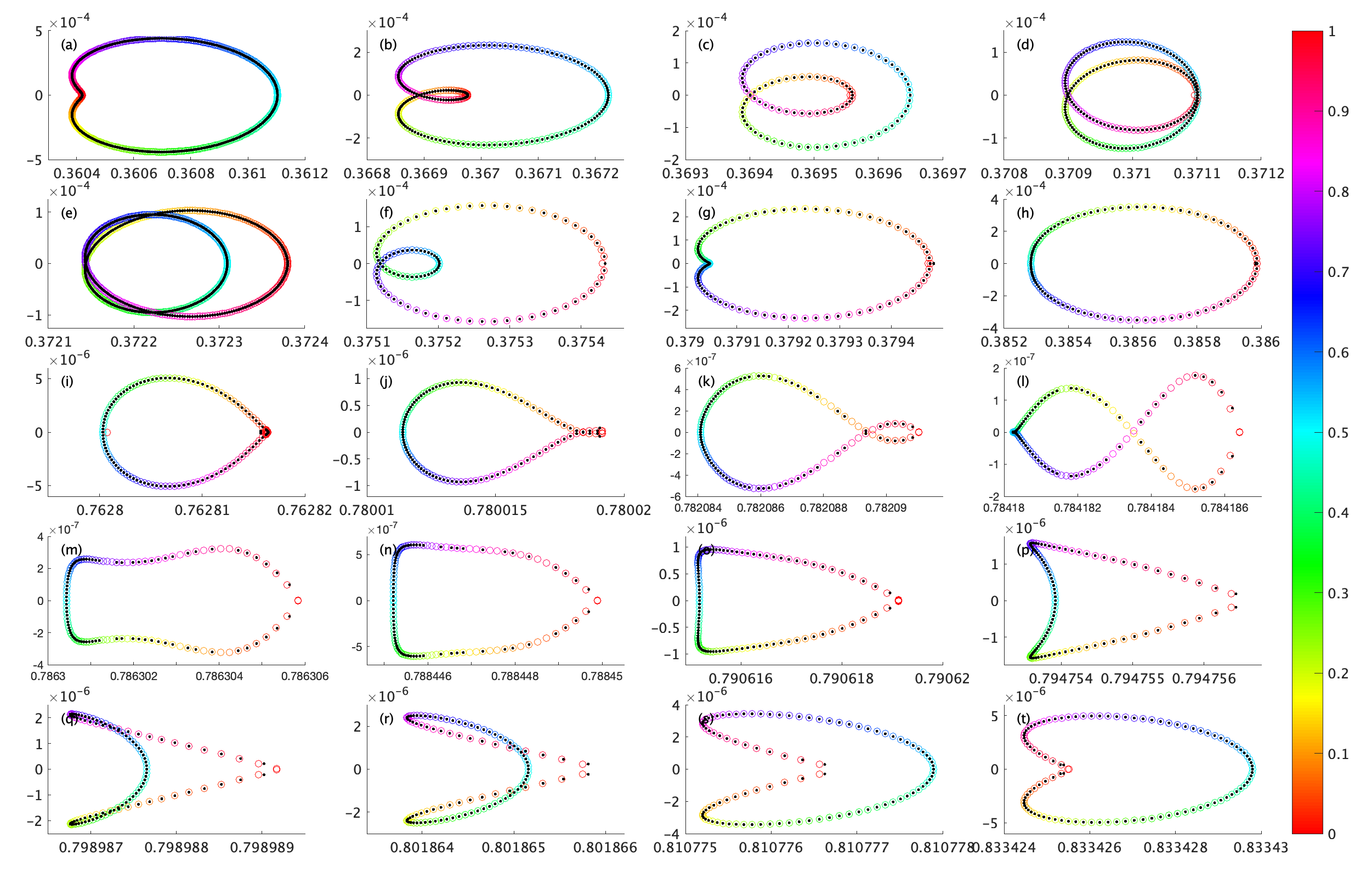}
    \caption{The exchange of dominant eigenvalues for relatively steep waves in an infinitely deep fluid (circles colored by Floquet exponent) and depth $d=100$ (black dots). There is strong agreement for much of this comparison, but for later panels and smaller Floquet exponents, there is larger disagreement. Note the significant shift in the x-axis between Panels (h) and (i) compared to the shift between other adjacent panels. The axis scale changes between each panel.} 
    \label{fig:DeepDominanceExchange}
\end{figure}

    \item As the steepness increases, a second BF instability figure eight is born at the first extremizer of the speed in a secondary Bifurcation A. A comparison between this first recurrence in depth $d=100$ and infinite depth is shown in Fig.~\ref{fig:deepBFReturn}.

    \begin{figure}
    \centering
    \includegraphics[width=\linewidth]{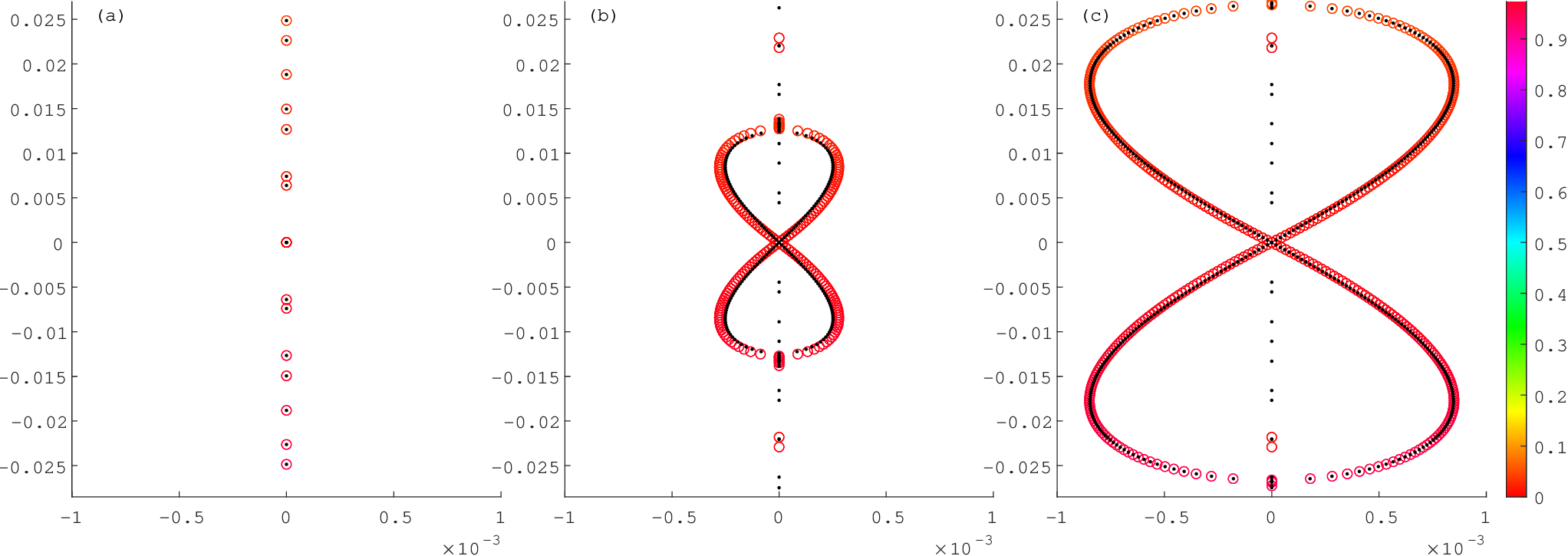}
    \caption{The second occurrence of Bifurcation A in depth $d=100$ (black dots), compared with infinite depth (circles colored by Floquet exponent). Differences are minimal, although Panel (b) demonstrates that the figure eight in depth $d=100$ (dots) is smaller than that in infinite depth at the same speed, indicating that the second occurrence of Bifurcation A in depth $d=100$ is delayed compared to infinite depth, see Fig. \ref{fig:moderateBFRecurrenceDelay}.}
    \label{fig:deepBFReturn}
\end{figure}

\end{enumerate}

Comparing the stability spectra of waves in infinite depth and with those for waves in depth $d=100$, few differences are discernible, especially for Floquet exponents well away from $\mu=0$. 
These differences become more clear as depth decreases, although for sufficiently large values of $d$, the topological changes in the spectra follow the same pattern as in $d=100$. We compare the stability spectra for waves in depth $d=10$ and those in infinite depth, especially examining each of the four bifurcations introduced above.

\begin{enumerate}
    \item There are no discernible differences in the spectra of waves in depth $d=10$ and in depth $d=100$ (and thus in infinite depth) at the hourglass stage in Bifurcation B. The separation from the origin is shown in Fig.~\ref{fig:deepBFSplit10}. 

\begin{figure}
    \centering
    \includegraphics[width=\linewidth]{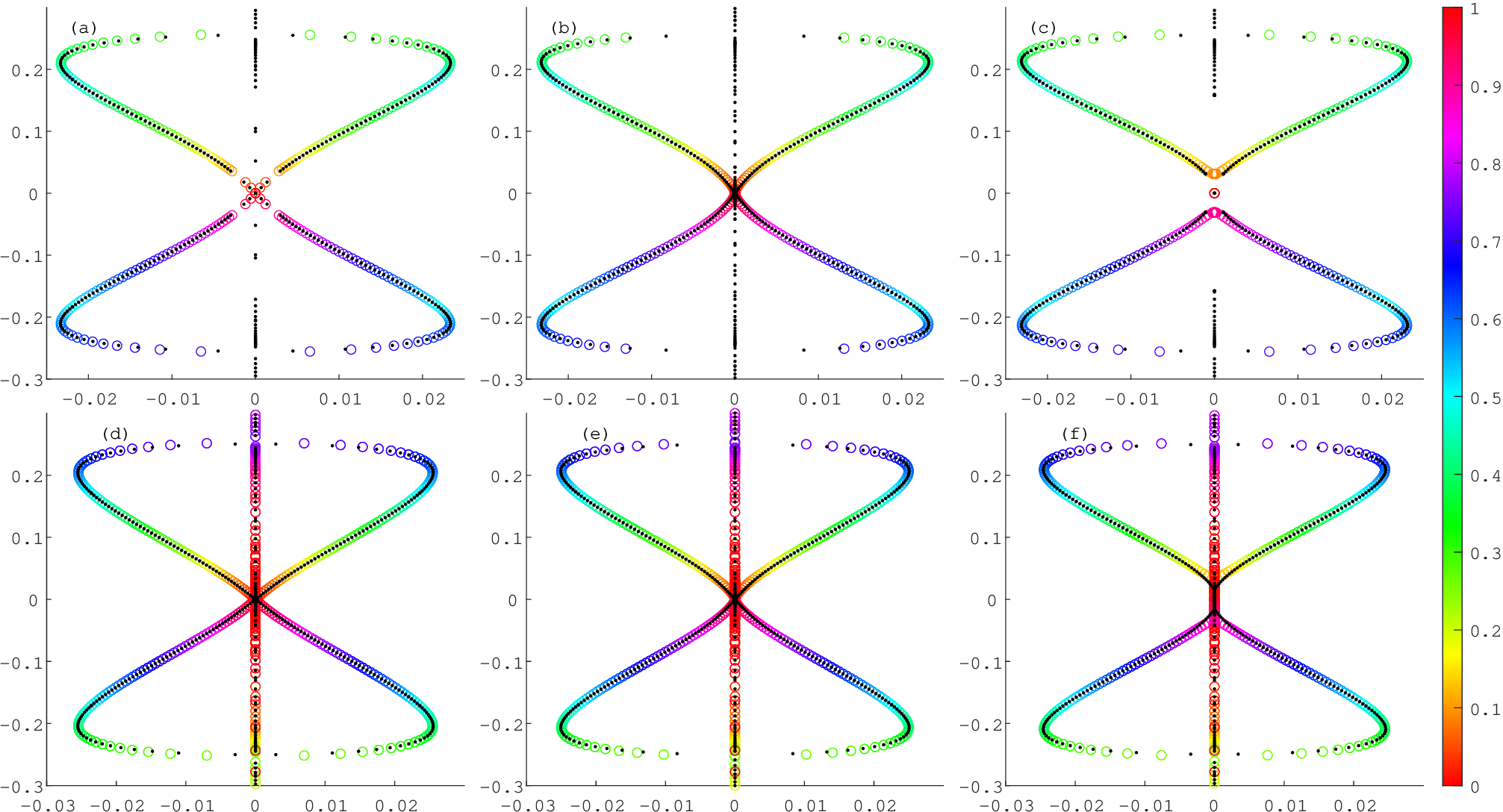}
    \caption{Comparison between infinite depth (circles colored by Floquet exponent) and depth $d=10$ (black dots), for waves near Bifurcation B. The three panels of the top row show the first splitting of the BF instability, while the three panels on the bottom show its second splitting. The axes scale changes between Panels (c) and (d).}
    \label{fig:deepBFSplit10}
\end{figure}


    \item The first notable difference between the stability spectra of waves in depth $d=10$ and their infinite-depth counterparts occurs at Bifurcation C with the birth of anti-periodic eigenvalues in depth 10. This is shown in Fig.~\ref{fig:DeepPeriodDoubleBif10}. This bifurcation is delayed compared to infinite depth, which is visible in how the dotted ring of eigenvalues from depth $d=10$ lies at the interior edge of the circled eigenvalues from infinite depth, shown in all panels of Fig.~\ref{fig:DeepPeriodDoubleBif10}. This difference is most apparent in Panels (a-c).

\begin{figure}
    \centering
    \includegraphics[width=\linewidth]{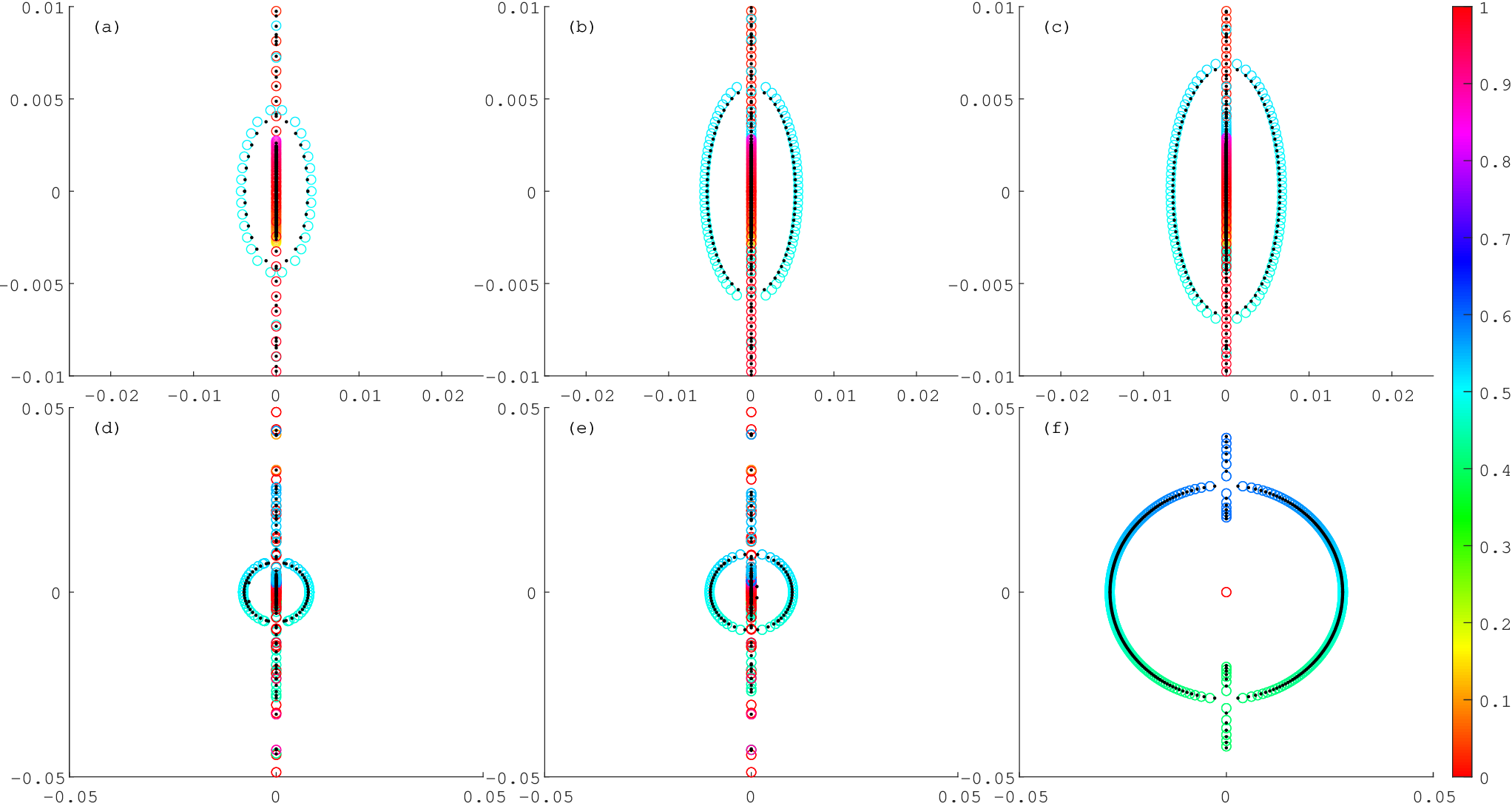}
    \caption{Emergence of instabilities from the origin at the period-doubling bifurcation point as steepness increases in both infinite depth (circles colored by Floquet exponent) and depth 10 (black dots). The three panels of the top row 
    show the stability spectrum near the first period-doubling bifurcation point in infinite depth, and the three panels of the bottom row show the stability spectrum near the second period-doubling bifurcation point in infinite depth. There is a moderate delay in the development of the stability spectrum in depth $d=10$. The axes scale changes between Panels (c) and (d).}
    \label{fig:DeepPeriodDoubleBif10}
\end{figure}
  
    \item Bifurcation D maintains remarkable agreement with the infinite-depth spectrum for waves of $d=10$. This is demonstrated in Fig.~\ref{fig:DeepHamiltonianExtremizer10}. 

    \begin{figure}
    \centering
    \includegraphics[width=\linewidth]{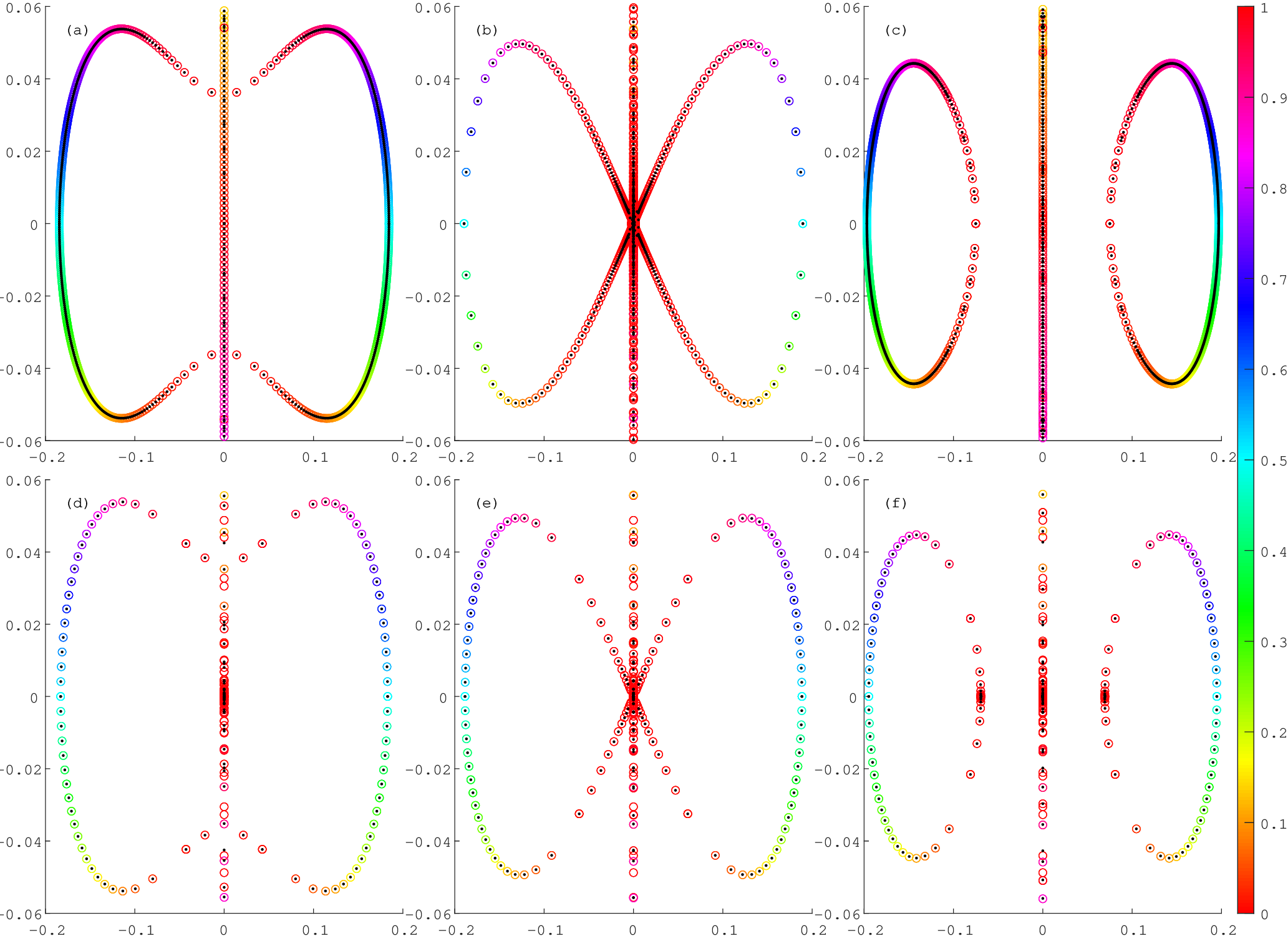}
    \caption{Bifurcation D: The spectrum near the origin is transitioning from the peanut shaped isola of instabilities in Panels (a) and (d) through a figure infinity in Panels (b) and (e), to 
    a pair of isole along the real axis in Panels (c) and (f), in infinitely deep water (circles colored by Floquet exponent) and in $d=10$ (black dots). The top row (Panels (a-c)) shows the transition of the stability spectrum through the first extremizer of the Hamiltonian, and the bottom row (Panels (d-f)) shows the same through the second extremizer of the Hamiltonian.}
    \label{fig:DeepHamiltonianExtremizer10}
\end{figure}
    
    \item As in infinite depth, the co-periodic and anti-periodic eigenvalues are real and they appear to exchange dominance repeatedly as the right isola travels towards infinity. However, this component of the spectrum appears to travel somewhat more slowly along the real axis as steepness is increased, compared to in infinite depth. 
    A comparison between the exchange of dominance in infinite depth and in depth $d=10$ is shown in Fig.~\ref{fig:DeepDominanceExchange10}.

    The top left panel of Fig.~\ref{fig:nearCoperiodicEigDivergence} shows the divergence of the anti-periodic eigenvalue on this bubble. As with the co-periodic eigenvalues discussed in \cite{korotkevich2023superharmonic}, these anti-periodic eigenvalues become unbounded at a rate $\lambda^2\sim 1/(\mathcal{S}_{\max}-\mathcal{S}).$  This indicates that the time evolution problem for initial conditions near the steepest wave may be ill-posed in finite depth, as it is in infinite depth.

    \begin{figure}
    \centering
    \includegraphics[width=\linewidth]{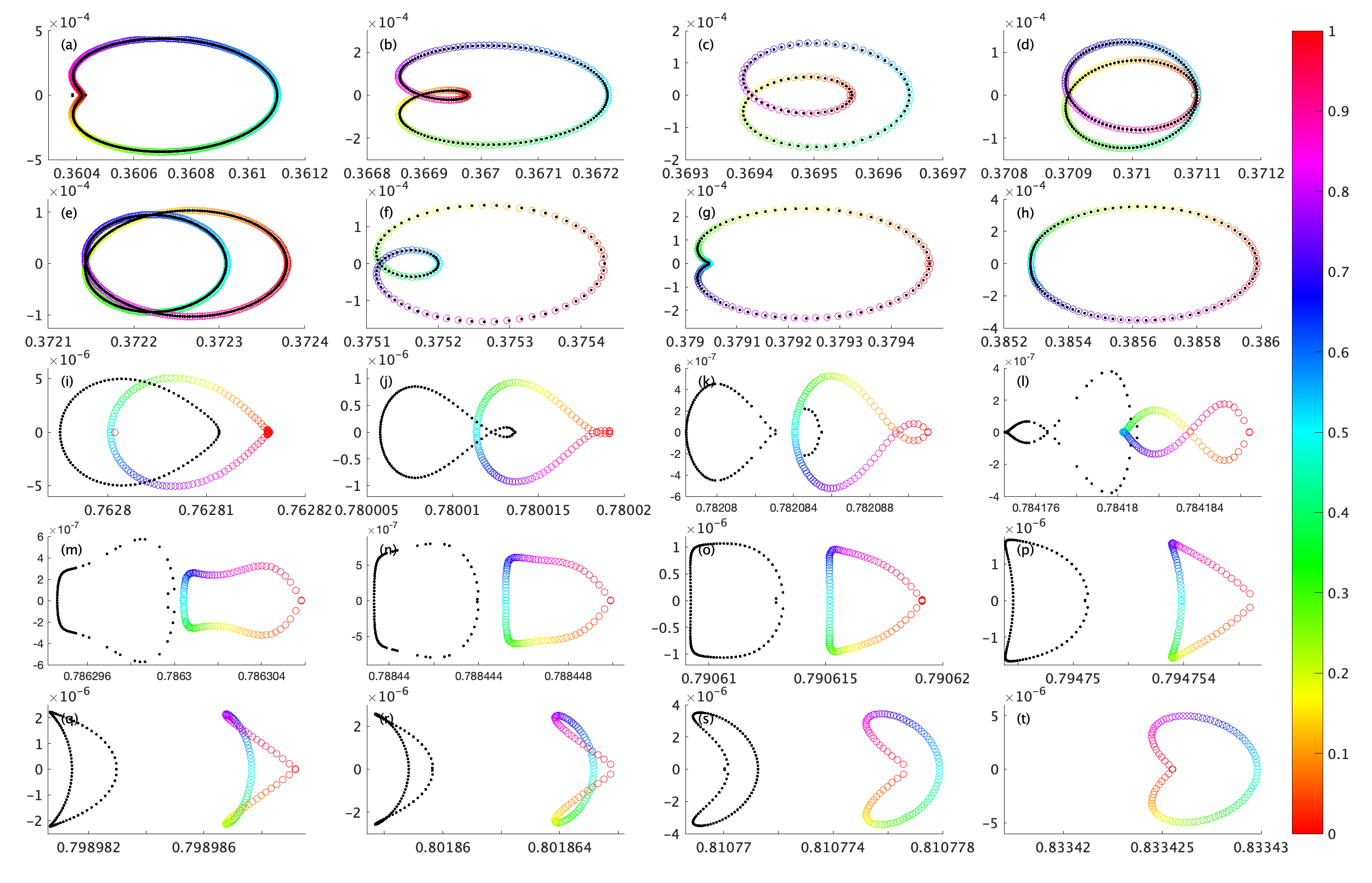}
    \caption{Exchange of dominant eigenvalues in infinite depth (circles colored by Floquet exponent) and depth $d=10$ (black dots). While there is good agreement in the first few panels, as steepness increases, the dotted spectrum lags behind the eigenvalues in infinite depth. in addition, there are qualitative differences, especially in the eigenvalues with small Floquet exponent. Axes change between each panel.}
    \label{fig:DeepDominanceExchange10}
\end{figure}

\begin{figure}
    \centering
    \includegraphics[width=\linewidth]{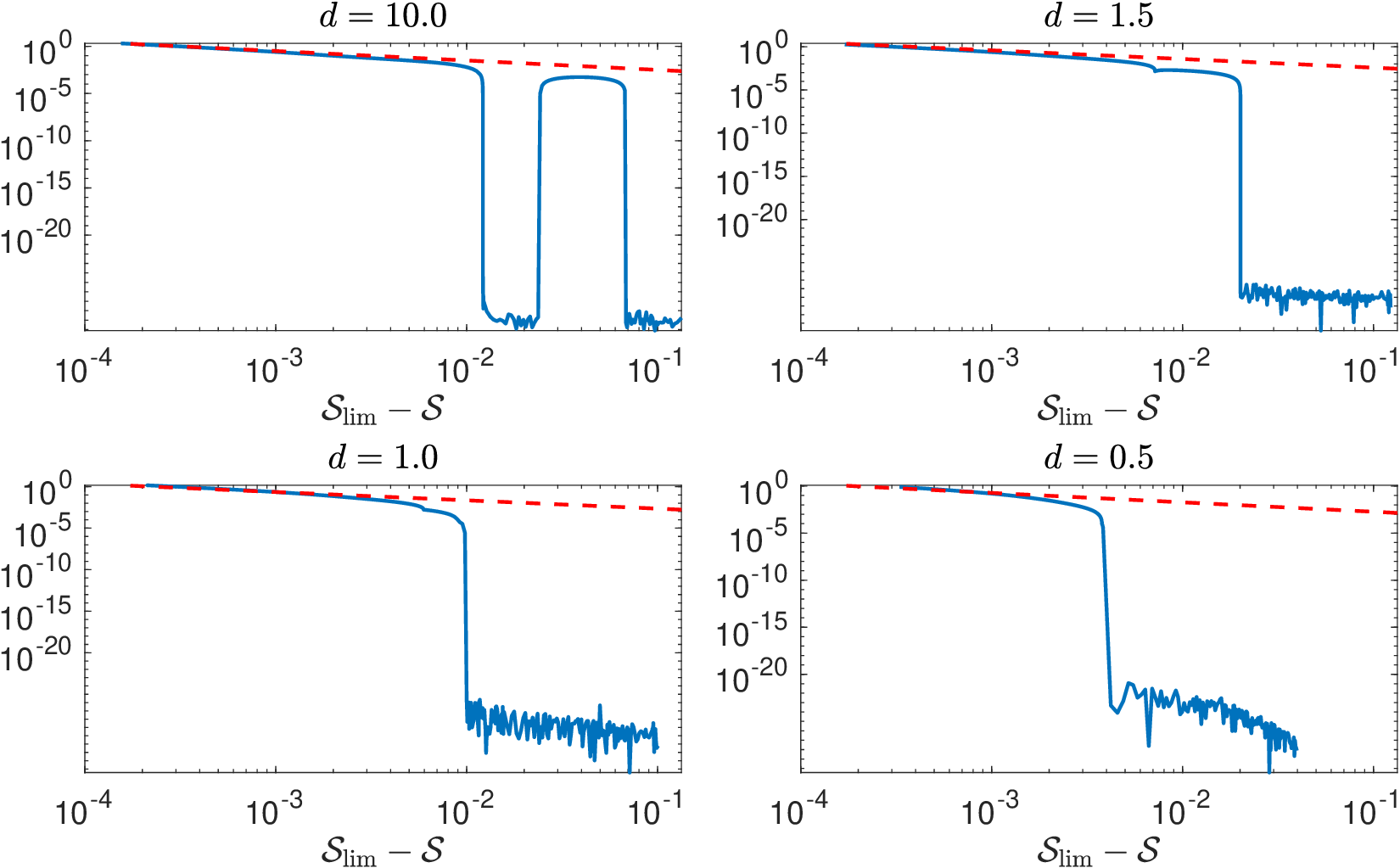}
    \caption{Unbounded growth of anti-periodic eigenvalues as a function of steepness. The solid blue lines plot the real part of this eigenvalue squared, and the dashed red line plots $1/(\mathcal{S}_{\lim}-\mathcal{S}).$ We can see that, as in infinite depth, these eigenvalues approach infinity as the wave approaches the steepest wave, and the rate is independent of depth. From \cite{byrnes2025stokes}, $\mathcal{S}_{\lim}$ is $ 0.141064$ in depth 10, $0.12399$ in depth 1.5, $0.100545$ in depth 1, and $0.058171$ in depth 0.5. Note that the dropoff shown in depth $d=10$ does not exist in depths $0.5$, $1$, and $1.5$ as the antiperiodic eigenvalue is no longer absorbed from the BF remnants to the imaginary axis before Bifurcation C. Instead, there is a discontinuity in the derivative due to Bifurcation C.i.}
    \label{fig:nearCoperiodicEigDivergence}
\end{figure}

    \item This entire bifurcation process repeats, starting with the birth of a second BF figure eight in Bifurcation A {\it after} the first extremizer of the speed. In infinite depth, this recurrence begins {\it at} each extremizer of the speed. In a fluid of finite depth, there is a delay in the start of this recurrence cycle, even in depth $d=10$, as shown in Fig.~\ref{fig:deepBFReturn10}. In fact, the birth of the second Benjamin-Feir figure eight in depth $d=10$ is not shown in Fig.~\ref{fig:deepBFReturn10}. The increase in this delay as depth decreases is illustrated in Fig.~\ref{fig:moderateBFRecurrenceDelay}. 
    This delay may be linked  to the difference between $\hat{H}_\mu$ and $\hat{T}_\mu$ for small Floquet exponents $\mu$. 
    Nevertheless, we observe that the Benjamin-Feir instability recurs {\it after} (not {\it at}) each extremizer of the speed in every depth tested.

\begin{figure}
    \centering
    \includegraphics[width=\linewidth]{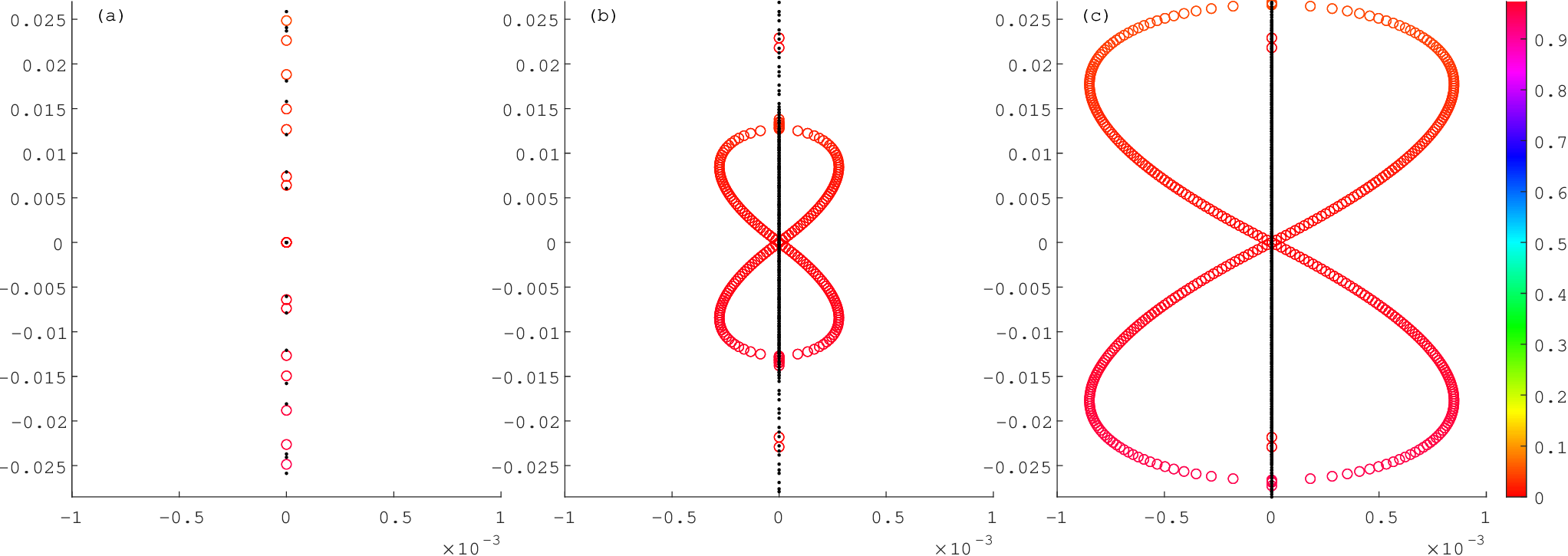}
    \caption{Second occurrence of Bifurcation A in infinite depth (circles colored by Floquet exponent) and depth 10 (black dots). Note that there are no eigenvalues with non-zero real part shown from depth 10 in any panel: the second birth of the BF instability occurs at an even higher steepness. This delay is shown explicitly in a number of depths in Fig.~\ref{fig:moderateBFRecurrenceDelay}}
    \label{fig:deepBFReturn10}
\end{figure}
\end{enumerate}



\begin{figure}
    \centering
    \includegraphics[width=\linewidth]{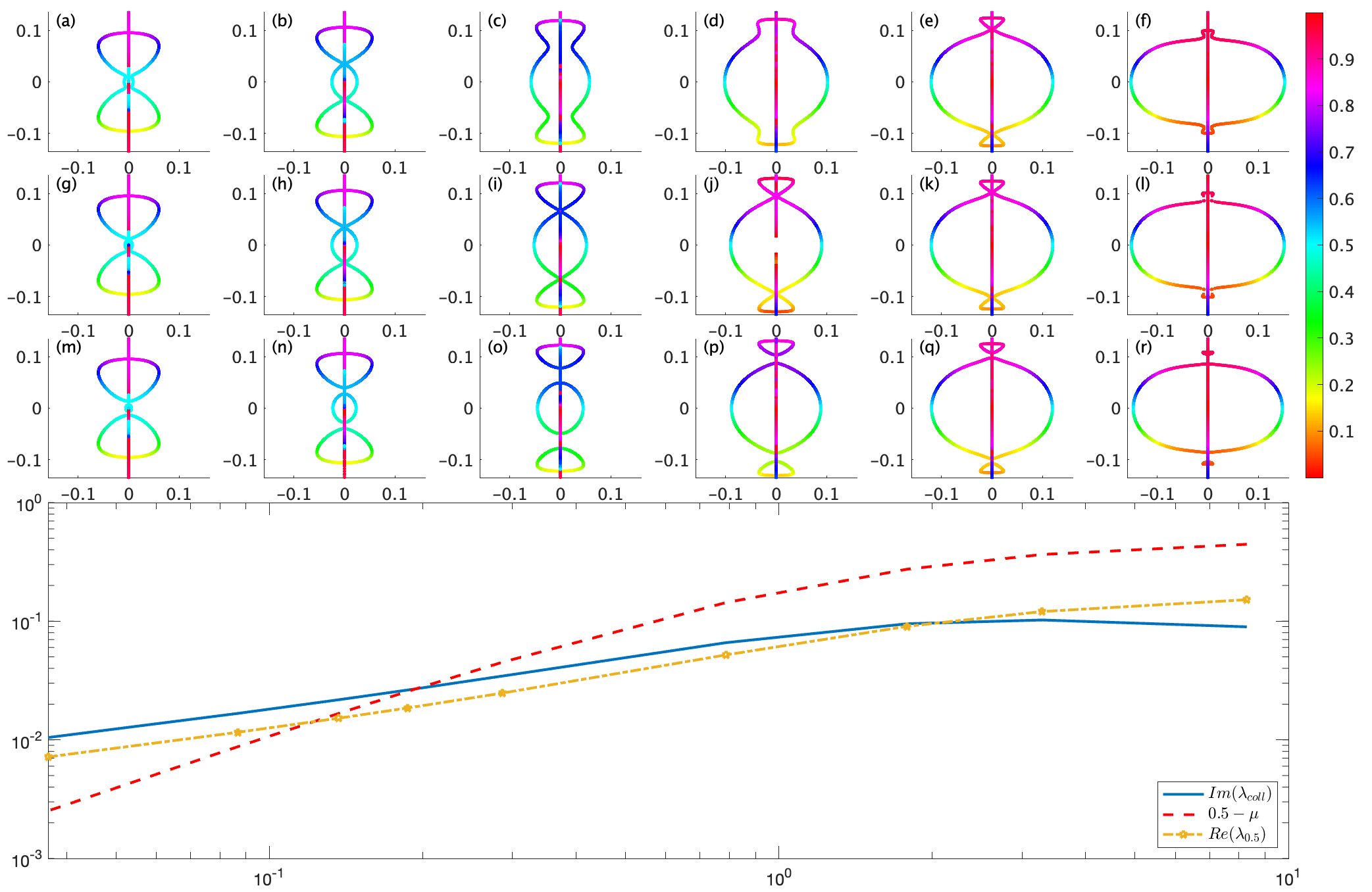}
    \caption{The transition in which remnants of the split BF instability merges with the isola of instabilities which emerges from the origin at the first period-doubling point. The top row (Panels (a-f)) depicts the stability spectra shortly after the mergers, the middle row (Panels (g-l)) depicts the stability spectra at the point of merger, and the bottom row (Panels (o-r)) depicts the stability spectra just before the point of merger. From left to right, the spectra shown corresponds to depths $d = 1.75$ (Panels (a), (g), (m)), $d = 2$ (Panels (b), (h), (n)), $d = 2.5$ (Panels (c), (i), (o)), $d = 3.5$ (Panels (d), (j), (p)), 5 (Panels (e), (k), (q)), and $d = 10$ (Panels (f), (l), and (r)). As depth is decreased, the BF remnants eventually retain dominance through the merger, and the magnitude of the real instability associated with anti-periodic perturbations at the point of merger decreases to zero. The bottom panel plots the imaginary part and Floquet exponent of the eigenvalues where the remnants of the Benjamin-Feir instability collide with the isole of instabilities which emerges from the origin in Bifurcation C. Also plotted is the magnitude of the real eigenvalue corresponding to an anti-periodic eigenfunction at the point of collision. {These three quantities decay to zero as the depth $d$ approaches $1.713\ldots$.}}
    \label{fig:DeepTransitionVariance}
\end{figure}

As depth decreases further there are no immediate topological changes. However, there are significant changes in the transition from the BF instability to the stability spectrum of each extremizer of the Hamiltonian. These are demonstrated in Fig.~\ref{fig:DeepTransitionVariance}. Specifically, the isola of instabilities which emerges from the origin (and thus the real, anti-periodic eigenvalue) dominates the remnants of the BF instability when they merge in deep water. In shallower water, the BF remnants retain dominance through this merger. 
In sufficiently shallow water, this decrease in the magnitude of the real anti-periodic instability at the point of merger leads directly to a second type of transition between the BF instability and the stability spectra of each extremizer of the Hamiltonian. This transition is discussed in more detail in the next section.

\section{The Benjamin-Feir Instability in Moderate Depth}\label{sec:Benjamin-Feir in Moderate Depths} 

The change in the stability spectrum of a Stokes wave as steepness increases is significantly different in a shallower fluid than the deep-water transition discussed in Section \ref{sec:Benjamin-Feir in Deep Water}. Specifically, the transition from the hourglass stage to the period-doubling bifurcation point is significantly altered. The new transition is described below.

\begin{enumerate}
    \item The anti-periodic eigenvalues, which in infinite depth are absorbed into the imaginary axis from the remnants of the BF instability between Bifurcations B and C, are no longer able do so, see events 4-5 in the enumerated evolution in the spectrum in depth 100 in Section \ref{sec:Benjamin-Feir in Deep Water}. Instead, the BF remnants begin to approach each other as two pairs of anti-periodic eigenvalues reach towards each other across the real axis. This deforms each BF remnant into a non-convex, bean-like shape, shown in Panel (d) of Fig.~\ref{fig:moderateSpecEvolve}.
    
    \item The anti-periodic eigenvalues collide on the real axis, with the curves of eigenvalues containing them developing a corner at the collision point, see Panel (e) of Fig. \ref{fig:moderateSpecEvolve}. We label the birth of such real anti-periodic eigenvalues as Bifurcation C.i.
    
    \item As the steepness continues to increase, the anti-periodic eigenvalues separate along the real axis, moving away from the collision point in opposite directions. This results in an oval around the origin surrounded by another bean-shaped curve, as shown in Panels (f-h) of Fig. \ref{fig:moderateSpecEvolve}. These two loops of eigenvalues contain four real, anti-periodic eigenvalues. 
    
    \begin{figure}
    \centering
    \includegraphics[width=\linewidth]{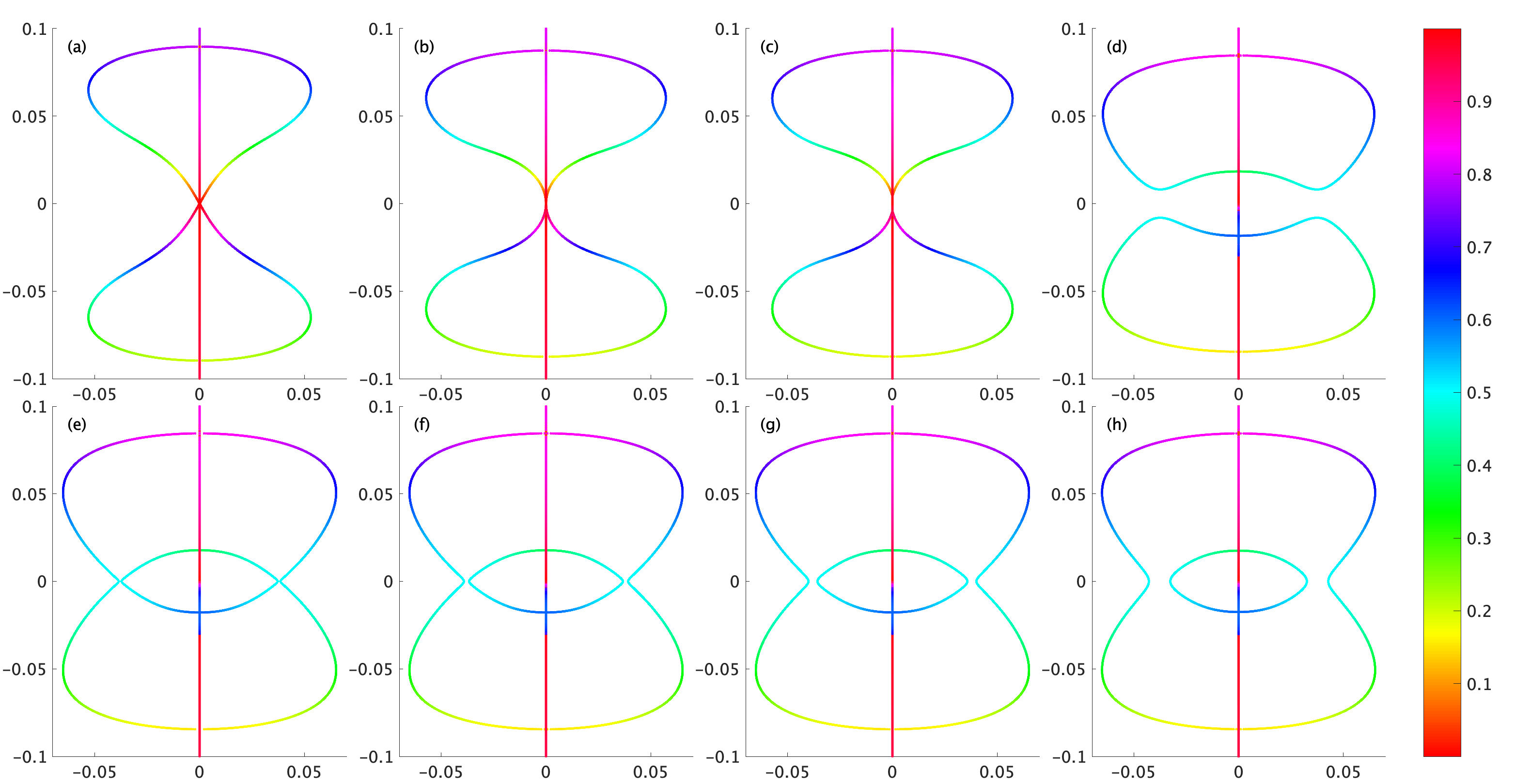}
    \caption{Transition from the BF instability figure eight to the creation of a positive real eigenvalue in depth $d=1.5$, demonstrating Bifurcation C.i. These real eigenvalues arise from the collision of two pairs of complex-conjugate eigenvalues with anti-periodic eigenfunctions on the real axis.
    Panel (e) shows the stability spectrum at the steepness where this collision occurs. Figure~\ref{fig:moderateAntiperiodicEigs} traces the evolution of the four anti-periodic eigenvalues seen in these panels as a function of steepness.}
    \label{fig:moderateSpecEvolve}
\end{figure}
    
    \item Next, the inner oval 
    shrinks into the origin. As it does so, the range of Floquet exponents that parametrizes it becomes increasingly localized around $\mu=0.5$. The real anti-periodic eigenvalues are the last to be absorbed into the imaginary axis at the first period-doubling bifurcation point. Note that the anti-periodic eigenvalues merge into the imaginary axis at the origin, whereas the rest of this spectral curve collapses onto the axis away from the origin. 
    This bifurcation in the spectrum is shown in Fig.~\ref{fig:moderatePeriodDoubling}. This transition in the stability spectrum is labeled as Bifurcation C.ii. 
    
    \begin{figure}
    \centering
    \includegraphics[width=\linewidth]{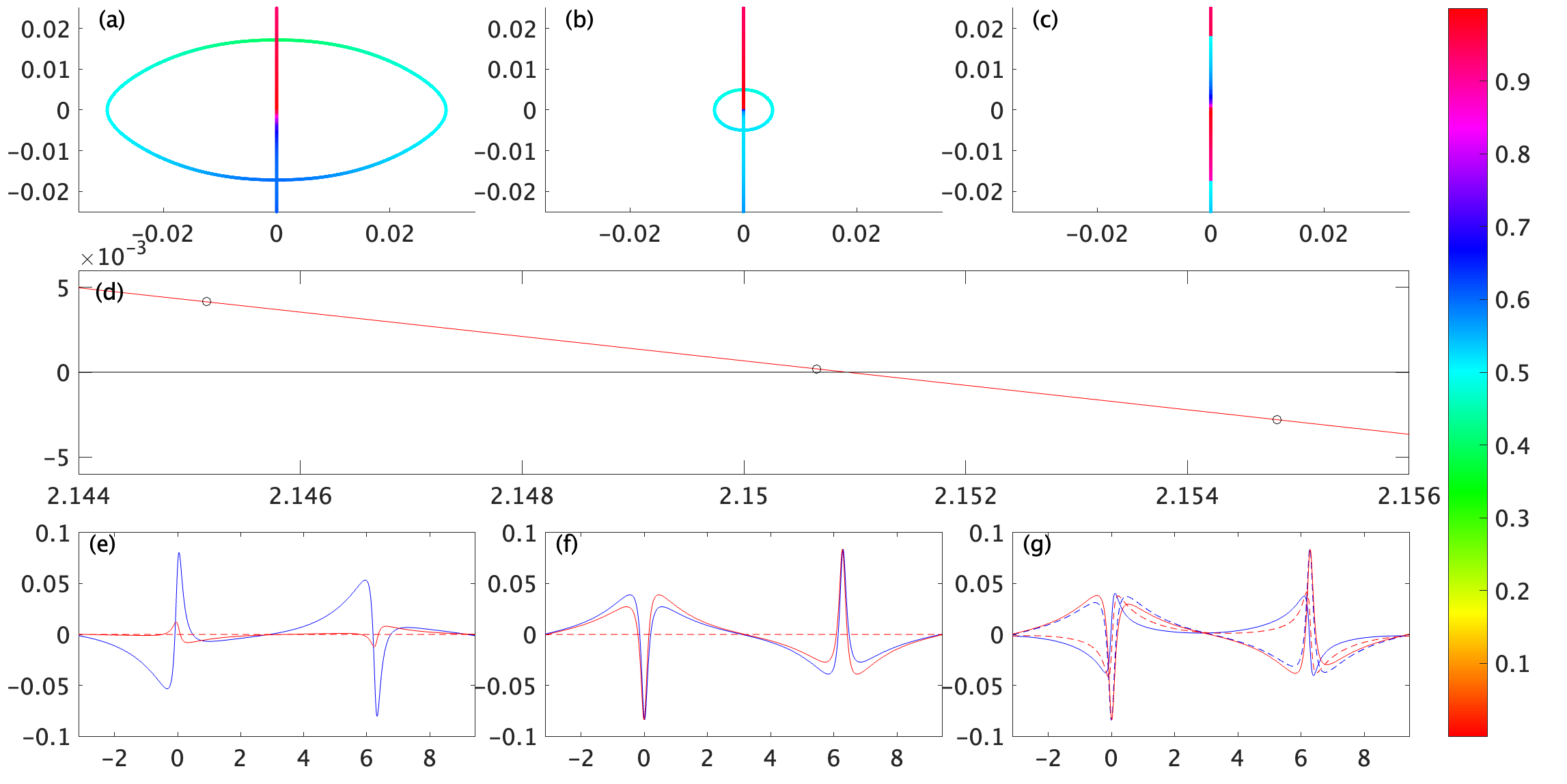}
    \caption{Panels (a-c): Change in the stability spectrum near the origin in depth $d=1.5$ through a period-doubling bifurcation, demonstrating Bifurcation C.ii. Panel (d): Eigenvalues of the Jacobian $\hat{S}_{1,0.5}(y)$. Circles correspond to the waves whose spectra are shown in Panels (a-c), with each circle corresponding to the wave whose spectrum is immediately above it. Panels (e-g): Real (solid) and imaginary (dashed) parts of the two anti-periodic eigenfunctions corresponding to the eigenvalues closest to the origin for the waves whose spectra are shown in Panels (a-c). While the eigenvalues are real (shown in Panels (a) and (b)), so are the eigenfunctions (shown in Panels (e) and (f)). Further, the eigenfunctions appear to approach linear dependence in Panel (f), indicating that there may be one generalized eigenfunction in the subspace of the generalized kernel of (\ref{eq:genEvalProbFloq}) associated with anti-periodic eigenfunctions. Panel (g) demonstrates that the anti-periodic eigenfunctions cease to be real once their eigenvalues are imaginary.}
    \label{fig:moderatePeriodDoubling}
\end{figure}

\end{enumerate}

\begin{figure}
    \centering
    \def\svgwidth{0.95\textwidth}
\begingroup%
  \makeatletter%
  \providecommand\color[2][]{%
    \errmessage{(Inkscape) Color is used for the text in Inkscape, but the package 'color.sty' is not loaded}%
    \renewcommand\color[2][]{}%
  }%
  \providecommand\transparent[1]{%
    \errmessage{(Inkscape) Transparency is used (non-zero) for the text in Inkscape, but the package 'transparent.sty' is not loaded}%
    \renewcommand\transparent[1]{}%
  }%
  \providecommand\rotatebox[2]{#2}%
  \newcommand*\fsize{\dimexpr\f@size pt\relax}%
  \newcommand*\lineheight[1]{\fontsize{\fsize}{#1\fsize}\selectfont}%
  \ifx\svgwidth\undefined%
    \setlength{\unitlength}{499.99994713bp}%
    \ifx\svgscale\undefined%
      \relax%
    \else%
      \setlength{\unitlength}{\unitlength * \real{\svgscale}}%
    \fi%
  \else%
    \setlength{\unitlength}{\svgwidth}%
  \fi%
  \global\let\svgwidth\undefined%
  \global\let\svgscale\undefined%
  \makeatother%
  \begin{picture}(1,0.60036985)%
    \lineheight{1}%
    \setlength\tabcolsep{0pt}%
    \put(0,0){\includegraphics[width=\unitlength,page=1]{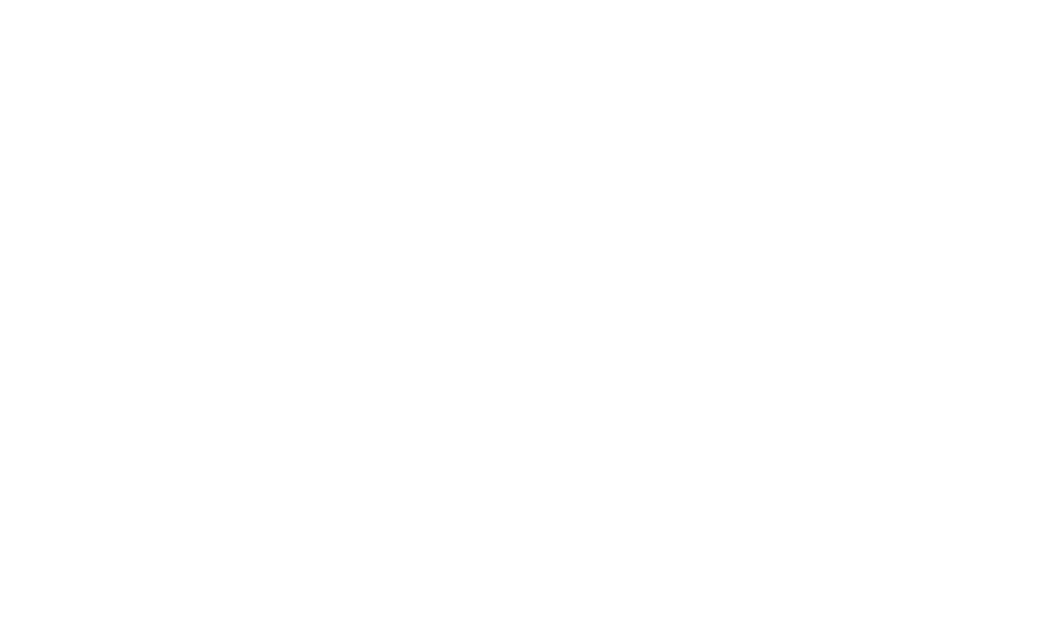}}%
    \put(0.47537753,0.14551203){\makebox(0,0)[lt]{\lineheight{1.25}\smash{\begin{tabular}[t]{l}H\end{tabular}}}}%
    \put(0.44684723,0.4598321){\makebox(0,0)[lt]{\lineheight{1.25}\smash{\begin{tabular}[t]{l}H\end{tabular}}}}%
    \put(0.47574846,0.31647193){\makebox(0,0)[lt]{\lineheight{1.25}\smash{\begin{tabular}[t]{l}C.ii\end{tabular}}}}%
    \put(0.60397229,0.31541248){\makebox(0,0)[lt]{\lineheight{1.25}\smash{\begin{tabular}[t]{l}C.i\end{tabular}}}}%
    \put(0,0){\includegraphics[width=\unitlength,page=2]{witharrows.pdf}}%
    \put(0.34881983,0.31639867){\makebox(0,0)[lt]{\lineheight{1.25}\smash{\begin{tabular}[t]{l}C.i\end{tabular}}}}%
    \put(0,0){\includegraphics[width=\unitlength,page=3]{witharrows.pdf}}%
  \end{picture}%
\endgroup%

    \caption{Evolution as a function of increasing steepness  of anti-periodic eigenvalues (Floquet exponent $\mu = 0.5$) in depth $d = 1.5$, from the birth of eigenvalues with non-trivial real part in a Hamiltonian Hopf bifurcation at steepness $\mathcal{S} = 0.1038$ (marked by the blue dots labeled H) to the absorption of a pair of anti-periodic eigenvalues into the origin at steepness $\mathcal{S} = 0.1169$ (Bifurcation C.ii, blue dot at the origin). This figure also shows the birth of two pairs of purely real eigenvalues at steepness $\mathcal{S} = 0.1168$ through Bifurcation C.i (blue dots on the real axis). 
    Beginning positions are marked by black dots, final positions by grey dots.}
    \label{fig:moderateAntiperiodicEigs}
\end{figure}

As steepness is increased through Bifurcation C.i, four real eigenvalues are born from two collisions of (previously complex) eigenvalues along the real axis, see Panels (d) and (e) of Fig.~\ref{fig:moderateSpecEvolve}. 
A similar bifurcation occurs in the transverse stability problem of the NLS soliton, as shown in Fig.~4.d of \cite{deconinck2006transverse}. Figure~\ref{fig:moderateAntiperiodicEigs} shows the change in the antiperiodic eigenvalues through the first of these transitions, colored by steepness.

\begin{figure}
    \centering
    \includegraphics[width=\linewidth]{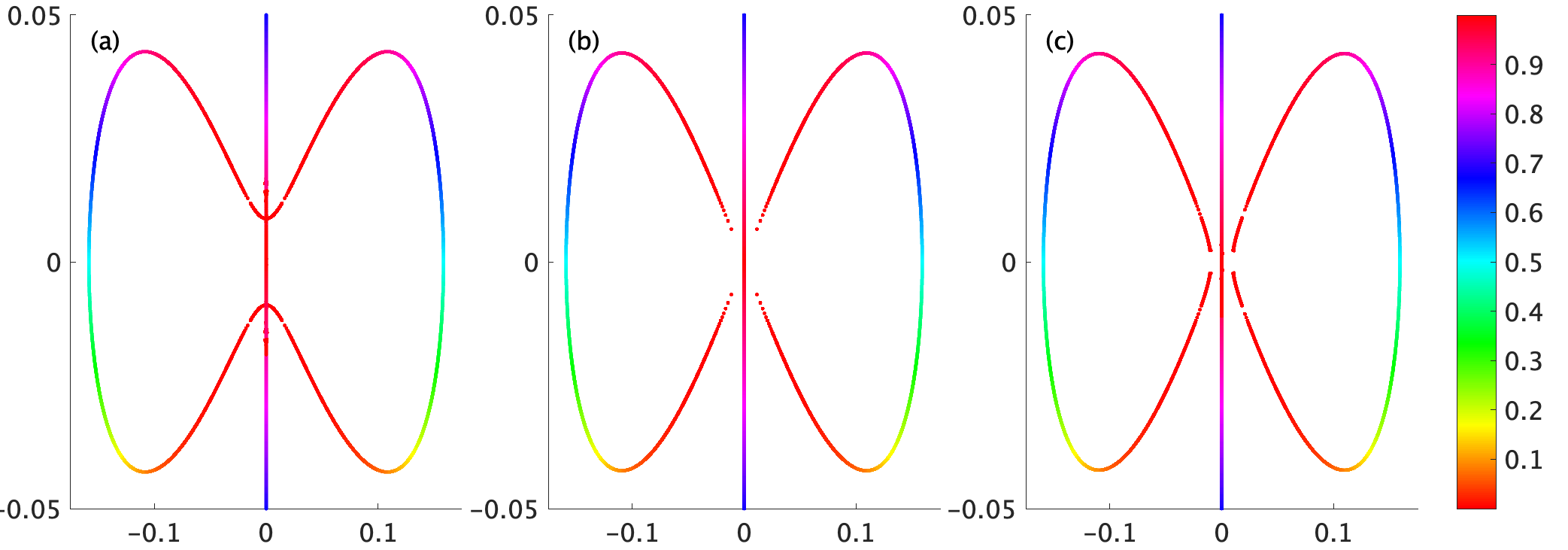}
    \caption{Bifurcation D in depth $d = 1.5$. Panel (a) shows a wave with steepness slightly less than that of the extremizer of the Hamiltonian. Panel (b) shows the spectrum of an extremizer of the Hamiltonian, and Panel (c) shows the spectrum of a wave with steepness slightly higher than that of the extremizer of the Hamiltonian. Unlike the evolution of the spectra through the period-doubling bifurcation point, this is relatively similar to the deep water spectra.}
    \label{fig:moderateInfinity}
\end{figure}

While Bifurcation C has been replaced by Bifurcations C.i-C.ii and the interior ring of instabilities formed in Bifurcation C.i now disappears into the origin at the period-doubling bifurcation point, the remaining outer ring follows much the same scenario as in infinite depth. That is, it begins by smoothing out near the real axis before a figure infinity forms in  Bifurcation D at the first extremizer of the Hamiltonian. As in infinite depth and in a deep fluid of finite depth, this figure infinity is comprised of eigenvalues with every Floquet exponent. 
The figure infinity splits as steepness increases, and two ovals of instabilities form, as in deep water. Figure~\ref{fig:moderateInfinity} shows this behavior. 
These two ovals of instability travel along the real axis as in infinite depth, exchanging dominance much as in depth $d=10$. These eigenvalues become unbounded at the same rate as in depth 10 and infinite depth, as shown in the top right panel of Fig.~\ref{fig:nearCoperiodicEigDivergence}.

\begin{figure}
    \centering
    \includegraphics[width=
    \linewidth]{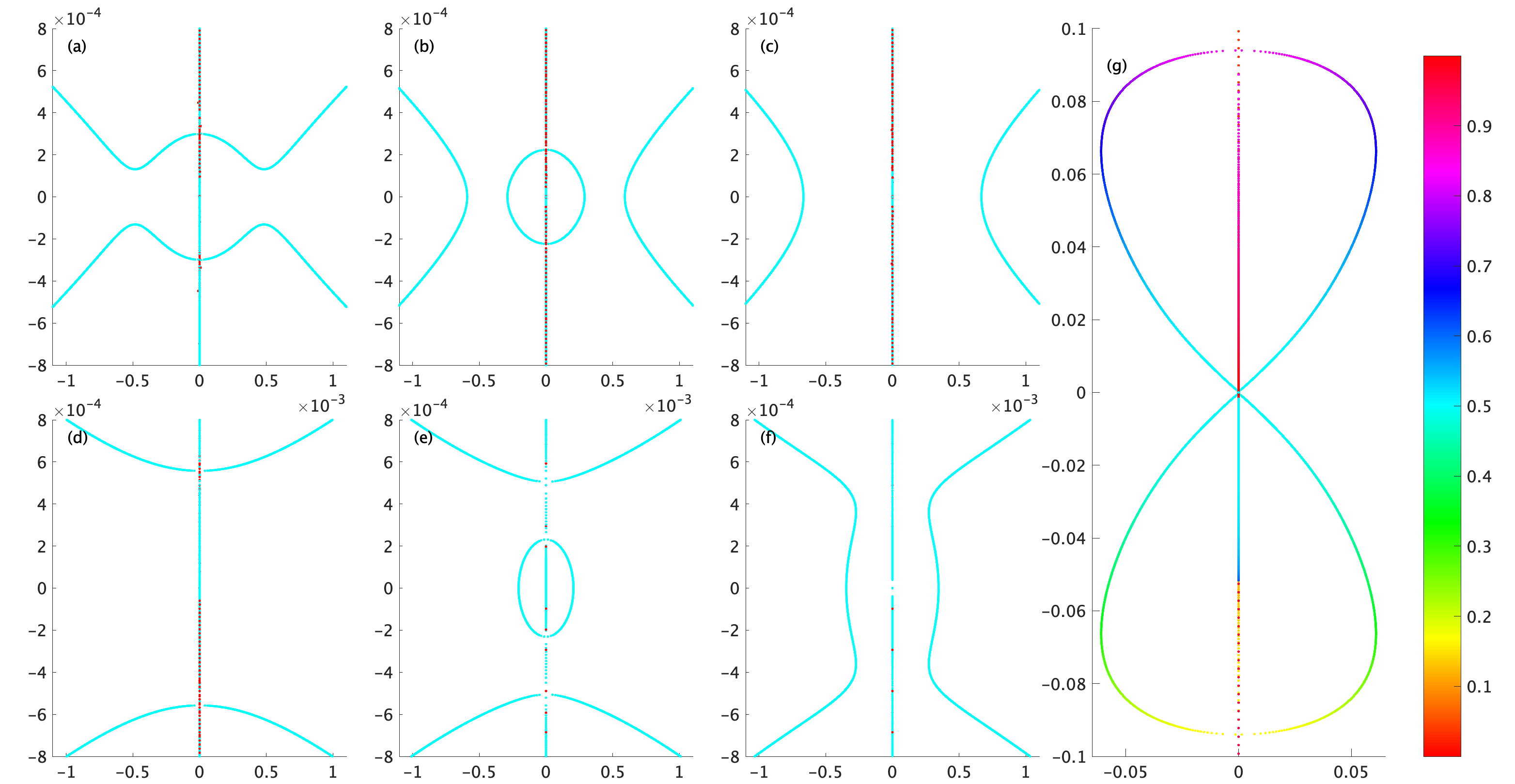}
    \caption{Plot of spectra slightly before and after the critical depth $d_0=1.7132\ldots$. 
    Panels (a-c) demonstrate the evolution of the stability spectrum in depth $d=1.71279\ldots<d_0$ and Panels (d-f) demonstrate this in depth $d=1.71274\ldots>d_0$. In depth $d=1.71279\ldots$, the deep water transition occurs and Bifurcation C is observed in Panel (b), whereas in depth $d=1.71274\ldots$, the moderate depth transition occurs, leading to Bifurcation C.i in Panel (e) and Bifurcation C.ii in Panel (f). Panel (g) zooms out on the stability spectrum in Panel (e). The formation of a figure eight with nearly anti-periodic eigenvalues at its cross is close to happening. Not visible on this plot due to scaling is that the spectral curves near the origin in Panel (g) form 60 degree angles to each other, as they do in Bifurcation D. The axis scale changes between Panel (f) and every other panel.}
    \label{fig:17127Conjecture}
\end{figure}

In deep water the period-doubling bifurcation points correspond to the birth of real, anti-periodic instabilities in Bifurcation C, whereas in sufficiently shallow water a period-doubling bifurcation point corresponds to their absorption into the imaginary axis in Bifurcation C.ii. Because of the analytic dependence of the water wave problem with respect to $\gamma$ and depth $d$, we expect the stability spectrum to be continuous with respect to these parameters. In particular, following the curve of period-doubling bifurcation points as a function of depth, we expect to find a transition point between these two behaviors. For the first period-doubling bifurcation point, it appears this occurs at a dimensionless depth of $d = 1.7132\ldots$. The second such transition point occurs in a slightly deeper fluid. The stability spectrum near these transition points approaches a figure eight, reminiscent of the BF instability, except that the cross at the origin is comprised of nearly anti-periodic eigenvalues. This behavior is shown in Fig.~\ref{fig:17127Conjecture}. We conjecture that such a figure eight exists at each transition point, and that at such a point the subspace of the generalized kernel of (\ref{eq:genEvalProbFloq}) corresponding to anti-periodic perturbations is at least four dimensional. As steepness is increased through such a point, it seems that four complex, anti-periodic eigenvalues collide at the origin, which results in the birth of two real and two imaginary anti-periodic instabilities.

\begin{figure}
    \centering
    \includegraphics[width=\linewidth]{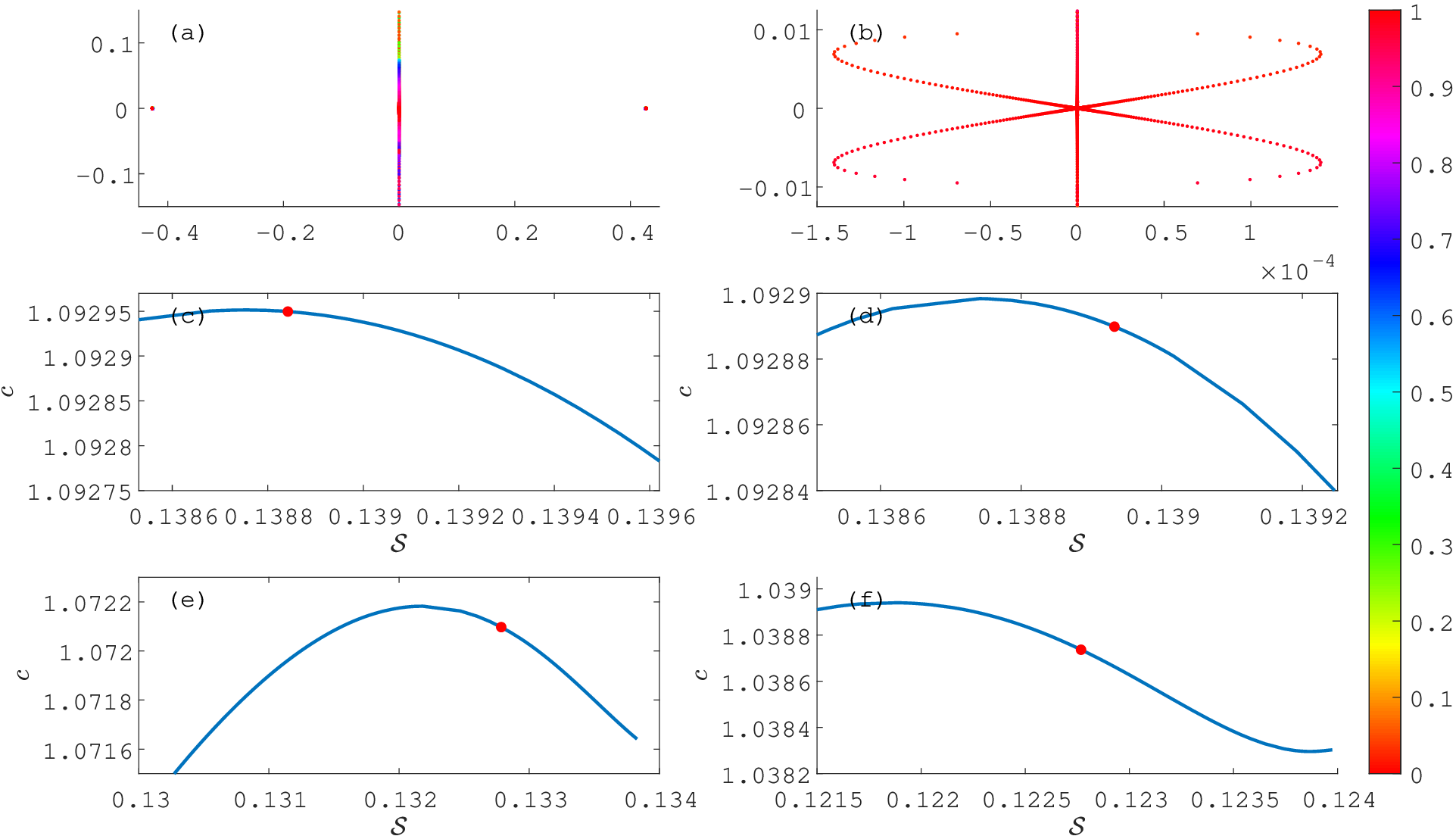 }
    \caption{Panels (a-b): Stability spectrum at the second birth of the BF instability in depth $d=1.5$, with various rescalings. The two red ``dots" in Panel (a) correspond to the localized instabilities born at the first extremizer of the Hamiltonian. Panels (c-f): Steepness of the wave where BF's second birth occurs, plotted as a solid red dot on the blue bifurcation curve of speed $c$ as a function of steepness $\mathcal{S}$, in depths $d=10$ (Panel (c)), $d=5$ (Panel (d)), $d=2$ (Panel (e)), and $d=1.5$ (Panel (f)). In each depth, this occurs after the first extremizer of the speed, and as depth decreases, this second birth appears more delayed.}
    \label{fig:moderateBFRecurrenceDelay}
\end{figure}

\section{The Benjamin-Feir Instability in Low Depth}\label{sec:Shallow Water}

It is well known that waves of small amplitude in water of dimensionless depth $d > 1.363\dots$ are susceptible to the BF instability \cite{benjamin1967instability,whitham1967non}. A recent result shows that Stokes waves traveling in a fluid with $d=1.363\ldots$ are susceptible to this instability too \cite{berti2023critical}. The resulting BF instability figure eight is thinner than in a deeper fluid, with the first contribution to the eigenvalues' real part occurring at a higher order in the perturbation expansion. In fact, the asymptotics provided in \cite{berti2023critical} indicates that sufficiently steep waves are susceptible to this instability, even slightly beneath the small-amplitude instability threshold. We compute waves in dimensionless depth $d < 1.363\dots$ in part to examine these results numerically. 

\begin{figure}
    \centering
    \includegraphics[width=\linewidth]{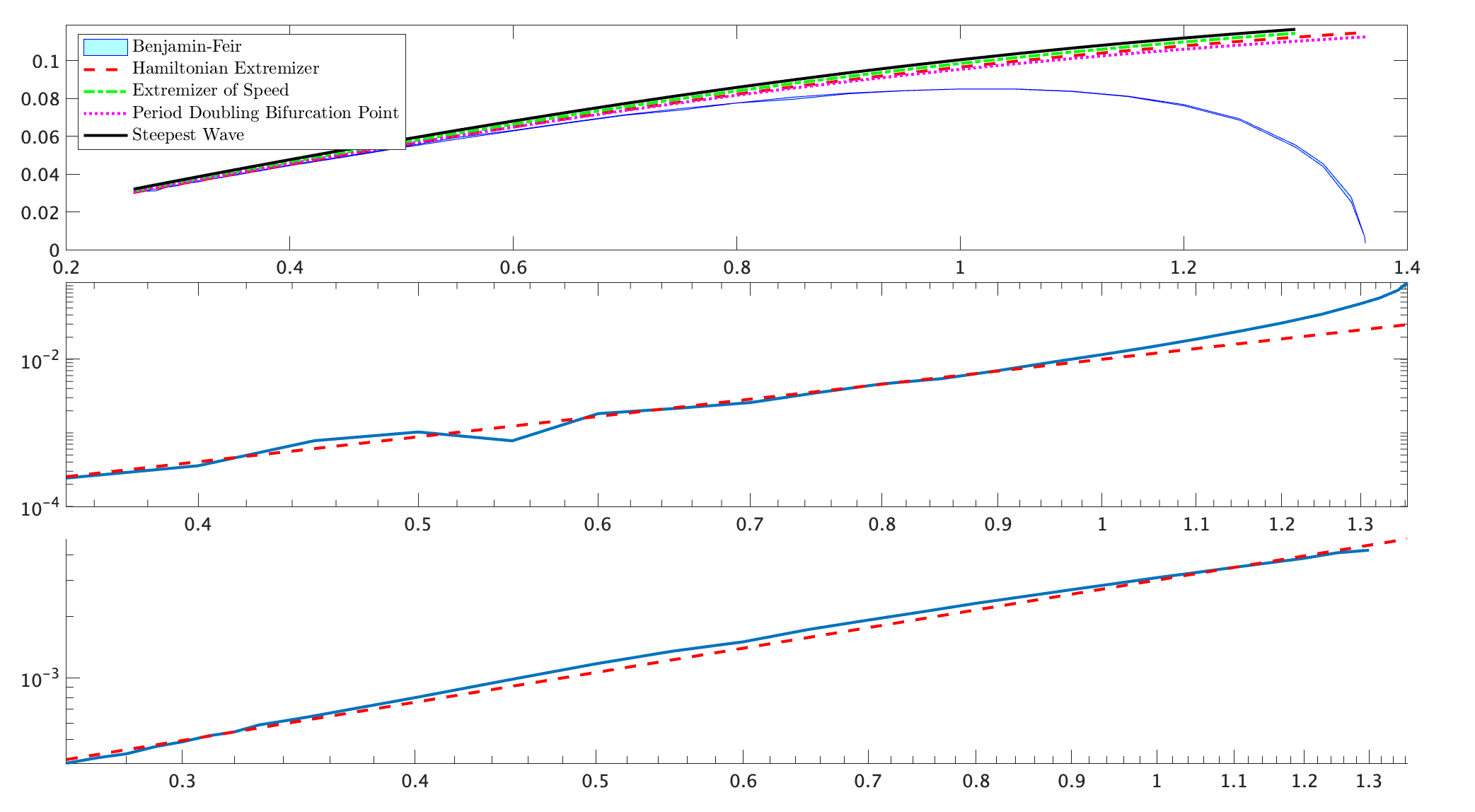}
    \caption{Top: Steepness at which the BF instability is born in a fluid of low depth, compared with the steepnesses of the various other bifurcations in the spectrum. Middle: Steepness of the first extremizer of the hamiltonian minus the steepness of Benjamin-Feir's birth, on log-log axes (solid blue line). Also plotted as a red dashed line is $0.01d^{3.5}$, demonstrating that we expect the BF instability to be born before the first extremizer of the Hamiltonian, but to get arbirtrarily close to it in a shallow fluid.
    Bottom: Steepness of the first extremizer of the speed minus the steepness of the first period-doubling bifurcation point (solid blue line). Also plotted as a dashed red line is the quantity $0.003d^{1.5}$, dmeonstrating that we expect the period doubling bifurcation point (and thus the splitting of benjamin-Feir) to occur born before the first extremizer of the speed, but that these two points become arbirtrarily close to in a shallow fluid.}
    \label{fig:BFBirthCurve}
\end{figure}

It appears a BF-like instability is found in every depth, as long as the wave is sufficiently steep. Further, while the steepness at which the BF figure eight is born is not a monotone function of the depth $d$, the ratio of this steepness to the steepness of the first extremizer of the Hamiltonian appears to be monotone. We plot this ratio of steepnesses as a function of depth $d$ in Fig.~\ref{fig:BFBirthCurve}. It appears that this ratio approaches a constant less than 1 as $d\to 0$. Based on these results, we conjecture that there exist Stokes waves in every finite depth $d > 0$ that are unstable with respect to the BF instability. 

\begin{figure}
    \centering
    \includegraphics[width=\linewidth]{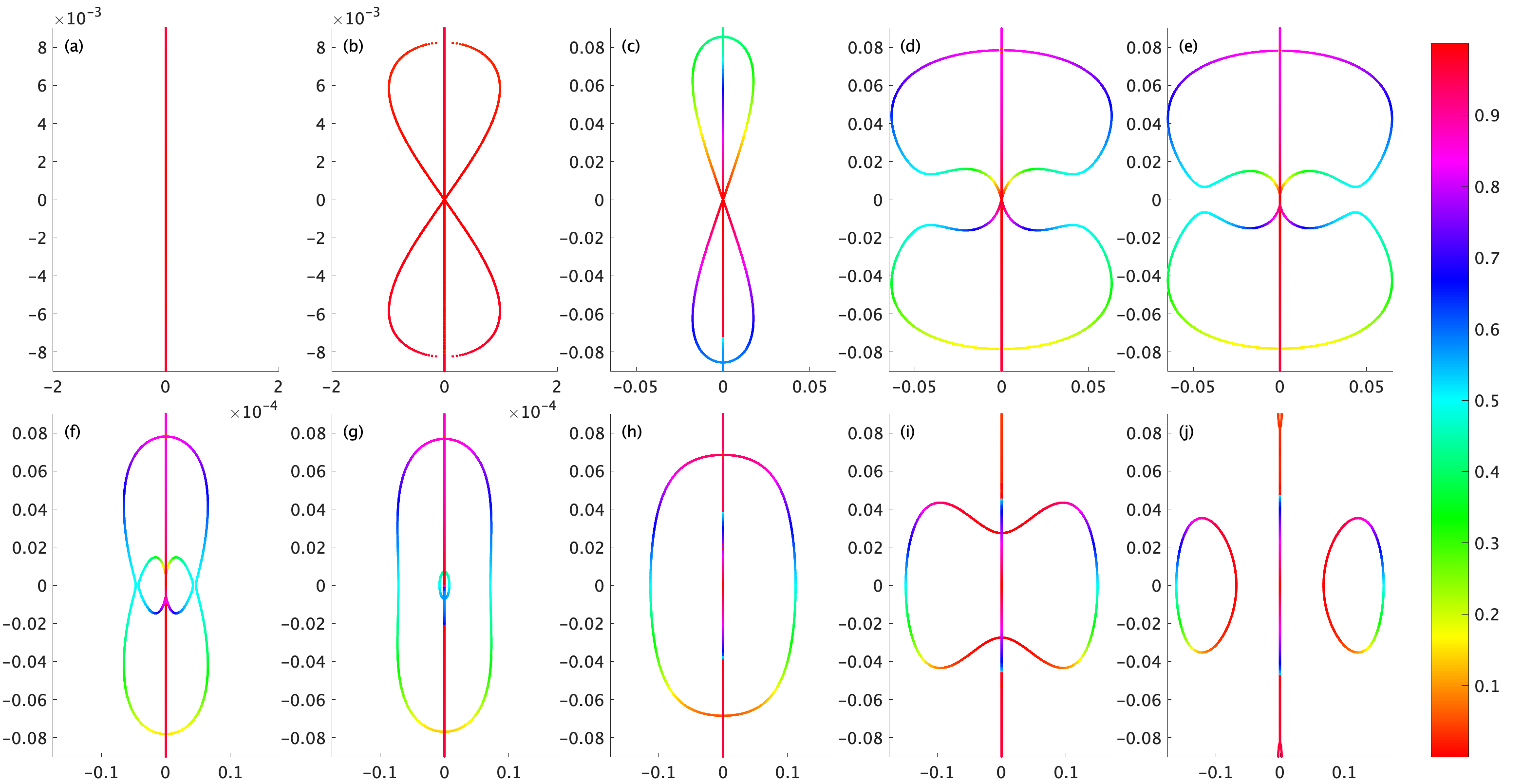}
    \caption{Evolution of the stability spectrum in depth 1.35. The only difference from the bifurcations which occur in a deeper fluid is shown in Panels (a) and (b), which demonstrate the slight delay in the birth of the BF instability. The axis scale changes between Panels (b) and (c) and between Panels (e) and (f)}
    \label{fig:shallowTransitionModerate}
\end{figure}

\begin{figure}
    \centering
    \includegraphics[width=\linewidth]{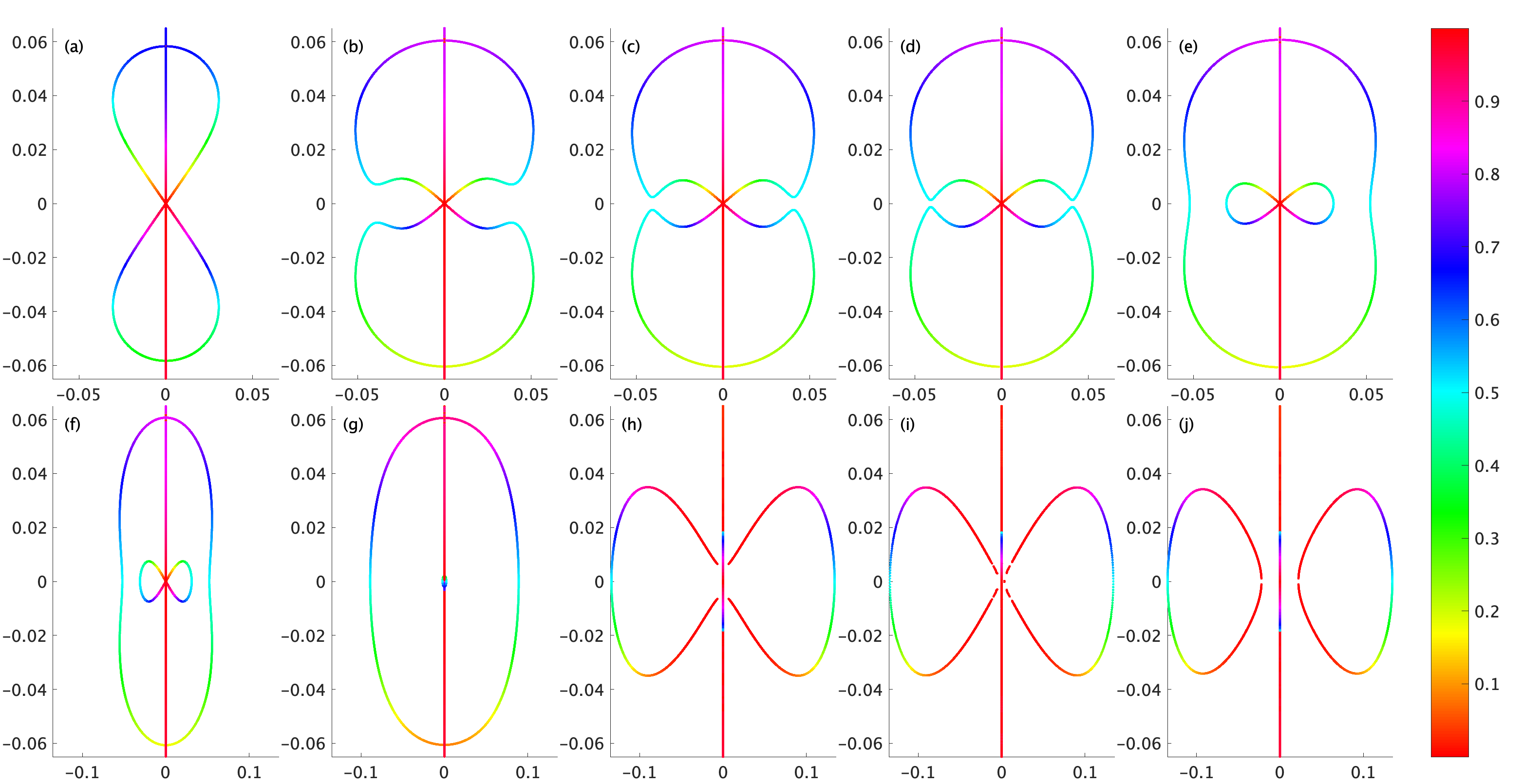}
    \caption{Transition from the birth of the BF instability through the first extremizer of the Hamiltonian in depth $d=1$. Panel (d) shows the birth of purely real anti-periodic eigenvalues in Bifurcation C.i. Panel (i) shows  Bifurcation D, happening when the steepness reaches the first extremizer of the Hamiltonian. The cross at the origin splits in Bifurcation B between Panels (f) and (g), which is shown in Fig.~\ref{fig:shallowTransition1Zoom}. The axis scale changes between Panels (e) and (f).}
    \label{fig:shallowTransition1}
\end{figure}

\begin{figure}
    \centering
    \includegraphics[width=\linewidth]{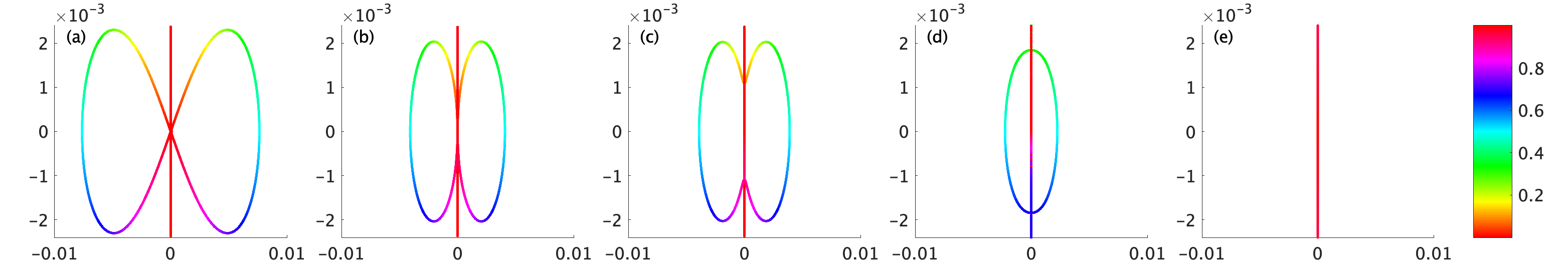}
    \caption{Splitting of the cross of eigenvalues from the origin in Bifurcation B and disappearance of real anti-periodic eigenvalues into the origin in Bifurcation C.ii shown in depth 1. Panel (a) is a zoom into the origin for the spectrum of a wave whose steepness is between that of the wave used to generate Panels (f) and (g) in Fig.~\ref{fig:shallowTransition1}. Panel (e) is a zoom into the origin of Panel (h) in Fig.~\ref{fig:shallowTransition1}.}
    \label{fig:shallowTransition1Zoom}
\end{figure}

For steep waves in a fluid of depth slightly below the critical depth, the transition between a BF instability and the birth of real co-periodic instabilities at the first extremizer of the Hamiltonian is identical topologically to that of a wave in depth slightly above the threshold: see Fig.~\ref{fig:shallowTransitionModerate}. However, in a fluid of depth less than 
$d=1.341\ldots$, the BF figure eight fails to split from the origin before the birth of real, antiperiodic unstable eigenvalues. In other words, Bifurcation C.i precedes Bifurcation B. This results in a persistent figure infinity centered at the origin, surrounded by another oval of instabilities, as shown in Panel (e) of Fig.~\ref{fig:shallowTransition1}. As with the figure infinity which occurs at each extremizer of the Hamiltonian, each lobe of this curve is parameterized by the full interval of Floquet exponents, $\mu \in [0,1)$. The cross of the figure infinity eventually splits in Bifurcation B, before the remainder of the figure infinity is fully absorbed into the origin in Bifurcation C.ii at the first period-doubling bifurcation point, as shown in Fig.~\ref{fig:shallowTransition1Zoom}. As in a deeper fluid, the remaining ring of instabilities proceeds to form a second figure infinity in Bifurcation D at the first extremizer of the Hamiltonian, which splits into two ovals of instability that travel along the real axis, as shown in Panels (h-j) of Fig.~\ref{fig:shallowTransition1}. As with a deeper fluid, the localized instabilities born at the extremizer of the Hamiltonian appear to become unbounded as the steepest wave is approached, even in shallow water, see the bottom two Panels of Fig.~\ref{fig:nearCoperiodicEigDivergence}. 
Our computations suggest that the growth rate approaches $\infty$ as $\lambda^2\sim 1/(\mathcal{S}_{\lim}-\mathcal{S})$, independent of depth. As in deeper fluids, this entire process appears to recur, starting with Bifurcation A after each extremizer of the speed (and thus each extremizer of the bifurcation parameter $\gamma$, see \cite{aghaev2027}). 

\begin{figure}[tb]
    \centering
    \includegraphics[width=\linewidth]{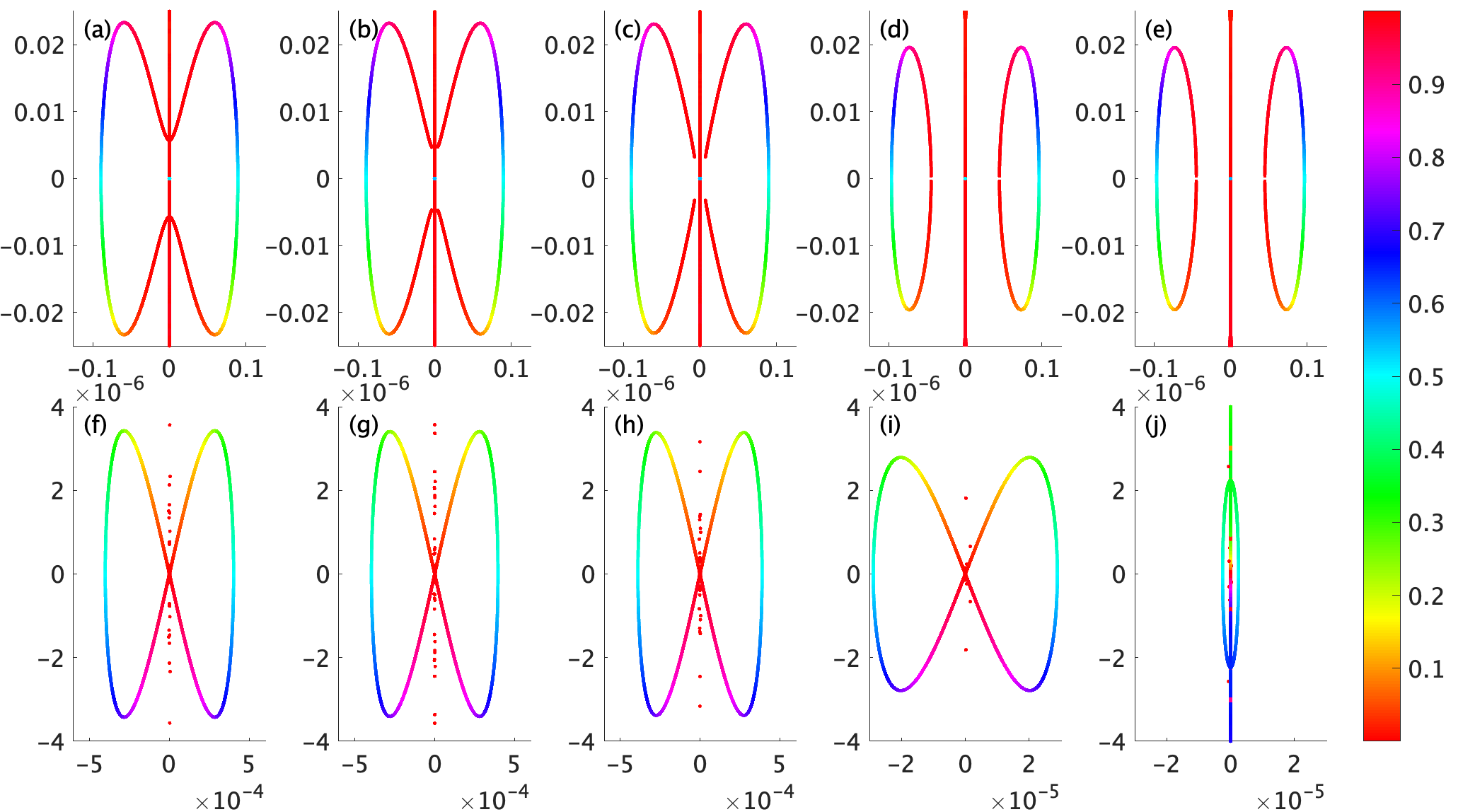}
    \caption{The birth of real co-periodic eigenvalues in Bifurcation D at the first extremizer of the Hamiltonian in depth $d=0.5$. The top row (Panels (a-e)) shows the full spectrum near the origin, whereas the bottom row (Panels (f-j)) zooms in on the figure-infinity remnant of the birth of real, anti-periodic eigenvalues. This figure infinity does not split until the steepness  significantly exceeds that of the {first} extremizer of the Hamiltonian, shown in Panel (j). That is, in this depth, Bifurcation D precedes Bifurcations B and C.ii. The axis scale changes between Panels (e) and (f) as well as between Panels (i) and (j)}
    \label{fig:shallowWaterTransition2}
\end{figure}

As depth continues to decrease, the steepness of the wave at which Bifurcation C.ii happens (the first period-doubling bifurcation point), increases relative to the steepness where Bifurcation D (the extremizer of the Hamiltonian) occurs. The same is true for the steepness at which Bifurcation B (where the cross at the origin splits) happens. In fact, both of these bifurcations in the spectrum eventually occur for waves steeper than the first extremizer of the Hamiltonian. This results in waves whose stability spectrum includes a figure infinity in addition to either a ring of nearly anti-periodic instabilities or a second, smaller figure infinity centered at the origin in a sufficiently shallow fluid. The second of these behaviors is demonstrated in Fig.~\ref{fig:shallowWaterTransition2}, which shows the changes in the stability spectrum as steepness increases in depth $d=0.5$. 

We only present results in depths exceeding $d=0.25$, as our numerical algorithm loses accuracy for tall waves when the depth is too small. This is related to two factors. First is the worsening of the conditioning of the eigenvalue problem \eqref{eq:genEvalProbFloq}. As $h\to0$, $\|\hat{T}_\mu\|_\infty$ and $\|(-\hat{R}\partial_u)^{-1}\|_\infty$ grow as $\mathcal{O}(h^{-1}\mu^{-1})$ and $\mathcal{O}(h^{-1}\mu^{-2})$ respectively. The second issue is that the stability spectrum near the origin is often associated with a size 2 (Bifurcations A, B, C, C.ii) or 4 Jordan block (Bifurcation D) in the stability spectrum's generalized kernel. Thus perturbations to \eqref{eq:genEvalProbFloq} of the order $\epsilon$ can be magnified to errors in the eigenvalues of order $\sqrt{\epsilon}$ or even $\epsilon^{1/4}$. Since the Stokes wave solutions at which Bifurcations A-D occur requires an increasing number of Fourier modes as depth decreases, decreasing depth decreases the accuracy of the Stokes wave solutions \cite{byrnes2025stokes} and thus, even more drastically, their stability spectra.  Combined with the small scale at which many of these bifurcations occur in small depth, it becomes fiendishly difficult to compute the stability spectrum accurately in sufficiently shallow water.

Nonetheless, we wish to understand the spectrum near the origin of steep waves traveling on a fluid of ever smaller depth. In particular, we are curious if there are further changes in the ordering of Bifurcations A-D as the depth approaches zero. We conjecture that the first period-doubling extremizer always occurs before the first extremizer of the speed, and this is always preceded by the splitting of the BF instability figure eight's cross from the origin. Note that computing the eigenvalues of the Jacobian $\hat{S}_1(y)$ is significantly simpler than computing eigenvalues of the generalized eigenvalue problem \eqref{eq:genEvalProbFloq}. 
Further, the steepness of the extremizers of the speed was computed in previous work~\cite{byrnes2025stokes}.
At each period-doubling bifurcation point, it is necessary that the kernel of $\hat{S}_{1,0.5}(y)$ is non-trivial. Then, to see if the first period-doubling bifurcation point occurs after the first extremizer of the speed it suffices to plot the relative steepness of these waves as a function of the depth. Figure~\ref{fig:BFBirthCurve} demonstrates that the first period-doubling bifurcation point precedes the first extremizer of the speed in every depth we have studied. The figure also provides evidence that the first period-doubling bifurcation point always occurs at a wave less steep than the first extremizer of the speed. 

\section{Conclusion}\label{sec:Conclusion}

\begin{figure}[tb]
\def\svgwidth{0.7\textwidth}
\begin{center}
    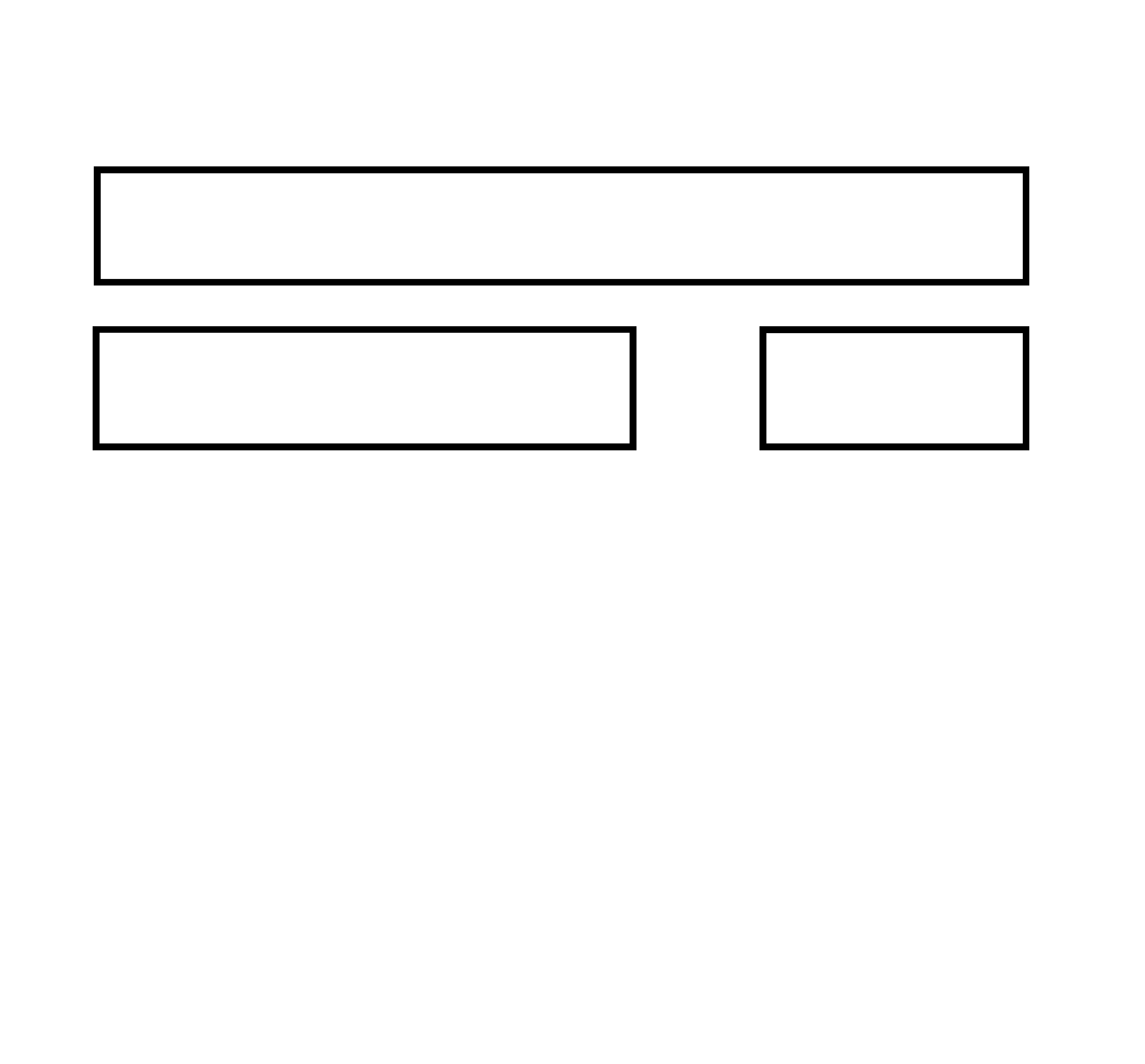
    \caption{\la{fig:flowchart} An overview of the bifurcation sequences reported. All arrows are to be read as ``is followed by" All rectangular boxes correspond to the bifurcations described in the text. Bifurcation D (blue boxes) corresponds to the extremizer of the Hamiltonian, and Bifurcations C, C.ii (grey) correspond with the period-doubling bifurcation points. Unlike in infinite depth, Bifurcation A corresponds with neither the extremizers of the speed $c$ nor the extremizers of the bifurcation parameter $\gamma$. It never occurs before these extremizers as steepness is increased. Similarly, the correspondence between Bifurcation $B$ and the roots of a specific integral quantity shown in infinite depth \cite{dyachenko2026recurrent} does not hold in finite depth. An integral quantity whose zeros or extremizers are connected to the occurence of bifurcation C.i is not known to us.}
    \label{fig:FlowChart}
\end{center}
\end{figure}

We have used a matrix-free numerical approach to efficiently compute the stability spectrum of high-steepness Stokes waves associated with subharmonic perturbations, extending the results of \cite{dyachenko2023quasiperiodic} to finite depth. It appears that the topology of the stability spectrum near the origin between any two extremizers of the speed undergoes six possible bifurcations. Aside from a single bifurcation becoming two in sufficiently shallow water, the primary difference is that the possible ordering of these bifurcations may be altered as depth changes. The five observed orderings of the bifurcations are shown in Fig~\ref{fig:FlowChart}. We conjecture these are the only possible orderings of the bifurcations in the stability spectrum. 

The six possible bifurcations are: 

\begin{itemize}

\item {\bf Bifurcation A}: the birth of the Benjamin-Feir instability, 

\item {\bf Bifurcation B}: the splitting of the Benjamin-Feir instability's cross from the origin, 

\item {\bf Bifurcation C}: the birth of a pair of real anti-periodic eigenvalues at the period-doubling bifurcation point, 

\item {\bf Bifurcation C.i}: the birth of two pairs of real anti-periodic eigenvalues away from the origin, 

\item {\bf Bifurcation C.ii}: the absorption of real anti-periodic eigenvalues into the origin at the period-doubling bifurcation point, 

\item {\bf Bifurcation D}: the birth of real co-periodic eigenvalues at each extremizer of the Hamiltonian.

\end{itemize}

\begin{figure}
    \centering
    \includegraphics[width=\linewidth]{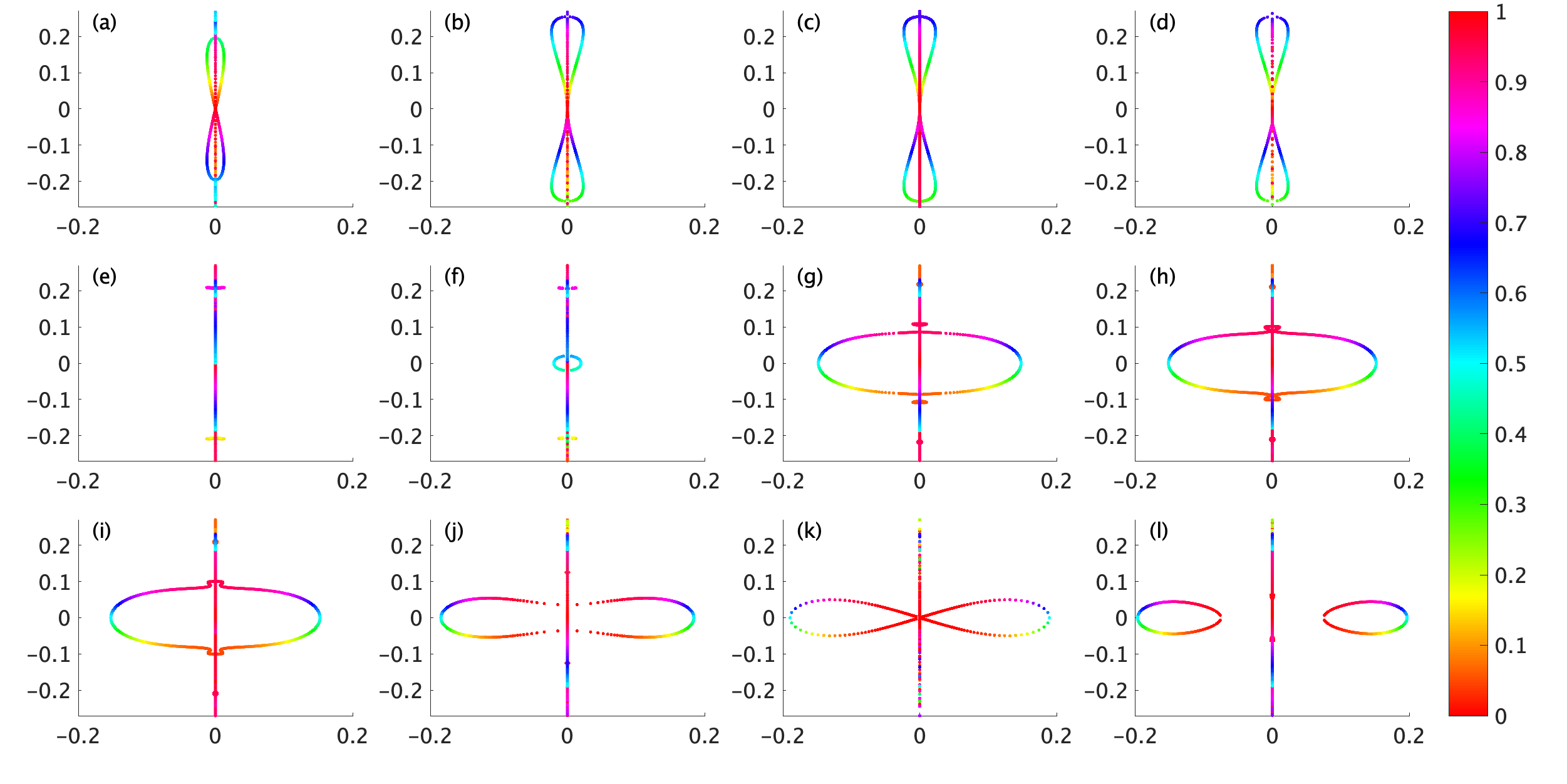}
    \caption{Change from the Benjamin-Feir instability figure eight to the birth of real, co-periodic eigenvalues in depth $d=10$.}
    \label{fig:deepFluidCompilation}
\end{figure}
\begin{figure}
    \centering
    \includegraphics[width=\linewidth]{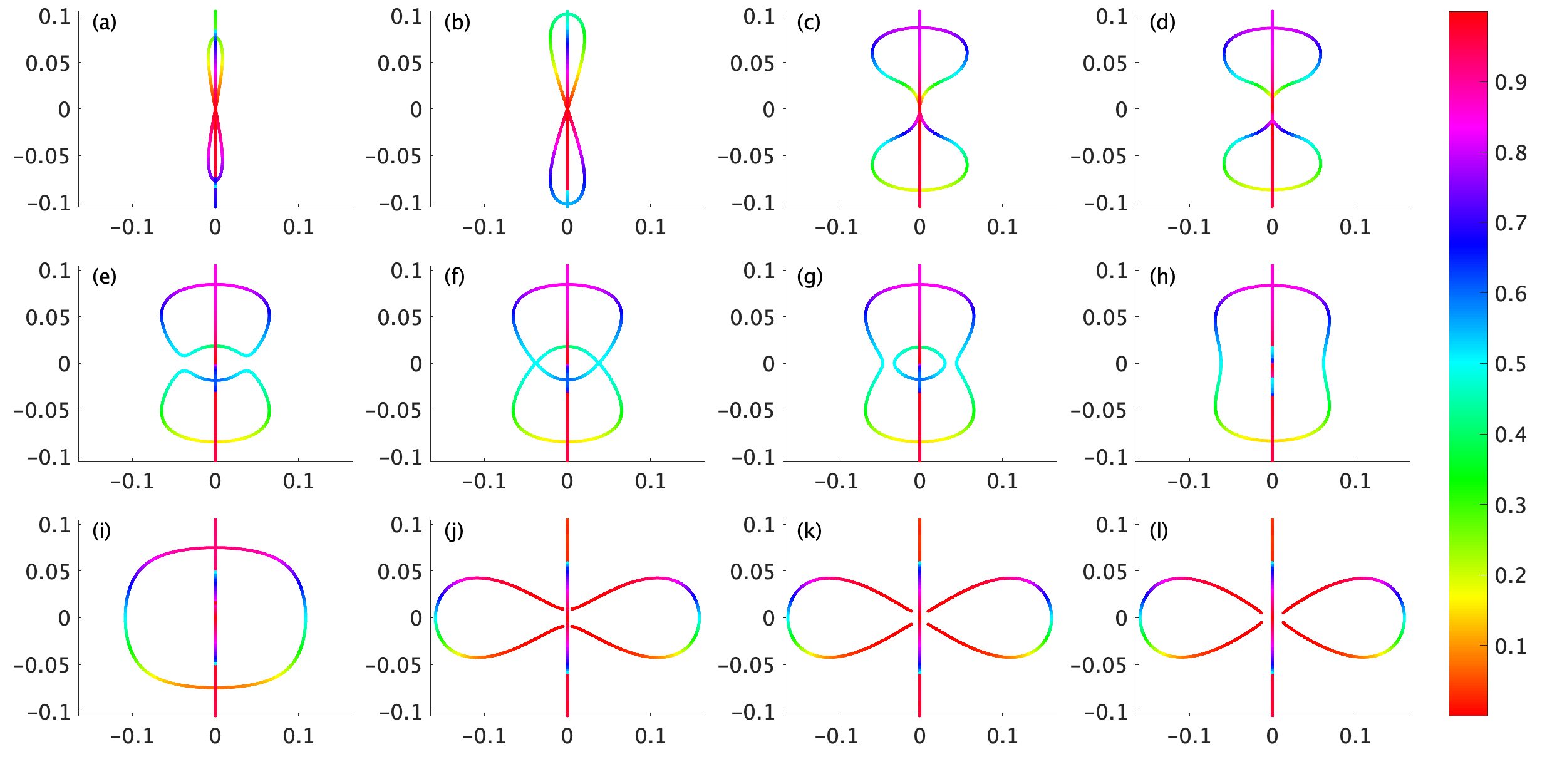}
    \caption{Change from the Benjamin-Feir instability figure eight to the birth of real, co-periodic eigenvalues in depth $d=1.5$.}
    \label{fig:moderateFluidCompilation}
\end{figure}
\begin{figure}
    \centering
    \includegraphics[width=\linewidth]{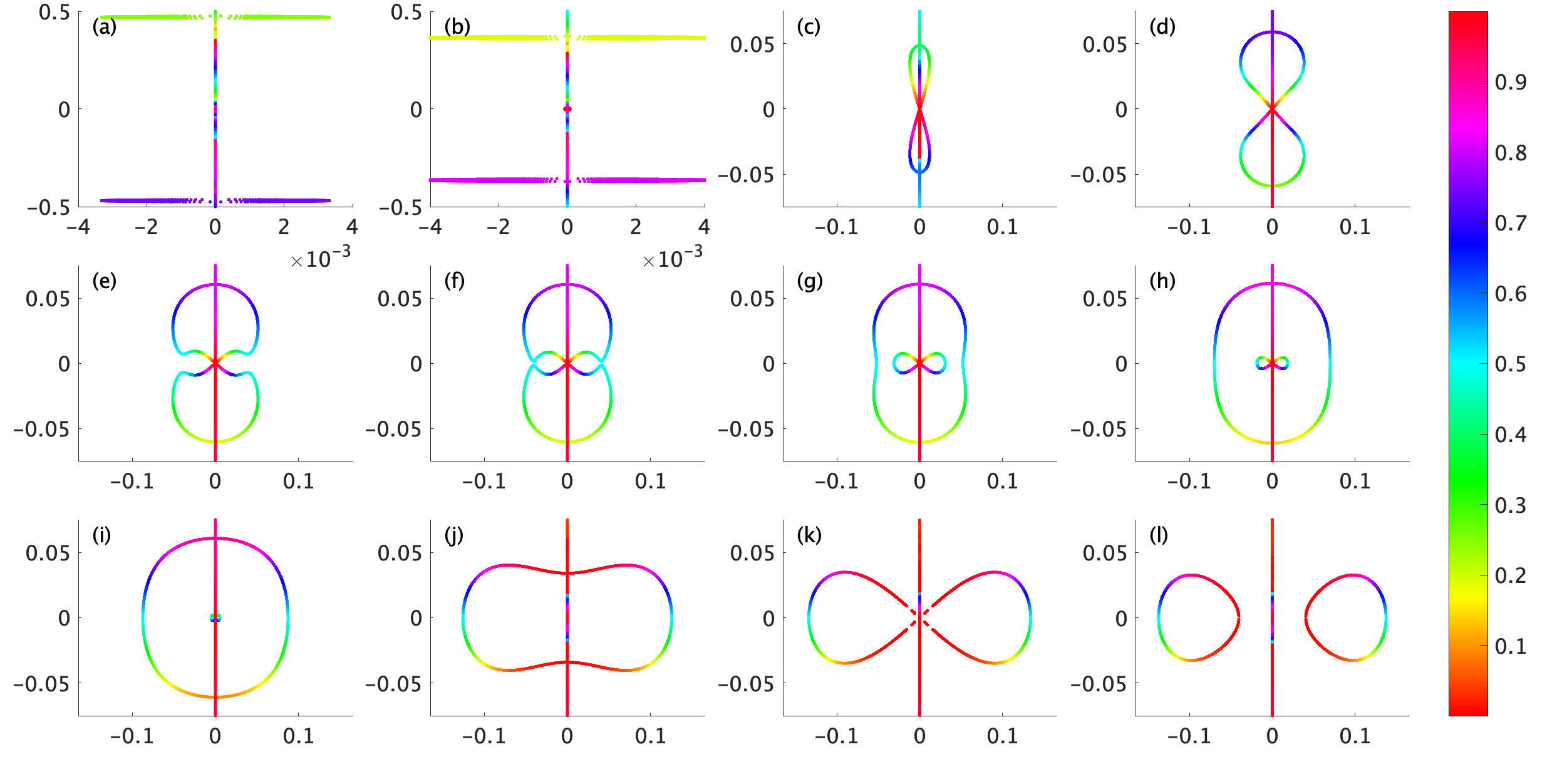}
    \caption{Change in the stability spectrum from the Benjamin-Feir instability figure eight to the birth of real, co-periodic eigenvalues in depth $d=1$.}
    \label{fig:shallowFluidCompilation1}
\end{figure}
\begin{figure}
    \centering
    \includegraphics[width=\linewidth]{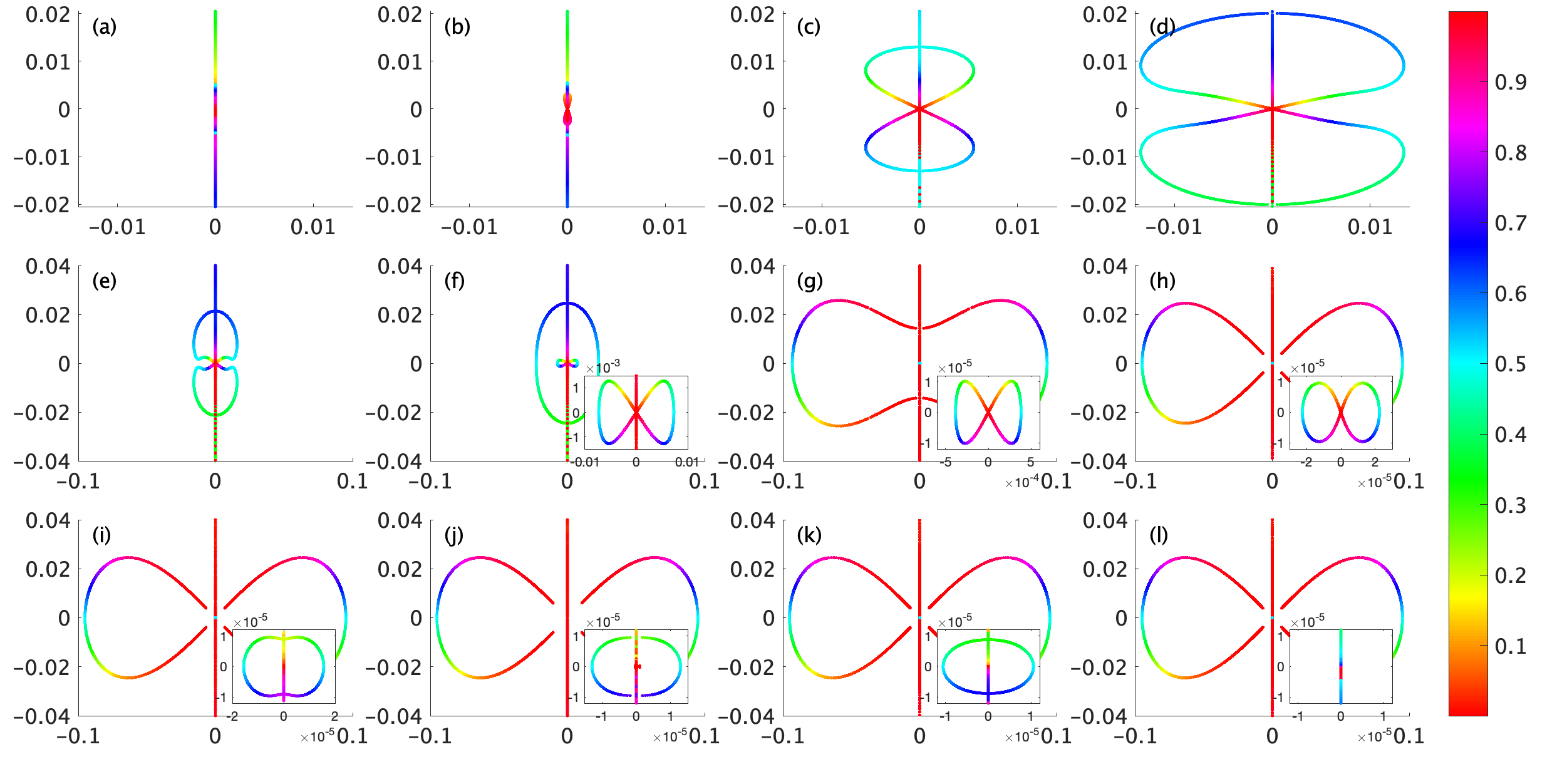}
    \caption{Change in the stability spectrum from the Benjamin-Feir instability figure eight to the birth of real, co-periodic eigenvalues in depth $d=0.55235$.}
    \label{fig:shallowFluidCompilation3}
\end{figure}
\begin{figure}
    \centering
    \includegraphics[width=\linewidth]{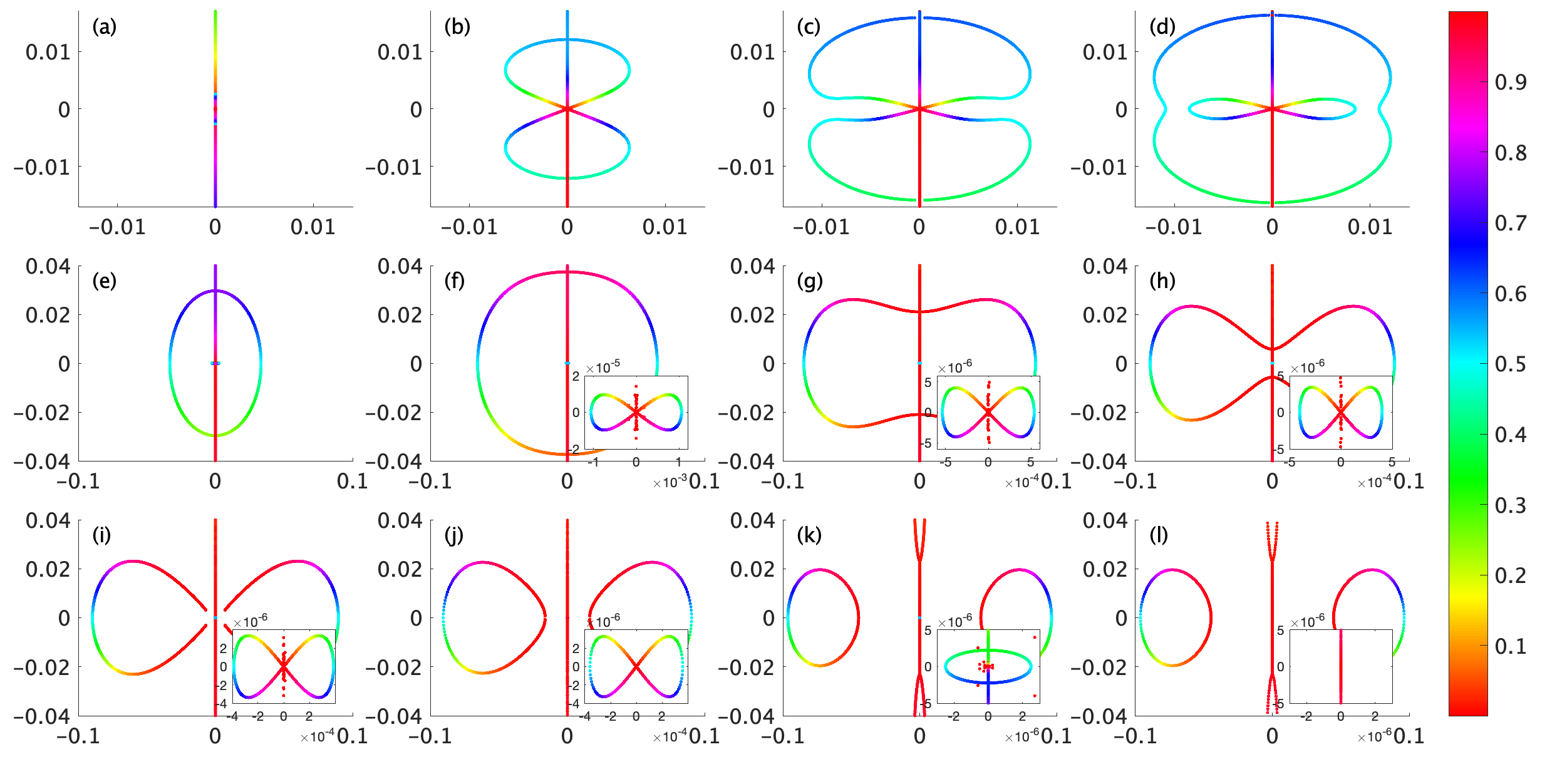}
    \caption{Change in the stability spectrum from the Benjamin-Feir instability figure eight up to the birth of real, co-periodic eigenvalues in depth $d=0.5$. The insets in Panels (f-l) zoom in on the remnant of the BF figure eight cross at the origin, until it splits between Panels (j) and (k)}
    \label{fig:shallowFluidCompilation2}
\end{figure}

Figure~\ref{fig:FlowChart} demonstrates five potential orderings of these bifurcations as steepness increases from flat water to that of the first extremizer of the speed. In sufficiently deep water, we conjecture the change in the topology of the stability spectrum follows the pattern demonstrated in Fig.~\ref{fig:deepFluidCompilation} between each extremizer of the speed. This is nearly identical to the behavior of the stability spectrum in infinite depth, with only slight delays in the occurrence of each bifurcation. This corresponds to the furthest-right path shown in Fig.~\ref{fig:FlowChart}. The second-furthest right path occurs in a fluid of moderate depth $d = 1.5$, and is shown in Fig.~\ref{fig:moderateFluidCompilation}. In this depth, instead of Bifurcation C, we observe Bifurcations C.i and C.ii. Depth $d=1$ is prototypical of the middle path shown in Fig.~\ref{fig:FlowChart}. The evolution in this depth is shown in Fig.~\ref{fig:shallowFluidCompilation1}. Here, the order of Bifurcations B and C has reversed, so that the birth of real, anti-periodic eigenvalues corresponds to the birth of a persistent figure infinity in the spectrum, demonstrated in Panels (g-i) of Fig.~\ref{fig:shallowFluidCompilation1}. The second path shown in the flowchart Fig.~\ref{fig:FlowChart} occurs in depth $d = 0.55235$ and a small range of nearby depths. Figure~\ref{fig:shallowFluidCompilation3} shows this evolution.  The evolution of the stability spectrum corresponding to the furthest left path in Fig.~\ref{fig:FlowChart} is shown in Fig.~\ref{fig:shallowFluidCompilation2}. The conjectures listed at the end of Section~\ref{sec:Shallow Water} leads us to believe that no other transitions exist between the birth of the Benjamin-Feir figure-eight and the extremizers of the speed.

Regardless of depth, the same bifurcations in the stability spectrum occur. What varies is their order. It appears that Bifurcation A is \textit{always} the first bifurcation, and that Bifurcation B always precedes the period-doubling bifurcation point (and thus Bifurcations C and C.ii). Beyond that, the order depends not just on depth, but also on the steepness of the wave. Indeed, we have witnessed that the stability spectrum in depth $d=1.7132812$ follows the series of bifurcations discussed in Section~\ref{sec:Benjamin-Feir in Deep Water} as the Stokes wave grows from flat water to the first extremizer of the speed, but follows the ``moderate depth" bifurcations discussed in Section~\ref{sec:Benjamin-Feir in Moderate Depths} as the Stokes wave grows from the first extremizer of the speed to the second extremizer of the speed.


We also study the growth of the localized instabilities defined in \cite{deconinck2023instability, deconinck2024Recurrence} that travel along the real axis. As in infinite depth, we found that these becomes unbounded as the steepest wave is approached, with a rate independent of the physical depth. This aligns with previous infinite-depth results \cite{longuet1997crest,korotkevich2023superharmonic}, and indicates the ill-posedness of the evolution problem of the steepest wave in any depth, as its perturbations may have an unbounded growth rate. 

\appendix

\section{Self-Adjointness properties} \label{sec:Self-Adjoint Operators}

We show the self adjointness of various operators, beginning with $\hat{M}_\mu$.
Since the operator matrix is diagonal we need only verify that its diagonal entries are self adjoint. First we note that since $(-\hat{R}\partial_u)_\mu$ has a real Fourier symbol it is self adjoint.
In the same way $\hat{K}_\mu$ is also self adjoint. Similarly, $\hat{S}_{1,\mu}(y)$ is self adjoint for any $y$. In particular, since the sum of self-adjoint operators is self adjoint, we need only show that the term $y\hat{K}_\mu + \hat{K}_\mu \left(y \bf{\ \cdot} \right)$
is self adjoint on the space of $2\pi$-periodic functions. 

Using $\hat{K}$'s self adjointness, we see that if $f$ and $g$ are $2\pi$-periodic functions, then

\begin{align} \nonumber
    \langle f,y\hat{K}_\mu g+\hat{K}_\mu(yg)\rangle &= \langle f,y\hat{K}_\mu g\rangle +\langle\hat{K}_\mu(yg)\rangle\\\nonumber
    &=\langle \hat{K}_\mu(fy),g\rangle +\langle \hat{K}_\mu f,yg\rangle\\\nonumber
    &=\langle \hat{K}_\mu(fy),g\rangle +\langle y\hat{K}_\mu f,g\rangle\\
     &=\langle \hat{K}_\mu(fy)+y\hat{K}_\mu,g\rangle.
\end{align}

\no Thus, $\hat{S}_{1,\mu}(y)$ is self adjoint too, and $\hat{M}_\mu$ must be as well. We verify that $\hat{S}_{2,\mu}$ is self adjoint as well. The operator $i\hat{T}_\mu$ has real Fourier symbol and is self adjoint. Thus, to demonstrate that $\hat{S}_{2,\mu}$ is self adjoint we only need to verify that $\hat{Q}_\mu$ is self adjoint. This follows directly from the fact that inverting an operator and taking its adjoint commute, so that

\begin{align}
    ((-\hat{R}\partial_u)_\mu^{-1})^\dagger=((-\hat{R}\partial_u)_\mu^{\dagger})^{-1}=(-\hat{R}\partial_u)_\mu^{-1}.
\end{align}

\section{Operator Inverses}\label{sec:Operator Inverses}

We show that $\hat{L}_\mu$ is invertible for $\mu \neq 0$ and give an explicit expression for its inverse. First, we must provide inverses for $\hat{\Omega}_{ij,\mu}.$ We define the operators

\begin{align}
\hat{A}_{12,\mu}f = \frac{x_u}{|z_u|^2}f + y_u\hat{T}_\mu\left( \frac{f}{|z_u|^2}\right),\\
\hat{A}_{21,\mu}f = \frac{-1}{|z_u|^2}(x_uf - \hat{T}_\mu( y_uf)).
\end{align}

\noindent To prove that $\hat{A}_{12,\mu}$ is the inverse of $\hat{\Omega}_{21,\mu},$ we rely on the results of Appendix \ref{sec:OperatorDerivation}. In particular, we demonstrated that if $\tilde z=\tilde x(u+iv)+iy(u+iv)$ is an analytic function between in the strip $v = 0$ and $v = -2h$ which satisfies a homogenous Neumann condition at $v = -h$, its real and imaginary parts are related on the surface via

\begin{align}
    \tilde x(u+i0)-\langle \tilde x\rangle &= \hat{T}y(u+i0),\\
    y(u+i0)-\langle y\rangle &= \hat{R}x(u+i0).
\end{align}

\no Consider a function $f$ which is co-periodic with the Stokes wave, and define $f_r,f_i$ as the parts of $f$ so that {$f_r \exp({i\mu u})$} is purely real and {$f_i \exp({i\mu u})$} is purely imaginary, with $f = f_r+f_i.$ Let us first construct such a decomposition. For such a decomposition to exist, we must have that

\begin{align}\nonumber 
    && e^{i\mu u}f_r &= (\cos(\mu u) + i\sin(\mu u))(f_{r,1}+if_{r,2})\\ \nonumber 
    &\Rightarrow& 0&=\sin(\mu u)f_{r,1}+\cos(\mu u)f_{r,2}\\ \nonumber 
    &\Rightarrow& f_{r,2} &= -\tan(\mu u)f_{r,1}\\\label{eq:frDef1}
    &\Rightarrow& f_r &= f_{r,1}(1-i\tan(\mu u)).
    \\ \nonumber
    && e^{i\mu u}f_i &= (\cos(\mu u) + i\sin(\mu u))(f_{i,1}+if_{i,2})\\\nonumber
    &\Rightarrow& 0&=\cos(\mu u)f_{i,1}-\sin(\mu u)f_{i,2}
    \\\nonumber
    &\Rightarrow& f_{i,2} &= \cot(\mu u)f_{i,1}\\\label{eq:fiDef1}
    &\Rightarrow& f_{i} &= f_{i,1}(1+i\cot(\mu u)).
\end{align}

\no In \eqref{eq:frDef1}-\eqref{eq:fiDef1}, $f_{r,1}$ and $f_{r,2}$ are the real and imaginary parts of $f_r$, similarly for $f_{i}$. Let the real and imaginary parts of $f$ be denoted $f^{(r)}$ and $f^{(i)}$ respectively. Then

\begin{align}\nonumber 
    && f^{(r)}+if^{(i)} &= (f_{r,1}+f_{i,1}) + i(\cot(\mu u)f_{i,1}-\tan(\mu u)f_{r,1})\\\label{eq:MatrixInversion}
    &\Rightarrow& \begin{bmatrix}
        f^{(r)}\\
        f^{(i)}
    \end{bmatrix} &= \begin{bmatrix}
        1 & 1\\
        -\tan(\mu u) & \cot(\mu u)
    \end{bmatrix}\begin{bmatrix}
        f_{r,1}\\
        f_{i,1}
    \end{bmatrix}.
\end{align}

\no The matrix system (\ref{eq:MatrixInversion}) has a unique solution, thus such a decomposition exists for any $f$ and $\mu$. Using this decomposition, we see that

\begin{align}
    \hat{T}_\mu(y_uf_r)+iy_uf_r&=e^{-i\mu u}(\hat{T}(y_ue^{i\mu u}f_r) +iy_ue^{i\mu u}f_r).
\end{align}

\no This function can be analytically extended into the conformal domain in such a way that the bottom boundary condition is satisfied. Thus so is 

\begin{align}\nonumber
    \frac{\hat{T}_\mu(y_uf_r)+iy_uf_r}{z_u}&=\frac{e^{-i\mu u}}{|z_u|^2}(\hat{T}(y_ue^{i\mu u}f_r) +y_ue^{i\mu u}f_r)\overline{z}_u,\\
    &=e^{-i\mu u}\frac{1}{|z_u|^2}[(\hat{T}(y_ue^{i\mu u}f_r)x_u +y_u^2e^{i\mu u}f_r)+i(x_uy_ue^{i\mu u}f_r-y_u\hat{T}(y_ue^{i\mu u}f_r)).\label{eq:InvRealProof1}
\end{align}

\no Each term in the parentheses on the right-hand side of (\ref{eq:InvRealProof1}) has zero average {due to the orthogonality of $\exp({i\mu u})$ and both of $y_u$ and $x_u$}. Further, each term is real since we defined {$f_r \exp(i\mu u)$} to be real. Thus,

\begin{align}\nonumber 
    e^{-i\mu u}\frac{\hat{T}(y_ue^{i\mu u}f_r)x_u +y_u^2e^{i\mu u}f_r}{|z_u|^2} &= e^{-i\mu u}\hat{T}\left[\frac{x_uy_ue^{i\mu u}f_r-y_u\hat{T}(y_ue^{i\mu u}f_r)}{|z_u|^2}\right],\\
    \frac{\hat{T}_\mu(y_uf_r)x_u +y_u^2f_r}{|z_u|^2}
    &= \hat{T}_\mu\left[\frac{x_uy_uf_r-y_u\hat{T}_\mu(y_uf_r)}{|z_u|^2}\right].\label{eq:InvRealProof2}
\end{align}

\no The same argument holds for $f_i/i$. Then, using the linearity of the operators on either side of (\ref{eq:InvRealProof2}), we have

\begin{align}
    \frac{\hat{T}_\mu(y_uf)x_u +y_u^2f}{|z_u|^2}
    &= \hat{T}_\mu\left[\frac{x_uy_uf-y_u\hat{T}_\mu(y_uf)}{|z_u|^2}\right].\label{eq:InvRealProof3}
\end{align}

\no We obtain

\begin{align}\nonumber
    \hat{\Omega}_{12,\mu}\hat{A}_{21,\mu}f &=
    \hat{\Omega}_{12,\mu} \frac{-1}{|z_u|^2} \left(x_uf-\hat{T}_\mu(y_uf)\right)\\\nonumber
    &= \left(-x_u\frac{-\left(x_uf-\hat{T}_\mu (y_uf)\right)}{|z_u|^2} -\hat{T}_\mu\left[-\frac{y_u}{|z_u|^2}\left(x_uf-\hat{T}_\mu(y_uf)\right) \right]\right)\\\nonumber
    &=\left(\frac{x_u\left(x_uf-\hat{T}_\mu(y_uf)\right)}{|z_u|^2} +\hat{T}_\mu\left[\frac{1}{|z_u|^2}\left(x_uy_uf-y_u\hat{T}_\mu(y_uf)\right) \right]\right)\\\nonumber
    &=\frac{1}{|z_u|^2}\left(x_u\left(x_uf+\hat{T}_\mu(y_uf)\right)-\left(x_u\hat{T}_\mu y_uf-y_u^2f\right)\right)\\\nonumber
    &=\frac{1}{|z_u|^2}\left(x_u^2f + x_u\hat{T}_\mu(y_uf) - x_u\hat{T}_\mu(y_uf)+y_u^2f \right)\\\nonumber
    &=\frac{|z_u|^2}{|z_u|^2}f\\
    &=f.\label{eq:RightInvProof}
\end{align}

\noindent Thus $\hat{A}_{21,\mu}$ is the right inverse of $\hat{\Omega}_{12, \mu}$.

Using a similar argument, if $f$ is co-periodic with the Stokes wave $y$, then

\begin{align}
\hat{T}_\mu\left(\frac{f x_u}{|z_u|^2}+y_u\hat{T}_\mu\left(\frac{f}{|z_u|^2}\right)\right) =\left(x_u\hat{T}_\mu\left( \frac{f}{|z_u|^2}\right) - \frac{f y_u}{|z_u|^2}\right),
\end{align}

\no so that

\begin{align}\nonumber
    \hat{\Omega}_{21,\mu}\hat{A}_{12,\mu}f &= \frac{x_u^2f}{|z_u|^2}+x_uy_u\hat{T}_\mu\left(\frac{f}{|z_u|^2}\right)-y_u\hat{T}_\mu\left(\frac{x_u f}{|z_u|^2}+y_u\hat{T}_\mu\left(\frac{f}{|z_u^2|}\right)\right)\\\nonumber
    &=f\left(\frac{x_u^2}{|z_u|^2}+\frac{y_u^2}{|z_u|^2}\right)+x_uy_u \hat{T}_\mu\left(\frac{f}{|z_u|^2}\right)-x_uy_u \hat{T}_\mu\left(\frac{f}{|z_u|^2}\right)\\
    &=f.
\end{align}

\no Thus, $\hat{A}_{12,\mu}$ is the right inverse of $\Omega_{21,\mu}$. 

\begin{figure}
    \centering
    \includegraphics[width=\linewidth]{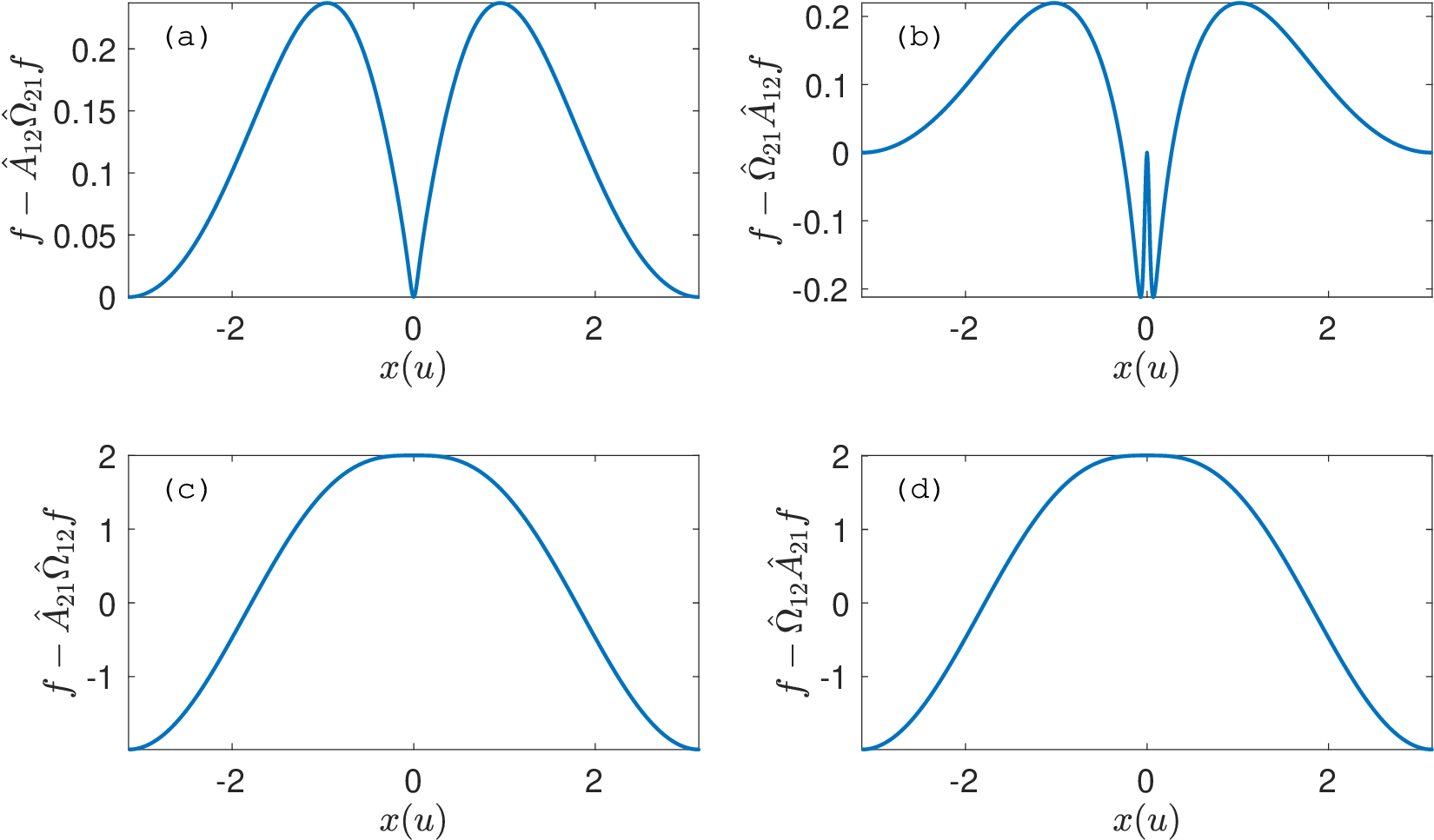}
    \caption{Residuals $f-\hat{A}_{12}\hat{\Omega}_{21}f$ (Panel (a)), $\hat{\Omega}_{21}\hat{A}_{12}f$ (Panel (b)), $f-\hat{A}_{21}\hat{\Omega}_{12}f$ (Panel (c)), and $\hat{\Omega}_{12}\hat{A}_{21}f$ (Panel (d)) for $f = \cos(u)$, as a function of $x(u)$. These operators are not inverses.}
    \label{fig:A21Proof}
\end{figure}

Since inverses and adjoints commute, it follows that $\hat{A}_{21,\mu}$ is also the left and thus full inverse of $\hat{\Omega}_{12,\mu}$. Similarly, $\hat{A}_{12}$ is the inverse of $\hat{\Omega}_{21}$, as desired. It is important to note that $\hat{\Omega}_{ij}$ and $\hat{A}_{ji}$ are not themselves inverses, as Fig.~\ref{fig:A21Proof} demonstrates. An eigenvalue algorithm for co-periodic perturbations needs to be structured around a different matrix-free expression. 

{To compute $L_\mu^{-1}$, we define}

\begin{align}
\hat{A}_\mu = \begin{bmatrix} \hat{A}_{12,\mu} && 0 \\ 0 && 1\end{bmatrix},
\end{align} 

\no so that

\begin{align}\label{Lmuinverse}
\hat{L}_\mu^{-1} = \hat{A}_\mu^\dagger \hat{J}_\mu^{-1}\hat{A}_\mu=\begin{bmatrix} 2c\hat{A}_{21,\mu}\hat{T_\mu}\hat{A}_{12,\mu} && -\hat{A}_{21,\mu}\\ \hat{A}_{12,\mu} && 0 \end{bmatrix}.
\end{align} 

\no Indeed, multiplying this matrix by $\hat{L}_\mu$,

\begin{align}
\begin{bmatrix} 
2c\hat{A}_{21,\mu}\hat{T}_\mu\hat{A}_{12,\mu} && -\hat{A}_{21,\mu}\\ \hat{A}_{12,\mu} && 0 \end{bmatrix}
\begin{bmatrix}
    0 && \hat{\Omega}_{21,\mu} \\
    -\hat{\Omega}_{12,\mu} && 2c\hat{T}_\mu
\end{bmatrix} = 
\begin{bmatrix}1 
&& 2c(\hat{A}_{21,\mu}\hat{T_\mu}-\hat{A}_{21_\mu}\hat{T_\mu}) \\ 0 && 1 
\end{bmatrix} = I.
\end{align}

\no Similarly,

\begin{align}
\begin{bmatrix}
    0 && \hat{\Omega}_{21,\mu} \\
    -\hat{\Omega}_{12,\mu} && 2c\hat{T}_\mu
\end{bmatrix}
\begin{bmatrix} 
2c\hat{A}_{21,\mu}\hat{T}_\mu\hat{A}_{12,\mu} && -\hat{A}_{21,\mu}\\ \hat{A}_{12,\mu} && 0 
\end{bmatrix} = 
\begin{bmatrix} 
1 && 0 \\ -2c\hat{T}_\mu\hat{A}_{12,\mu}+2c\hat{T}_\mu\hat{A}_{12,\mu}&& 1 
\end{bmatrix} = I.
\end{align}

\noindent Thus, \eqref{Lmuinverse} gives the inverse of $\hat L_\mu$. 


\section{Integral expressions for the operators $\hat T$ and $\hat R$} \label{sec:OperatorDerivation}

In this Appendix, we present a new integral definition of $\hat{T}$ given by 

\begin{align}
    \hat{T}f = \frac{1}{2h} \dashint_{\mathbb{R}} f(u')\coth\left(\frac{\pi (u'-u)}{2h}\right)du', \label{eq:TilbertIntegral}
\end{align}

\no derived from the Plemelj theorem. This derivation connects $\hat{T}$ and $\hat{R}$ to a projector in the same way as the Hilbert transform $\hat{H}$. This construction allows us to prove in Appendix \ref{sec:Operator Inverses} that $\hat{A}_{12}=\hat{\Omega}_{21}^{-1}$. The operator $\hat{T}$ is also defined in \cite{zakharov1996dynamics}, represented by the principle-value integral

\begin{align}
    \hat{T}f = \frac{1}{h} \dashint_{\mathbb{R}} \frac{f(u')}{1-e^{-\pi(u-u')/h}}du'.\label{eq:TilbertOGIntegral}
\end{align}

We show that these operators are equivalent on the space of functions with zero average. The representation \eqref{eq:TilbertIntegral} is preferred as it shows that $\hat{T}$ flips the parity of even/odd functions,in analogy to the classical representation of $\hat{R}$,

\begin{align}
\hat{R}f(u) = \frac{1}{2h} \dashint_\mathbb{R}\frac{f(u')}{\sinh(\pi (u'-u)/2h)}du'.\label{eq:RilbertIntegral}
\end{align}

\no Additionally, in Appendix \ref{sec:T_transform}, we include a proof that the operator given in \eqref{eq:TilbertOGIntegral} has Fourier symbol $\hat{T}_k$. Let $z(w)=x(u+iv)+iy(u+iv)$ be complex analytic in the strip between $v= 0$ and $v = -h$, and suppose that the real part $x$ satisfies the homogeneous Neumann condition 

\begin{align}
    x_v|_{w=u-ih}=0.
\end{align}

By the Cauchy-Riemann equations, the imaginary part satisfies a constant Dirichlet condition along this boundary. Since the real and imaginary parts each solve the Laplace equation, $z(w)$ can be extended using the mirror principle into the strip between $v = 0$ and $v=-2h$, satisfying

\begin{align}
z(ih-w)=\overline{z(w)},
\end{align}

\no where the bar denotes complex conjugation. 

\begin{figure}
    \def\svgwidth{1.5\textwidth}
    \hspace*{-0.5in}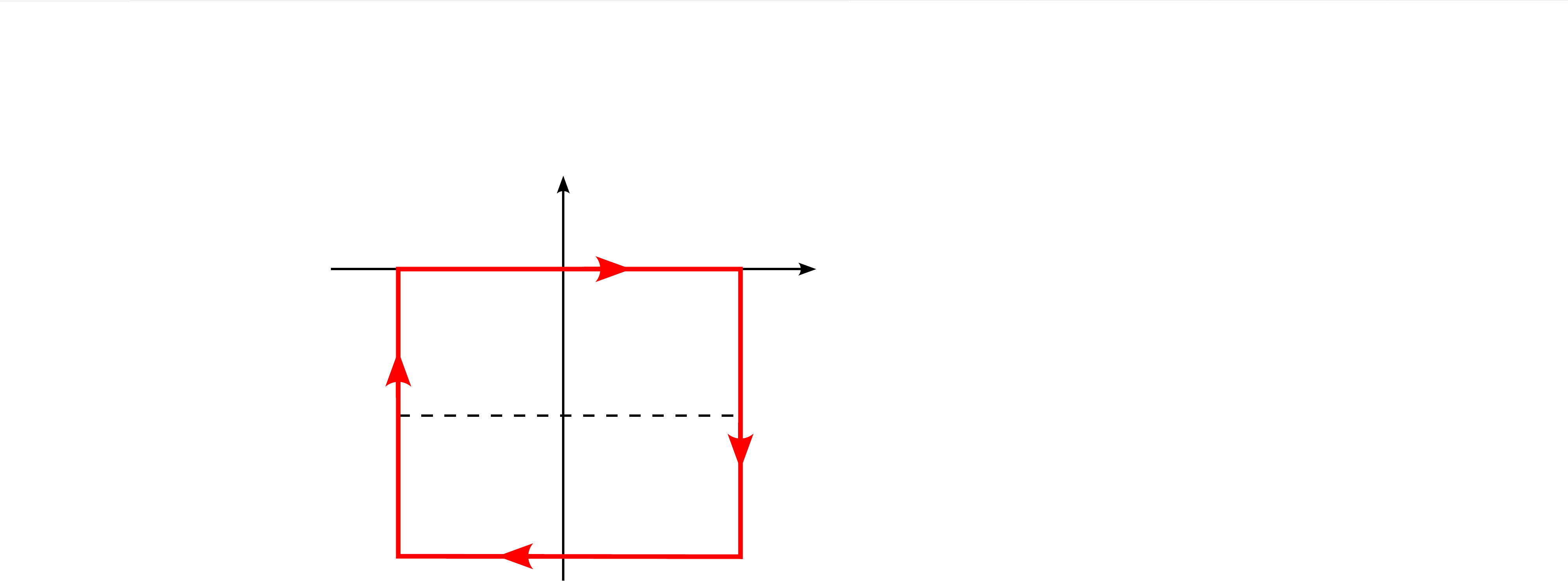
    \centering
    \caption{The integration contour $C$ for integral (\ref{eq:Contour Integral}). Note that the function $z(w)$ is symmetric about the line $v=-h.$}
    \label{fig:integrationContour}
\end{figure}

Let $\mathcal{D}$ be the horizontal strip between $v = 0$ and $v=-2h$. For $w_0$ in the interior of $\mathcal{D}$ and $C=-\partial \mathcal{D}$ (the boundary of $\mathcal{D}$ but with clockwise orientation, see Fig.~\ref{fig:integrationContour}), the Cauchy integral formula implies that

\begin{align}\label{eq:Contour Integral}
    -z(w_0)=\frac{1}{2\pi i} \oint_{C} \frac{z(w)}{w-w_0}dw.
\end{align}

\no Taking a limit of both sides as $w_0\to u_0 \in \mathbb{R}$ yields (\ref{eq:PlemeljPV}),  

\begin{align}\nonumber
    -z(u_0)&=\frac{1}{2\pi i} \lim_{w_0\to u_0} \oint_{C} \frac{z(w)}{w-w_0}dw,\\
    &= \frac{1}{2\pi i} \mathcal{P}\!\oint_{C} \frac{z(w)}{w-w_0}dw-\frac{z(u_0)}{2}.\label{eq:PlemeljPV}
\end{align}

The term $\mathcal{P} \!\oint_Cfdw$ found in (\ref{eq:PlemeljPV}) denotes the principle value contour integral about $w = u_0$. The second term in (\ref{eq:PlemeljPV}) is the contribution from a small indent in the contour to avoid the singularity in the integrand as it approaches the real axis. Rewriting \eqref{eq:PlemeljPV} yields

\begin{align}\nonumber
    z(u_0) &= \frac{i}{\pi} \mathcal{P}\oint_{C} \frac{z(w)}{w-w_0}dw\\
    &= i[\hat{H}z](u_0)-\frac{i}{\pi}\int_{-\infty}^\infty\frac{z(u-2ih)}{u-u_0 -2ih}du,
\end{align}

\no where $\hat{H}$ is the Hilbert transform, 

\begin{align}\label{eq:HilbertDef}
    \hat{H}f(u)=\frac{1}{\pi}\dashint_{\mathbb{R}}\frac{f(u')}{u'-u}du'.
\end{align}

Using $z(u-2ih) = \overline{z(u)}$ and expressing both sides as real integral operators applied to the real and imaginary parts of $z$, we see that along the real line

\begin{align}
    x+iy&=i\hat{H}x-\hat{H}y-i\mathcal{G}_{1,h}x-\mathcal{G}_{1,h}y+\mathcal{G}_{2,h}x-i\mathcal{G}_{2,h}y, \label{eq:complexOperatorEquation}
\end{align}

\no where at $u=u_0,$

\begin{align}
    \mathcal{G}_{1,h}f &= \frac{1}{\pi}\int_{\mathbb{R}} \frac{(u-u_0)f(u)}{(u-u_0)^2+4h^2}du,\\
    \mathcal{G}_{2,h}f &= \frac{2h}{\pi}\int_{\mathbb{R}}\frac{f(u)}{(u-u_0)^2+4h^2}du.
\end{align}

\no Equating the real and imaginary parts, (\ref{eq:complexOperatorEquation}) yields 

\begin{align}
    x&=-\hat{H}y-\mathcal{G}_{1,h}y+\mathcal{G}_{2,h}x, \label{eq:realOperatorEquation}\\
    y&=\hat{H}x-\mathcal{G}_{1,h}x-\mathcal{G}_{2,h}y.\label{eq:imagOperatorEquation}
\end{align}

Note that  $\mathcal{G}_{1,h}$ and $\mathcal{G}_{2,h}$ are zero in the infinite-depth limit and the relation between the real and imaginary parts of a function analytic in the lower half plane is recovered. Equations \eqref{eq:realOperatorEquation}-\eqref{eq:imagOperatorEquation} are rewritten as 

\begin{align}\label{eq:xGilbert1}
    (\mathcal{I} - \mathcal{G}_{2,h})x&=-(\hat{H}+\mathcal{G}_{1,h})y,\\\label{eq:yGilbert1}
    (\mathcal{I} + \mathcal{G}_{2,h})y&=(\hat{H}-\mathcal{G}_{1,h})x, 
\end{align}

\no where $\mathcal{I}$ denotes the identity operator. The Fourier symbol of the Hilbert transform is $i\,\text{sgn}(k)$. We compute the Fourier symbols of $\mathcal{G}_{1,h}$ and $\mathcal{G}_{2,h}$ using residue calculus,

\begin{align}
    (\mathcal{G}_{1,h}f)_k &= i\text{sgn}(k)e^{-2k\text{sgn}(k)h} f_k, \label{eq:G1FourierSymbol}\\
    (\mathcal{G}_{2,h}f)_k &= e^{-2k\text{sgn}(k)h} f_k.\label{eq:G2FourierSymbol}
\end{align}


\no Thus the Fourier modes of $x$ and $y$ are related by

\begin{align}
    (1-e^{-2k\text{sgn}(k)h})x_k &=-i\text{sgn}(k)(1+e^{-2k\text{sgn}(k)h})y_k\label{eq:zkFourier1},\\
    (1+e^{-2k\text{sgn}(k)h})y_k&=i\text{sgn}(k)(1-e^{-2k\text{sgn}(k)h})x_k.\label{eq:zkFourier2}
\end{align}

\no These equations yield 

\begin{align}
    x_k = -i\coth(kh) y_k ,
\end{align}
for $k\neq 0$ in accordance with (\ref{eq:ThatFourier}) and \cite{dyachenko1996analytical}. Inverting $\mathcal{I}-\mathcal{G}_{2,h}$ yield an expression for the operator $\hat{T}$. We achieve this using the Fourier transform. Specifically, the Hilbert transform as well as $\mathcal{G}_{1,h}$ and $\mathcal{G}_{2,h}$ are convolution operators, with

\begin{align}
    \hat{H}f &= f * \frac{-1}{\pi u},\\
    \mathcal{G}_{1,h}f &= f * \frac{-u}{\pi (u^2+4h^2)},\\
    \mathcal{G}_{2,h}f &= f * \frac{2h}{\pi (u^2+4h^2)}.
\end{align}

\no The Fourier transforms of these convolution kernels are 

\begin{align}
    \mathcal{F}\left\{\frac{-1}{\pi u} \right\} &= \dashint_{-\infty}^\infty \frac{-e^{-iku}}{\pi u} du = i\text{sgn}(k),\\
    \mathcal{F}\left\{\frac{-u}{\pi(u^2+4h^2)}\right\}&= \dashint_{-\infty}^\infty \frac{-u}{\pi (u^2+4h^2)}e^{-iku}du=i\text{sgn}(k)e^{-2kh\text{sgn}(k)}, \\
    \mathcal{F}\left\{\frac{2h}{\pi(u^2+4h^2)}\right\} &=\dashint_{-\infty}^\infty \frac{2h}{\pi (u^2+4h^2)}e^{-iku}du=e^{-2kh\text{sgn}(k)}.
\end{align}

\no Since convolution in physical space corresponds to multiplication in Fourier space, we have for $k\neq 0$, 

\begin{align}\nonumber
  &&\left(1-  e^{-2kh\text{sgn}(k)}\right)\hat{x}(k) &= -i\text{sgn}(k)\left(1+e^{-2kh\text{sgn}(k)}\right)\hat{y}(k),\\
  &\Rightarrow&\hat{x}(k)&=-i\coth(kh)\hat{y}(k).\label{eq:fullFourierMultiplier}
\end{align}


\no Using the Mittag-Leffler expansion \cite{NIST:DLMF} of $\coth(z)$, 

\begin{align}
\coth(z)=\frac{1}{z}+2z\sum_{i=1}^\infty\frac{1}{z^2+(n\pi)^2}, \label{eq:cothML}
\end{align}

\no we calculate that

\begin{align}\nonumber
    \mathcal{F}^{-1}\left\{i\coth(kh)\right\}&= \frac{-i}{2\pi}\int_{\mathbb{R}}e^{ikx}\coth(kh)dk\\\nonumber
    &=\frac{-i}{2\pi h}\int_{\mathbb{R}}e^{ikx}\left(\frac{1}{k}+2k\sum_{n=1}^\infty\frac{1}{k^2+(n\pi/h)^2} \right)dk\\\nonumber
    &=\frac{-i}{2\pi h}\left[\int_{\mathbb{R}} \frac{e^{ikx}}{k}dk+ \sum_{n=1}^\infty \int_{\mathbb{R}}\frac{2ke^{ikx}}{k^2+(n\pi/h)^2}dk\right]\\\nonumber
    &=\frac{-i}{2\pi h}\left[\pi i\text{sgn}(x)+\sum_{n=1}^\infty 2\pi i \text{sgn}(x)e^{-x\text{sgn}(x)n\pi/h} \right]\\
    &=\frac{\text{sgn}(x)}{2 h}\coth(x\text{sgn}(x)\pi/2h)=\frac{\coth(x\pi/2h)}{2h},\label{eq:cothKernel}
\end{align}

\no obtaining (\ref{eq:TilbertIntegral}). In the last step, we used the identity

\begin{align}
    -1+\frac{2}{1-e^{-2x}} &= \coth(x). \label{eq:CothIdentity}
\end{align}

\no The identity (\ref{eq:CothIdentity}) connects (\ref{eq:TilbertIntegral}) and (\ref{eq:TilbertOGIntegral}). In particular, the convolution kernels in (\ref{eq:TilbertOGIntegral}) and (\ref{eq:TilbertIntegral}) differ by $1$. These operators act the same on the space of functions with zero average. However, (\ref{eq:TilbertOGIntegral}) is not defined on the space of functions of non-zero average, whereas (\ref{eq:TilbertIntegral}) equates the average of these functions to zero, in line with (\ref{eq:ThatFourier}). Expression (\ref{eq:TilbertIntegral}) makes it obvious that $\hat{T}$ switches the parity of a function, as does (\ref{eq:ThatFourier}). Performing a similar calculation for the inverse Fourier transform of $i\tanh(kh)$ yields \eqref{eq:RilbertIntegral}, in accordance with \cite{dyachenko1996analytical}. \blue{A rigorous justification of the classical form of $\hat{T}$ is given in Appendix \ref{sec:T_transform}.} 

\section{Integral $\hat T$ transform} \label{sec:T_transform}

We define the $\hat T$ transform as 

\begin{align}
\hat T f(u) = \frac{1}{h}\,\dashint_{-\infty}^{\infty} 
\frac{f(u')}{1 - e^{\pi(u'-u)/h}}du',
\end{align}
where $\dashint$ denotes the principal-value integral and $h>0$. 

We consider a family of functions $f(u) = e^{(ik+\varepsilon)u}$ with $k>0$ and $0 < \varepsilon < \pi/h$ whose limit as $\varepsilon \to 0$ yields the standard Fourier basis. It follows that 
\begin{align}
    \hat T e^{(ik+\varepsilon)u} = m(k,\varepsilon) e^{(ik+\varepsilon)u},
\end{align}
where $m(k,\varepsilon)$ is given by,

\begin{align}
    m(k,\varepsilon) = \frac{1}{h}\dashint_{-\infty}^{\infty} 
\frac{e^{(ik+\varepsilon)t}}{1 - e^{\pi t/h}}dt,
\end{align}

\no with $t = u'-u$.
It is convenient to consider,
\begin{align}
    F(t) = \frac{1}{h} \frac{e^{st}}{1-e^{\pi t/ h}}
\end{align}
with $s = ik+\varepsilon$ and choose a rectangular contour with 
vertices $-R$, $R$, $R + 2ih$, $-R+2ih$ oriented counterclockwise, and 
detours at $t = 0$ and $t = 2ih$,
\begin{align}
    \int\limits_{-R}^{-\delta} + \int\limits_{\mathcal{C}_0} + \int\limits_{\delta}^{R} + \int\limits_{R}^{R+2ih} + \int\limits_{R + 2ih}^{\delta + 2ih} + \int\limits_{\mathcal{C}_{2ih}} + \int\limits_{-\delta + 2ih}^{-R + 2ih} + \int\limits_{-R + 2ih}^{-R} = 0. \label{contourTr}
\end{align}

On the vertical edge $t= R+iy$ ($0\leq y\leq 2h$),
\begin{align}
    |F(R+iy)| = \frac{1}{h} \frac{|e^{st}|}{|1 - e^{\pi t /h}|} \leq 
    \frac{1}{h}\frac{e^{\varepsilon R} e^{-ky}}{e^{\pi R/h} - 1},
\end{align}
and $|F(R+iy)| \to 0$ as $R\to \infty$ since $\varepsilon < \pi/h$. 

On the vertical edge $t = -R + iy$,
\begin{align}
    |F(-R+iy)| = \frac{1}{h}\frac{e^{-\varepsilon R - ky}}{|1 - e^{-\pi R/h}e^{i\pi y/h}|} \leq \frac{1}{h}\frac{e^{-\varepsilon R - ky}}{1 - e^{\pi R/h}}
\end{align}
whose limit as $R\to \infty$ also vanishes.

We also note that $F(t + 2ih) = F(t)\exp(2ish)${. It follows that,}
\begin{align}
    \left(\,\int\limits_{-R}^{-\delta} + \int\limits_{\delta}^{R}\,\right) F(t)  - 
    \left(\,\int\limits_{-R+2ih}^{-\delta+2ih}+ \int\limits_{\delta+2ih}^{R+2ih}\,\right) F(t) = 
    \left(\,\int\limits_{-R}^{-\delta} + \int\limits_{\delta}^{R} \,\right) F(t) - \left(\,\int\limits_{-R}^{-\delta} + \int\limits_{\delta}^{R} \,\right) F(t+2ih),
\end{align}

\no and the expression yields $(1 - \exp({2ish})) m(k,\varepsilon)$. Thus in the limit $R\to \infty$ and $\delta\to 0$ the relation~\eqref{contourTr} becomes,
\begin{align}
    \frac{1 - e^{2ish}}{i\pi} m(k,\varepsilon) =  {\rm Res}_{t=0} F(t) + {\rm Res}_{t=2ih} F(t) = - \frac{1 + e^{2ish}}{\pi},
\end{align}
or equivalently, 
\begin{align}
    m(k,\varepsilon) = -i \frac{1 + e^{2ish}}{ 1 - e^{2ish}} = -i\coth (k-i\varepsilon)h,
\end{align}
and the correct multiplier is found by letting $\varepsilon \to 0$. The result for $k<0$ is obtained by complex conjugation.

\section{Data for Verification}\label{sec:Verification}

In this section, we report the data necessary to reproduce the figures in the body of this document. Tables~\ref{tab:verification18}-\ref{tab:verification2530} provide the Steepness $\mathcal{S}$, depth $d$, conformal depth $h$, and bifurcation parameter $\gamma$ for the waves whose spectra are shown in the various figures. 

\begin{table}
    \centering
    \begin{tabular}{|c||c|c|c|c|}
       \hline
       \text{Figure} & $\mathcal{S}$ &$d$&$h$&$\gamma$
       \\
       \hline 
       \ref{fig:LowAmpSpectrumPic}(a-c) &0.0322571751882788& 1.500000000&1.494413498328313&0.958176470588239\\
       \ref{fig:BFtheoryerror}(a)&0.0139784263990267&10.0000000000&9.999037620821275&1.000964705882343 \\
       \ref{fig:BFtheoryerror}(b)&0.0562148283691148&10.0000000000&9.984910036858697&1.015717647058815 \\
       \ref{fig:BFtheoryerror}(c)&0.0031169900176312&1.5000000000&1.499947038538703&951456000000004 \\
       \ref{fig:BFtheoryerror}(d) &0.0698864537878068&1.5000000000&1.475394168420119&0.983470588235296\\
       \ref{fig:deepBFSplit}(a) &0.1084838861798069&100.0000000000&99.950021010796178&1.059700000000000 \\
       \ref{fig:deepBFSplit}(b) &0.1092130806237265&100.0000000000&99.949488815926415&1.060520675001702\\
       \ref{fig:deepBFSplit}(c)&0.1099452019489116& 100.0000000000&99.948956242468725&1.061350000000000 \\
       \ref{fig:deepBFSplit}(d)&0.1400868760399874&100.0000000000 &99.935700955099861&1.092572008086340 \\
       \ref{fig:deepBFSplit}(e)&0.1401022388123025& 100.0000000000&99.935705728433504&1.092564354043170 \\
       \ref{fig:deepBFSplit}(f)&0.1401175795084196 &100.0000000000 &99.935710429703292&1.092556700000000\\
       \ref{fig:DeepPeriodDoubleBif}(a)&0.1289100582163258 &100.0000000000 &99.936855749513356 & 1.084148500000000 \\
       \ref{fig:DeepPeriodDoubleBif}(b) &0.1289154634087621 &100.0000000000 &99.936853244004539&1.084155000000000 \\
       \ref{fig:DeepPeriodDoubleBif}(c)&0.1289204531502076&100.0000000000 &99.936850931954638&1.084161000000000 \\
       \ref{fig:DeepPeriodDoubleBif}(d)&0.1404873450013843&100.0000000000 &99.935798489809045&1.092381000000000 \\
       \ref{fig:DeepPeriodDoubleBif}(e)&0.1404878244479173&100.0000000000&99.935798565901777&1.092380800000000\\
       \ref{fig:DeepPeriodDoubleBif}(f) & 0.1404965045966740&100.0000000000 &99.935799923705133&1.092377200000000\\
       \ref{fig:DeepHamiltonianExtremizer}(a) &0.1364144666687571&100.0000000000&99.934811507480930&1.092008000000000 \\
       \ref{fig:DeepHamiltonianExtremizer}(b)&0.1366035499796107&100.0000000000&99.934816911608650&1.092137929609532 \\
       \ref{fig:DeepHamiltonianExtremizer}(c) &0.1368557680634604 &100.0000000000& 99.934830894952114&1.092300000000000\\
       \ref{fig:DeepHamiltonianExtremizer}(d)&0.1407860519677011&100.0000000000&99.935822088705422&1.092288500000000 \\
       \ref{fig:DeepHamiltonianExtremizer}(e)&0.1407965475211998&100.0000000000&99.935822020903217&1.092286777241020 \\
       \ref{fig:DeepHamiltonianExtremizer}(f)&0.1408079375019603&100.0000000000&99.935821880596663&1.092285054482040 \\
       \ref{fig:DeepDominanceExchange}(a)&0.1394245281884902&100.0000000000&99.935459175380018&1.092850000000000 \\
       \ref{fig:DeepDominanceExchange}(b)&0.1394647831259749&100.0000000000&99.935474728614835&1.092837500000000 \\
       \ref{fig:DeepDominanceExchange}(c)&0.1394802926429113&100.0000000000&99.935480722754377&1.092832500000000 \\
       \ref{fig:DeepDominanceExchange}(d) &0.1394894509094608 &100.0000000000& 99.935484262000656&1.092829500000000\\
       \ref{fig:DeepDominanceExchange}(e)&0.1394970022245159&100.0000000000&99.935487179890714&1.092827000000000 \\
       \ref{fig:DeepDominanceExchange}(f) &0.1395148410937754&100.0000000000&99.935494070948621&1.092821000000000\\
       \ref{fig:DeepDominanceExchange}(g)&0.1395380437141062&100.0000000000&99.935503027336622&1.092813000000000 \\
       \ref{fig:DeepDominanceExchange}(h)&0.1395744736984216&100.0000000000& 99.935517065421749&1.092800000000000\\
       \ref{fig:DeepDominanceExchange}(i)&0.1405658442065370&100.0000000000&99.935809388347806&1.092350000000000 \\
       \ref{fig:DeepDominanceExchange}(j)&0.1405850778475432&100.0000000000&99.935811566364436&1.092343000000000 \\
       \ref{fig:DeepDominanceExchange}(k) & 0.1405873223783222&100.0000000000&99.935811807582368&1.092342200000000 \\
       \ref{fig:DeepDominanceExchange}(l)&0.1405895771112817&100.0000000000&99.935812047156460&1.092341400000000 \\
       \ref{fig:DeepDominanceExchange}(m)&0.1405918422546966&100.0000000000&99.935812285067101&1.092340600000000 \\
       \ref{fig:DeepDominanceExchange}(n)&0.1405941180234125&100.0000000000&99.935812521294125&1.092339800000000 \\
       \ref{fig:DeepDominanceExchange}(o)&0.1405964046391337&100.0000000000&99.935812755816755&1.092339000000000 \\
       \ref{fig:DeepDominanceExchange}(p)&0.1406007220822797&100.0000000000&99.935813190877880&1.092337500000000 \\
       \ref{fig:DeepDominanceExchange}(q)&0.1406050800511058&100.0000000000&99.935813619723973&1.092336000000000 \\
       \ref{fig:DeepDominanceExchange}(r)&0.1406080087044444&100.0000000000&99.935813902091866&1.092335000000000 \\
       \ref{fig:DeepDominanceExchange}(s)&0.1406169125786818&100.0000000000&99.935814731711261&1.092332000000000 \\
       \ref{fig:DeepDominanceExchange}(t)&0.1406384552340069 &100.0000000000& 99.935816558269352&1.092325000000000 \\
       \ref{fig:deepBFReturn}(a)&0.1387335902704956&100.0000000000&99.935207067036288&1.092951300000000 \\
       \ref{fig:deepBFReturn}(b)&0.1387727877955640&100.0000000000&99.935220138516584&1.092951300000000 \\
       \ref{fig:deepBFReturn}(c) &0.1387950343788565&100.0000000000&99.935227639936983&1.092951000000000
       \\
       \hline
    \end{tabular}
    \caption{Wave information for Figs.~\ref{fig:LowAmpSpectrumPic}-\ref{fig:deepBFReturn}.}
    \label{tab:verification18}
\end{table}

\begin{table}
    \centering
    \begin{tabular}{|c||c|c|c|c|}
       \hline
       \text{Figure} & $\mathcal{S}$ &$d$&$h$&$\gamma$
       \\
       \hline 
       \ref{fig:deepBFSplit10}(a) & 0.1084838874592908&10.0000000000&9.950021009798734&1.059700000000000 \\
       \ref{fig:deepBFSplit10}(b)&0.1092130818877678& 10.0000000000&9.949488814946099&1.060520675001702 \\
       \ref{fig:deepBFSplit10}(c) &0.1099452031977612& 10.0000000000&9.948956241505870&1.061350000000000\\
       \ref{fig:deepBFSplit10}(d)&0.1400868708786352& 10.0000000000&9.935700954253297&1.092572008086340 \\
       \ref{fig:deepBFSplit10}(e)&0.1401022336583568 & 10.0000000000&9.935705727607569&1.092564354043170 \\
       \ref{fig:deepBFSplit10}(f) &0.1401175743596187& 10.0000000000&9.935710428897803&1.092556700000000\\
       \ref{fig:DeepPeriodDoubleBif10}(a) & 0.1289100592901538 & 10.0000000000&9.936855749187439&1.084148500000000 \\
       \ref{fig:DeepPeriodDoubleBif10}(b)&0.1289154644826985& 10.0000000000&9.936853243678922&1.084155000000000 \\
       \ref{fig:DeepPeriodDoubleBif10}(c)&0.1289204542242441&10.0000000000 & 9.936850931629296& 1.084161000000000 \\
       \ref{fig:DeepPeriodDoubleBif10}(d)&0.1404873389925340&10.0000000000 & 9.935798489503071&1.092381000000000 \\
       \ref{fig:DeepPeriodDoubleBif10}(e)& 0.1404878184359337 &10.0000000000 &9.935798565596546&1.092380800000000\\
       \ref{fig:DeepPeriodDoubleBif10}(f) & 0.1404964985263603& 10.0000000000&9.935799923413613&1.092377200000000\\
       \ref{fig:DeepHamiltonianExtremizer10}(a) &0.1364144690025666&10.0000000000&9.934811508066986&1.092008000000000\\
       \ref{fig:DeepHamiltonianExtremizer10}(b) &0.1366035524821844&10.0000000000&9.934816912271838&   1.092137929609532\\
       \ref{fig:DeepHamiltonianExtremizer10}(c)&0.1368557708471587&10.0000000000&9.934830895737853&1.092300000000000 \\
       \ref{fig:DeepHamiltonianExtremizer10}(d) &0.1407860383609153&10.0000000000&9.935822089277361&1.092288500000000\\
       \ref{fig:DeepHamiltonianExtremizer10}(e)&0.1407965329206181&10.0000000000&9.935822021556993&1.092286777241020 \\
       \ref{fig:DeepHamiltonianExtremizer10}(f) &0.1408079216046448&10.0000000000&9.935821881354022&1.092285054482040\\
       \ref{fig:DeepDominanceExchange10}(a)&0.1394245201796010&10.0000000000&9.935459173112919&1.092850000000000 \\
       \ref{fig:DeepDominanceExchange10}(b)&0.1394647755076759&10.0000000000&9.935474726496441&1.092837500000000 \\
       \ref{fig:DeepDominanceExchange10}(c)&0.1394802851622372&10.0000000000&9.935480720689199&1.092832500000000 \\
       \ref{fig:DeepDominanceExchange10}(d)&0.1394894435069745&10.0000000000&9.935484259965936&1.092829500000000 \\
       \ref{fig:DeepDominanceExchange10}(e)& 0.1394969948848493&10.0000000000 &9.935487177880589&1.092827000000000\\
       \ref{fig:DeepDominanceExchange10}(f)&0.1395148338968405&10.0000000000&9.935494068994823&1.092821000000000 \\
       \ref{fig:DeepDominanceExchange10}(g)&0.1395380366915907&10.0000000000&9.935503025452608&1.092813000000000 \\
       \ref{fig:DeepDominanceExchange10}(h)&0.1395744669263729&10.0000000000&9.935517063640148&1.092800000000000 \\
       \ref{fig:DeepDominanceExchange10}(i)&0.1405658375372757&10.0000000000&9.935809388175354&1.092350000000000 \\
       \ref{fig:DeepDominanceExchange10}(j)&0.1405850709585287&10.0000000000&9.935811566228981&1.092343000000000 \\
       \ref{fig:DeepDominanceExchange10}(k)&0.1405873154615298&10.0000000000&9.935811807451380&1.092342200000000 \\
       \ref{fig:DeepDominanceExchange10}(l)&0.1405895701663409&10.0000000000&9.935812047029980&1.092341400000000 \\
       \ref{fig:DeepDominanceExchange10}(m)&0.1405918352810291&10.0000000000&9.935812284945188& 1.092340600000000\\
       \ref{fig:DeepDominanceExchange10}(n)&0.1405941110204202&10.0000000000&9.935812521176837&1.092339800000000 \\
       \ref{fig:DeepDominanceExchange10}(o)&0.1405963976065700&10.0000000000&9.935812755704161&1.092339000000000 \\
       \ref{fig:DeepDominanceExchange10}(p)&0.1406007149914964&10.0000000000&9.935813190774217&1.092337500000000 \\
       \ref{fig:DeepDominanceExchange10}(q)&0.1406050729006742&10.0000000000&9.935813619629471&1.092336000000000 \\
       \ref{fig:DeepDominanceExchange10}(r)&0.1406080015118698&10.0000000000& 9.935813902003604&1.092335000000000 \\
       \ref{fig:DeepDominanceExchange10}(s)&0.1406169052542018&10.0000000000&9.935814731642370&   1.092332000000000 \\
       \ref{fig:DeepDominanceExchange10}(t)&0.1406384475552072&10.0000000000&9.935816558250236&1.092325000000000 \\
       \ref{fig:deepBFReturn10}(a) &0.1387338463018262&10.0000000000&9.935207152590371&1.092951300000000\\
       \ref{fig:deepBFReturn10}(b) &0.1387725309472832&10.0000000000&9.935220053043675&1.092951300000000\\
       \ref{fig:deepBFReturn10}(c) &0.1387949146084616&10.0000000000&9.935227600183236&1.092951000000000
       \\
       \hline
    \end{tabular}
    \caption{Wave information for Figs.~\ref{fig:deepBFSplit10}-\ref{fig:deepBFReturn10}.}
    \label{tab:verification913}
\end{table}

\begin{table}
    \centering
    \begin{tabular}{|c||c|c|c|c|}
       \hline
       \text{Figure} & $\mathcal{S}$ &$d$&$h$&$\gamma$
       \\
       \hline 
       \ref{fig:DeepTransitionVariance}(a)&0.1350202493457308&10.0000000000&9.934891325020265&1.090871723529410 \\
       \ref{fig:DeepTransitionVariance}(b)&0.1334090786668697&5.0000000000&4.935205679206170&1.089257128539165 \\
       \ref{fig:DeepTransitionVariance}(c)&0.1324566241591973&3.5000000000&3.435597697145356&1.087662949336391 \\
       \ref{fig:DeepTransitionVariance}(d)&0.1294568333224671 &2.5000000000&2.437339116172173&1.080540000000008\\
       \ref{fig:DeepTransitionVariance}(e)&0.1257942594388506&2.0000000000&1.940003972202855&1.069022519040273 \\
       \ref{fig:DeepTransitionVariance}(f) &0.1224087255100960&1.7500000000&1.692548062601913&1.057727914148417\\
       \ref{fig:DeepTransitionVariance}(g)&0.1349811641296698 &10.0000000000&9.934896294015488&1.090836164860679\\
       \ref{fig:DeepTransitionVariance}(h)&0.1334029857371810&5.0000000000&4.935207193267978&1.089250759396113 \\
       \ref{fig:DeepTransitionVariance}(i)&0.1318849793712817&3.5000000000&3.435771695270530&1.087034941362258\\
       \ref{fig:DeepTransitionVariance}(j) &0.1292968734506536&2.5000000000&2.437393183802317&1.080357750452765\\
       \ref{fig:DeepTransitionVariance}(k)&0.1257927931211764&2.0000000000&1.940004421731789&1.069020849145977 \\
       \ref{fig:DeepTransitionVariance}(l) &0.1224080736858908&1.7500000000&1.692548236096807&1.057727180001439\\
       \ref{fig:DeepTransitionVariance}(m)&0.1347996652213312&10.0000000000&9.934921122974393&1.090668872941175 \\
       \ref{fig:DeepTransitionVariance}(n)&0.1333642796386167&5.0000000000&4.935216869073331&1.089210242135856 \\
       \ref{fig:DeepTransitionVariance}(o)&0.1317913238827097&3.5000000000&3.435801944566906&1.086930580748386 \\
       \ref{fig:DeepTransitionVariance}(p)&0.1291417101814540&2.5000000000&2.437446864665544&1.080180000000008 \\
       \ref{fig:DeepTransitionVariance}(q)&0.1257815054568018& 2.0000000000&1.940007886145332&1.069007990838875\\
       \ref{fig:DeepTransitionVariance}(r) &0.1224076219647318&1.7500000000&1.692548356408556&1.057726671216747\\
       \ref{fig:moderateSpecEvolve}(a)  &0.1159008356608256&1.5000000000&1.446803626884785&1.038235294117642\\
       \ref{fig:moderateSpecEvolve}(b)&0.1163124379251726& 1.5000000000&1.446695439545478&1.038715056295951\\
       \ref{fig:moderateSpecEvolve}(c)&0.1163249028603407& 1.5000000000&1.446692319728012&1.038729411764701 \\
       \ref{fig:moderateSpecEvolve}(d)&0.1168116389763304&1.5000000000& 1.446578070575458&1.039281176470583\\
       \ref{fig:moderateSpecEvolve}(e)&0.1168274043221427&1.5000000000&1.446574624361566&1.039298745098035 \\
       \ref{fig:moderateSpecEvolve}(f)&0.1168276630342954&1.5000000000 & 1.446574568023422&1.039299033239958\\
       \ref{fig:moderateSpecEvolve}(g)&0.1168283902541746&1.5000000000&1.446574409389707&1.039299843137250 \\
       \ref{fig:moderateSpecEvolve}(h)&0.1168333209737715&1.5000000000&1.446573335264687&1.039305333333329 \\
       \ref{fig:moderatePeriodDoubling}(a,e)&0.1168402269516181&1.5000000000&1.446571833601174&1.039313019607840\\
       \ref{fig:moderatePeriodDoubling}(b,f)&0.1169303262891707&1.5000000000&1.446552532548504&1.039412941176466\\
       \ref{fig:moderatePeriodDoubling}(c,g)&0.1169975558369690&1.5000000000&1.446538486435898&1.039487058823525\\
       \ref{fig:moderateInfinity}(a)&0.1197315050532925&1.5000000000&1.446277219309998&1.042046176470583\\
       \ref{fig:moderateInfinity}(b)&0.1197402160161417&1.5000000000&1.446277541397576&1.042052352941171\\
       \ref{fig:moderateInfinity}(c)&0.1197467652182646&1.5000000000&1.446277789250907&1.042056985294112\\
       \ref{fig:17127Conjecture}(a) &0.1217589865963644 &1.7132000000&1.656231561700060&1.055554547277044 \\
       \ref{fig:17127Conjecture}(b) & 0.1217589865975596&1.7132000000 &1.656231561700060&1.055554547278399 \\
       \ref{fig:17127Conjecture}(c)&0.1217589865987770 &1.7132000000&1.656231561699435&1.055554547279755\\
       \ref{fig:17127Conjecture}(d)&0.1217604705506629&1.7132812500&1.656311708710933&1.055559515997856 \\
       \ref{fig:17127Conjecture}(e,g)&0.1217604705521647&1.7132812500 & 1.656311708710163&1.055559515999528\\
       \ref{fig:17127Conjecture}(f)&0.1217604705551410& 1.7132812500&1.656311708709392&1.055559516002872\\
       \hline
    \end{tabular}
    \caption{Wave information for Figs.~\ref{fig:DeepTransitionVariance}-\ref{fig:17127Conjecture}}
    \label{tab:verification1418}
\end{table}
\begin{table}
    \centering
    \begin{tabular}{|c||c|c|c|c|}
       \hline
       \text{Figure} & $\mathcal{S}$ &$d$&$h$&$\gamma$
       \\
       \hline 
       \ref{fig:shallowTransitionModerate}(a-b)&0.1227676198318328&1.5000000000&1.446940938127524& 1.042640671846749\\
       \ref{fig:shallowTransitionModerate}(a)&0.0190372164977516&1.3500000000&1.347966285669965&0.937535634500000\\
       \ref{fig:shallowTransitionModerate}(b)&0.0366115868403977&1.3500000000&1.342604636145576&0.944635634500000\\
       \ref{fig:shallowTransitionModerate}(c)&0.0982857127129607&1.3500000000&1.306152877597880&1.004898883000001\\
       \ref{fig:shallowTransitionModerate}(d)&0.1118378467181499&1.3500000000&1.299966903300511&1.023055118125001\\
       \ref{fig:shallowTransitionModerate}(e)&0.1118952299860297&1.3500000000&1.299955606643625&1.023119501937501\\
       \ref{fig:shallowTransitionModerate}(f)&0.1119144184311316&1.3500000000&1.299951879342278&1.023140963208334\\
       \ref{fig:shallowTransitionModerate}(g)&0.1121864691780277&1.3500000000&1.299901795362295&1.023441421000001\\
       \ref{fig:shallowTransitionModerate}(h)&0.1133174452311304&1.3500000000&1.299754028840432&1.024600330750000\\
       \ref{fig:shallowTransitionModerate}(i)&0.1144018256107737&1.3500000000&1.299719702560374&1.025527458550000\\
       \ref{fig:shallowTransitionModerate}(j)&0.1147290967415574&1.3500000000&1.299733587086118&1.025759240500000\\
       \ref{fig:shallowTransition1}(a)&0.0933847133809392&1.0000000000&0.961430578907077&0.961600000000001\\
       \ref{fig:shallowTransition1}(b)&0.0945573839086110&1.0000000000&0.961209667739831&0.963066666666667\\
       \ref{fig:shallowTransition1}(c)&0.0945910232238031&1.0000000000&0.961204659101888&0.963106372499995\\
       \ref{fig:shallowTransition1}(d)&0.0945937962196131&1.0000000000&0.961204249773268&0.963109638867182\\
       \ref{fig:shallowTransition1}(e,f)&0.0946708602691384&1.0000000000&0.961193092717808&   0.963200000000001\\
       \ref{fig:shallowTransition1}(g)&0.0954954016265506&1.0000000000&0.961101726216245&0.964111111111112\\
       \ref{fig:shallowTransition1}(h)&0.0966581670615665&1.0000000000&0.961072927203438&0.965172000000001\\
       \ref{fig:shallowTransition1}(i)&0.096662164799051&1.0000000000& 0.961073058310156&0.965175070630807\\
       \ref{fig:shallowTransition1}(j)&0.0966858646500630&1.0000000000&0.961073870382705&0.965193179999994\\
       \ref{fig:shallowTransition1Zoom}(a)&0.0953891702013280&1.0000000000&0.961110469731974&0.964000000000001\\
       \ref{fig:shallowTransition1Zoom}(b)&0.0954710361720873&1.0000000000&   0.961103648279007&0.964085806511110\\
       \ref{fig:shallowTransition1Zoom}(c)&0.0954739985807524&1.0000000000&0.961103411941951&0.964088888888890\\
       \ref{fig:shallowTransition1Zoom}(d)&0.0954954016265506&1.0000000000&0.961101726216245&0.964111111111112\\
       \ref{fig:shallowTransition1Zoom}(e)&0.0966488941836608&1.0000000000&0.961072629696847&0.965164859999995\\
       \ref{fig:shallowWaterTransition2}(a,f)&0.0553613623381010&0.5000000000&0.484120772606954&0.782047767523886\\
       \ref{fig:shallowWaterTransition2}(b,g)&0.0553636487895267&0.5000000000&0.484120817898444&0.782049875073963\\
       \ref{fig:shallowWaterTransition2}(c,h)&0.0553668552781862&0.5000000000&0.484120882293311&0.782052825644071\\
       \ref{fig:shallowWaterTransition2}(d,i)&0.0554531212716224&0.5000000000&0.484122990427620&0.782129961976895\\
       \ref{fig:shallowWaterTransition2}(e,j)&0.0554536335207901&0.5000000000&0.484123005153427&0.782130406904134\\
       \ref{fig:deepFluidCompilation}(a)&0.0607821065414897&10.0000000000&9.982462874893928&1.018399999999992\\
       \ref{fig:deepFluidCompilation}(b)&0.1099167301207238&10.0000000000&9.948976918358726&1.061317647058821\\
       \ref{fig:deepFluidCompilation}(c)&0.1099399822505714&10.0000000000&9.948960032679789&1.061344067023779\\
       \ref{fig:deepFluidCompilation}(d)&0.1104320398507452&10.0000000000&9.948603180303978&1.061904411764704\\
       \ref{fig:deepFluidCompilation}(e)&0.1289044841565373&10.0000000000&9.936858334510015& 1.084141795166014\\
       \ref{fig:deepFluidCompilation}(f)&0.1290538056877752&10.0000000000&9.936789457425297&1.084321205882353\\
       \ref{fig:deepFluidCompilation}(g)&0.1347996652213312&10.0000000000&9.934921122974393&1.090668872941175\\
       \ref{fig:deepFluidCompilation}(h)&0.1349819248807417&10.0000000000&9.934896196006781&1.090836858584557\\
       \ref{fig:deepFluidCompilation}(i)&0.1350202493457308&10.0000000000&9.934891325020265&1.090871723529410\\
       \ref{fig:deepFluidCompilation}(j)&0.1364144690025666&10.0000000000&1.092008000000000&9.934811508066986\\
       \ref{fig:deepFluidCompilation}(k)&0.1366035524821844&10.0000000000&9.934816912271838&1.092137929609532\\
       \ref{fig:deepFluidCompilation}(l)&0.1368557708471587&10.0000000000&9.934830895737853&1.092300000000000\\
       \hline
    \end{tabular}
    \caption{Wave information for Figs.~\ref{fig:shallowTransitionModerate}-\ref{fig:deepFluidCompilation}}
    \label{tab:verification1924}
\end{table}

\begin{table}
    \centering
    \begin{tabular}{|c||c|c|c|c|}
       \hline
       \text{Figure} & $\mathcal{S}$ &$d$&$\gamma$
       \\
       \hline 
       \ref{fig:moderateFluidCompilation}(a)&0.0786204165203477&1.5000000000&1.469620972977528& 0.992070588235295\\
       \ref{fig:moderateFluidCompilation}(b)&0.1001227140861328&1.5000000000&1.454962594473381&1.017482352941174\\
       \ref{fig:moderateFluidCompilation}(c)&0.1163124379251726&1.5000000000& 1.446695439545478&1.038715056295951\\
       \ref{fig:moderateFluidCompilation}(d)&0.1164109670375048&1.5000000000&1.446671037314105&1.038828235294113\\
       \ref{fig:moderateFluidCompilation}(e)&0.1168116389763304&1.5000000000&1.446578070575458&1.039281176470583\\
       \ref{fig:moderateFluidCompilation}(f)&0.1168276630342954&1.5000000000&1.446574568023422&1.039299033239958\\
       \ref{fig:moderateFluidCompilation}(g)&0.1168382534596610&1.5000000000&1.446572262417482&1.039310823529408\\
       \ref{fig:moderateFluidCompilation}(h)&0.1169900686930287&1.5000000000&1.446540035556394&1.039478823529407\\
       \ref{fig:moderateFluidCompilation}(i)&0.1181666900991903&1.5000000000&1.446346935313008&1.040705882352936\\
       \ref{fig:moderateFluidCompilation}(j)&0.1197315050532925&1.5000000000&1.446277219309998&1.042046176470583\\
       \ref{fig:moderateFluidCompilation}(k)&0.1197402160161417&1.5000000000&1.446277541397576&1.042052352941171\\
       \ref{fig:moderateFluidCompilation}(l)&0.1197467652182646&1.5000000000&1.446277789250907&1.042056985294112\\
       \ref{fig:shallowFluidCompilation1}(a)&0.0506337613980056&1.0000000000&0.984722032529622&0.901375999999998\\
       \ref{fig:shallowFluidCompilation1}(b)&0.0850958463225489&1.0000000000&0.964611147746647&0.949200000000000\\
       \ref{fig:shallowFluidCompilation1}(c)&0.0900064534279133&1.0000000000&0.962458233880189&0.956800000000000\\
       \ref{fig:shallowFluidCompilation1}(d)&0.0940093947879626&1.0000000000&0.961302092216064&0.962400000000001\\
       \ref{fig:shallowFluidCompilation1}(e)&0.0945573839086110&1.0000000000&0.961209667739831&0.963066666666667\\
       \ref{fig:shallowFluidCompilation1}(f)&0.0945933583306781&1.0000000000&0.961204314299727&0.963109123124995\\
       \ref{fig:shallowFluidCompilation1}(g)&0.0946708602691384&1.0000000000&0.961193092717808&0.963200000000001\\
       \ref{fig:shallowFluidCompilation1}(h)&0.0950026661284335&1.0000000000&0.961150001701916&0.963579479999994\\
       \ref{fig:shallowFluidCompilation1}(i)&0.0954526754025811&1.0000000000&0.961105129524005&0.964066666666667\\
       \ref{fig:shallowFluidCompilation1}(j)&0.0964697555916962&1.0000000000&0.961068652395742&0.965022222222223\\
       \ref{fig:shallowFluidCompilation1}(k)&0.096662164799051&1.0000000000& 0.961073058310156&0.965175070630807\\
       \ref{fig:shallowFluidCompilation1}(l)&0.0967400890231041&1.0000000000&0.961075954300692&0.965234000000001\\
        \ref{fig:shallowFluidCompilation1}(a)&0.0588900506985828&0.5523500000&0.534004369482761&0.807893168515626\\
        \ref{fig:shallowFluidCompilation1}(b)&0.0589583502180294&0.5523500000&0.533997374018989&0.807993168515626\\
        \ref{fig:shallowFluidCompilation1}(c)&0.0591686463689716&0.5523500000&0.533977789632948&0.808293168515626\\
        \ref{fig:shallowFluidCompilation1}(d)&0.0593140155053370&0.5523500000&0.533966038906263&0.808493168515626\\
        \ref{fig:shallowFluidCompilation1}(e)&0.0593348354004358&0.5523500000&0.533964479387138&0.808521293515626\\
        \ref{fig:shallowFluidCompilation1}(f)&0.0593884992363372&0.5523500000&0.533960604953699&0.808593168515626\\
        \ref{fig:shallowFluidCompilation1}(g)&0.0604442574302297&0.5523500000&0.533931435907558&0.809793168515626\\
        \ref{fig:shallowFluidCompilation1}(h)&0.0604738177333433&0.5523500000&0.533932042761556&0.809819828671876\\
        \ref{fig:shallowFluidCompilation1}(i)&0.0604738723282032&0.5523500000&0.533932043961012&0.809819877500001\\
        \ref{fig:shallowFluidCompilation1}(j)&0.060473888047605&0.5523500000&0.533932044306340&0.809819891558679\\
        \ref{fig:shallowFluidCompilation1}(k)&0.0604738996262704&0.5523500000&0.533932044560863&0.809819901914063\\
        \ref{fig:shallowFluidCompilation1}(l)&0.0604739269247632&0.5523500000&0.533932045160796&0.809819926328125\\
       
       \ref{fig:shallowFluidCompilation2}(a)&0.0539614355478350&0.5000000000&0.484176570930851&0.780302716059997\\
       \ref{fig:shallowFluidCompilation2}(b)&0.0543385664675348&0.5000000000&0.484146632655817&0.780848993039997\\
       \ref{fig:shallowFluidCompilation2}(c)&0.0543820851907898&0.5000000000&0.484143822237737&0.780908927936025\\
       \ref{fig:shallowFluidCompilation2}(d)&0.0543867774605872&0.5000000000&0.484143527490901&0.780915349532028\\
       \ref{fig:shallowFluidCompilation2}(e)&0.0545681053317078&0.5000000000&0.484133397171083&0.781157229648138\\
       \ref{fig:shallowFluidCompilation2}(f)&0.0550234869453247&0.5000000000&0.484119458802948&0.781705205840388\\
       \ref{fig:shallowFluidCompilation2}(g)&0.0552989811020089&0.5000000000&0.484119730360823& 0.781989124942990\\
       \ref{fig:shallowFluidCompilation2}(h)&0.0553613623381010&0.5000000000&0.484120772606954&0.782047767523886\\
       \ref{fig:shallowFluidCompilation2}(i)&0.0553668552781862&0.5000000000&0.484120882293311&0.782052825644071\\
       \ref{fig:shallowFluidCompilation2}(j)&0.0553778980543076&0.5000000000&0.484121111673090&0.782062941884442\\
       \ref{fig:shallowFluidCompilation2}(k)&0.0554536335207901&0.5000000000&0.484123005153427& 0.782130406904134\\
       \ref{fig:shallowFluidCompilation2}(l)&0.0554540920285873&0.5000000000&0.484123018311058&0.782130804996926\\
       \ref{fig:A21Proof} & 0.0975352915462030 &1.0000000000&0.961144514487072&0.965721999999997\\
       \hline
       \hline
    \end{tabular}
    \caption{Wave information for Figs.~\ref{fig:moderateFluidCompilation}-\ref{fig:A21Proof}}
    \label{tab:verification2530}
\end{table}

\section*{Acknowledgements}
The authors wish to acknowledge Ali Aghaev, Pavel Lushnikov, and Dmitry Pelinovsky, for helpful conversations. The work of Eleanor Byrnes was funded partially by an ARCS Fellowship and a Rodney Mason Wan Fellowship. 

\bibliographystyle{plain}
\bibliography{bibliography}

\begin{thebibliography}{10}

\bibitem{aghaev2027}
A~Aghayev, E~Byrnes, and DE~Pelinovsky.
\newblock Stokes waves in a finite-depth fluid via a conformal transformation.
\newblock {\em Journal of Fluid Mechanics}, submitted.

\bibitem{amick1987behavior}
CJ~Amick and LE~Fraenkel.
\newblock On the behavior near the crest of waves of extreme form.
\newblock {\em Transactions of the American Mathematical Society}, 299(1):273--298, 1987.

\bibitem{amick1982stokes}
CJ~Amick, LE~Fraenkel, and JF~Toland.
\newblock On the {S}tokes conjecture for the wave of extreme form.
\newblock {\em Acta Math}, 1982.

\bibitem{benjamin1967instability}
TB~Benjamin.
\newblock Instability of periodic wavetrains in nonlinear dispersive systems.
\newblock {\em Proceedings of the Royal Society of London. Series A. Mathematical and Physical Sciences}, 299(1456):59--76, 1967.

\bibitem{benjamin1967disintegration}
TB~Benjamin and JE~Feir.
\newblock The disintegration of wave trains on deep water part 1. theory.
\newblock {\em Journal of Fluid Mechanics}, 27(3):417--430, 1967.

\bibitem{berti2025higher}
M~Berti, L~Corsi, A~Maspero, and P~Ventura.
\newblock On higher order isolas of unstable stokes waves.
\newblock {\em arXiv preprint arXiv:2501.01390}, 2025.

\bibitem{berti2022deep}
M~Berti, A~Maspero, and P~Ventura.
\newblock Full description of {B}enjamin-{F}eir instability of stokes waves in deep water.
\newblock {\em Inventiones mathematicae}, 230(2):651--711, 2022.

\bibitem{berti2023shallow}
M~Berti, A~Maspero, and P~Ventura.
\newblock Benjamin-{F}eir instability of {S}tokes waves in finite depth.
\newblock {\em Archive for Rational Mechanics and Analysis}, 247(5):91, 2023.

\bibitem{berti2023critical}
M~Berti, A~Maspero, and P~Ventura.
\newblock Stokes waves at the critical depth are modulational unstable.
\newblock {\em arXiv preprint arXiv:2306.13513}, 2023.

\bibitem{bridges1995proof}
TJ~Bridges and A~Mielke.
\newblock A proof of the {B}enjamin-{F}eir instability.
\newblock {\em Archive for rational mechanics and analysis}, 133:145--198, 1995.

\bibitem{byrnes2025stokes}
E~Byrnes, B~Deconinck, and A~Semenova.
\newblock Stokes waves in water of finite depth.
\newblock {\em arXiv preprint arXiv:2506.03436}, 2025.

\bibitem{creedon2023BF}
RP~Creedon and B~Deconinck.
\newblock A high-order asymptotic analysis of the {B}enjamin--{F}eir instability spectrum in arbitrary depth.
\newblock {\em Journal of Fluid Mechanics}, 956:A29, 2023.

\bibitem{creedon2022high}
RP~Creedon, B~Deconinck, and O~Trichtchenko.
\newblock High-frequency instabilities of {S}tokes waves.
\newblock {\em Journal of Fluid Mechanics}, 937:A24, 2022.

\bibitem{deconinck2023instability}
B~Deconinck, AA~Dyachenko, PM~Lushnikov, and A~Semenova.
\newblock The instability of near-extreme {S}tokes waves.
\newblock {\em Proceedings of the National Academy of Sciences}, 120(32), 2023.

\bibitem{deconinck2024Recurrence}
B~Deconinck, SA~Dyachenko, and A~Semenova.
\newblock Self-similarity and recurrence in stability spectra of near-extreme stokes waves.
\newblock {\em Journal of Fluid Mechanics}, 995:A2, 2024.

\bibitem{deconinck2006computing}
B~Deconinck and JN~Kutz.
\newblock Computing spectra of linear operators using the {F}loquet--{F}ourier--{H}ill method.
\newblock {\em Journal of Computational Physics}, 219(1):296--321, 2006.

\bibitem{deconinck2011instability}
B~Deconinck and K~Oliveras.
\newblock The instability of periodic surface gravity waves.
\newblock {\em Journal of fluid mechanics}, 675:141--167, 2011.

\bibitem{deconinck2006transverse}
B~Deconinck, DE~Pelinovsky, and JD~Carter.
\newblock Transverse instabilities of deep-water solitary waves.
\newblock {\em Proceedings of the Royal Society A: Mathematical, Physical and Engineering Sciences}, 462(2071):2039--2061, 2006.

\bibitem{NIST:DLMF}
{\it NIST Digital Library of Mathematical Functions}.
\newblock \url{https://dlmf.nist.gov/}, Release 1.2.6 of 2026-03-15.
\newblock F.~W.~J. Olver, A.~B. {Olde Daalhuis}, D.~W. Lozier, B.~I. Schneider, R.~F. Boisvert, C.~W. Clark, B.~R. Miller, B.~V. Saunders, H.~S. Cohl, and M.~A. McClain, eds.

\bibitem{dyachenko1996analytical}
AI~Dyachenko, EA~Kuznetsov, MD~Spector, and VE~Zakharov.
\newblock Analytical description of the free surface dynamics of an ideal fluid (canonical formalism and conformal mapping).
\newblock {\em Physics Letters A}, 221(1-2):73--79, 1996.

\bibitem{dyachenko2019stokes}
SA~Dyachenko and VM~Hur.
\newblock Stokes waves with constant vorticity: I. numerical computation.
\newblock {\em Studies in Applied Mathematics}, 142(2):162--189, 2019.

\bibitem{Dyachenko2023Almost}
SA~Dyachenko, VM~Hur, and DA~Silantyev.
\newblock Almost extreme waves.
\newblock {\em Journal of Fluid Mechanics}, 955(A17), 2023.

\bibitem{dyachenko2016branch}
SA~Dyachenko, PM~Lushnikov, and AO~Korotkevich.
\newblock Branch cuts of {S}tokes wave on deep water. part i: numerical solution and {P}ad{\'e} approximation.
\newblock {\em Studies in Applied Mathematics}, 137(4):419--472, 2016.

\bibitem{dyachenko2026recurrent}
SA~Dyachenko, R~Marangell, and DE~Pelinovsky.
\newblock Recurrent bifurcations of stability spectra for steep stokes waves in a deep fluid.
\newblock {\em arXiv preprint arXiv:2604.12269}, 2026.

\bibitem{dyachenkoBifurc}
SA~Dyachenko and DE~Pelinovsky.
\newblock Bifurcations of unstable eigenvalues for stokes waves derived from conserved energy.
\newblock {\em Physica D: Nonlinear Phenomena}, 483:134925, 2025.

\bibitem{dyachenko2023canonical}
SA~Dyachenko and A~Semenova.
\newblock Canonical conformal variables based method for stability of {S}tokes waves.
\newblock {\em Studies in Applied Mathematics}, 150(3):705--715, 2023.

\bibitem{dyachenko2023quasiperiodic}
SA~Dyachenko and A~Semenova.
\newblock Quasiperiodic perturbations of {S}tokes waves: {S}econdary bifurcations and stability.
\newblock {\em Journal of Computational Physics}, 492:112411, 2023.

\bibitem{hur2023unstable}
VM~Hur and Z~Yang.
\newblock Unstable stokes waves.
\newblock {\em Archive for Rational Mechanics and Analysis}, 247(4):62, 2023.

\bibitem{kapitula2013spectral}
Todd Kapitula, Keith Promislow, et~al.
\newblock {\em Spectral and dynamical stability of nonlinear waves}, volume 457.
\newblock Springer, 2013.

\bibitem{keady_norbury_1978}
G~Keady and J~Norbury.
\newblock On the existence theory for irrotational water waves.
\newblock {\em Mathematical Proceedings of the Cambridge Philosophical Society}, 83(1):137–157, 1978.

\bibitem{korotkevich2023superharmonic}
AO~Korotkevich, PM~Lushnikov, A~Semenova, and SA~Dyachenko.
\newblock Superharmonic instability of {S}tokes waves.
\newblock {\em Studies in Applied Mathematics}, 150(1):119--134, 2023.

\bibitem{krasovskii1962theory}
YP~Krasovskii.
\newblock On the theory of steady-state waves of finite amplitude.
\newblock {\em USSR Computational Mathematics and Mathematical Physics}, 1(4):996--1018, 1962.

\bibitem{levi1925determination}
T~Levi-Civita.
\newblock {D{\'e}termination rigoureuse des ondes permanentes d'ampleur finie}.
\newblock {\em Mathematische Annalen}, 93(1):264--314, 1925.

\bibitem{longuet1978instabilities}
MS~Longuet-Higgins.
\newblock The instabilities of gravity waves of finite amplitude in deep water i. {S}uperharmonics.
\newblock {\em Proceedings of the Royal Society of London. A. Mathematical and Physical Sciences}, 360(1703):471--488, 1978.

\bibitem{longuet1984stability}
MS~Longuet-Higgins.
\newblock On the stability of steep gravity waves.
\newblock {\em Proceedings of the Royal Society of London. A. Mathematical and Physical Sciences}, 396(1811):269--280, 1984.

\bibitem{longuet1986bifurcation}
MS~Longuet-Higgins.
\newblock Bifurcation and instability in gravity waves.
\newblock {\em Proceedings of the Royal Society of London. A. Mathematical and Physical Sciences}, 403(1825):167--187, 1986.

\bibitem{longuet1977theory}
MS~Longuet-Higgins and MJH Fox.
\newblock Theory of the almost-highest wave: the inner solution.
\newblock {\em Journal of Fluid Mechanics}, 80(4):721--741, 1977.

\bibitem{longuet1978theory}
MS~Longuet-Higgins and MJH Fox.
\newblock Theory of the almost-highest wave. part 2. matching and analytic extension.
\newblock {\em Journal of Fluid Mechanics}, 85(4):769--786, 1978.

\bibitem{longuet1997crest}
MS~Longuet-Higgins and M~Tanaka.
\newblock On the crest instabilities of steep surface waves.
\newblock {\em Journal of Fluid Mechanics}, 336:51--68, 1997.

\bibitem{choi2020}
S~Murashige and W~Choi.
\newblock {\em Journal of Fluid Mechanics}, 885:A41, 2020.

\bibitem{nekrasov1921waves}
AI~Nekrasov.
\newblock {On waves of permanent type {I}}.
\newblock {\em Izv. Ivanovo-Voznesensk. Polite. Inst.}, 3:52--65, 1921.

\bibitem{nguyen2023proof}
HQ~Nguyen and WA~Strauss.
\newblock Proof of modulational instability of {S}tokes waves in deep water.
\newblock {\em Communications on Pure and Applied Mathematics}, 76(5):1035--1084, 2023.

\bibitem{oliveras2009stability}
K~Oliveras.
\newblock {\em Stability of periodic surface gravity water waves}.
\newblock PhD thesis, University of Washington, 2009.

\bibitem{paige1975solution}
CC~Paige and MA~Saunders.
\newblock Solution of sparse indefinite systems of linear equations.
\newblock {\em SIAM journal on numerical analysis}, 12(4):617--629, 1975.

\bibitem{plotnikov1982proof}
PI~Plotnikov.
\newblock Proof of the {S}tokes conjecture in the theory of surface waves.
\newblock {\em Dinamika Sploshn Sred}, 57:41, 1982.

\bibitem{plotnikov2002proof}
PI~Plotnikov.
\newblock A proof of the {S}tokes conjecture in the theory of surface waves.
\newblock {\em Studies in Applied Mathematics}, 108(2):217--244, 2002.

\bibitem{saffman1985superharmonic}
PG~Saffman.
\newblock The superharmonic instability of finite-amplitude water waves.
\newblock {\em Journal of Fluid Mechanics}, 159:169--174, 1985.

\bibitem{semenova2024Steady}
A~Semenova.
\newblock Steady water waves in finite depth ideal fluid.
\newblock {\em in preparation}.

\bibitem{stokes1847theory}
GG~Stokes.
\newblock On the theory of oscillatory waves.
\newblock {\em Trans. Cam. Philos. Soc.}, 8:441--455, 1847.

\bibitem{stokes1880supplement}
GG~Stokes.
\newblock Supplement to a paper on the theory of oscillatory waves.
\newblock {\em Mathematical and Physical Papers vol. 1}, pages 314--326, 1880.

\bibitem{struik1926determination}
DJ~Struik.
\newblock {D{\'e}termination rigoureuse des ondes irrotationelles p{\'e}riodiques dans un canal {\`a} profondeur finie}.
\newblock {\em Mathematische Annalen}, 95(1):595--634, 1926.

\bibitem{tanaka1983stability}
M~Tanaka.
\newblock The stability of steep gravity waves.
\newblock {\em Journal of the Physical Society of Japan}, 52(9):3047--3055, 1983.

\bibitem{tanaka1985stability}
M~Tanaka.
\newblock The stability of steep gravity waves. part 2.
\newblock {\em Journal of Fluid Mechanics}, 156:281--289, 1985.

\bibitem{tanveer1991singularities}
S~Tanveer.
\newblock {Singularities in water waves and {R}ayleigh--{T}aylor instability}.
\newblock {\em Proceedings of the Royal Society of London. Series A: Mathematical and Physical Sciences}, 435(1893):137--158, 1991.

\bibitem{toland1978existence}
JF~Toland.
\newblock On the existence of a wave of greatest height and {S}tokes’s conjecture.
\newblock {\em Proceedings of the Royal Society of London. A. Mathematical and Physical Sciences}, 363(1715):469--485, 1978.

\bibitem{trefethen1997numerical}
LN~Trefethen and D~Bau.
\newblock {\em Numerical linear algebra}.
\newblock SIAM, 1997.

\bibitem{vasan2013bernoulli}
V~Vasan and B~Deconinck.
\newblock {The Bernoulli boundary condition for traveling water waves}.
\newblock {\em Applied Mathematics Letters}, 26(4):515--519, 2013.

\bibitem{whitham1967non}
GB~Whitham.
\newblock Non-linear dispersion of water waves.
\newblock {\em Journal of Fluid Mechanics}, 27(2):399--412, 1967.

\bibitem{zakharov1968stability}
VE~Zakharov.
\newblock Stability of periodic waves of finite amplitude on the surface of a deep fluid.
\newblock {\em Journal of Applied Mechanics and Technical Physics}, 9(2):190--194, 1968.

\bibitem{zakharov1996dynamics}
VE~Zakharov, EA~Kuznetsov, and AI~Dyachenko.
\newblock Dynamics of free surface of an ideal fluid without gravity and surface tension.
\newblock {\em Fizika plasmy}, 22:916--928, 1996.

\bibitem{zufiria1986superharmonic}
JA~Zufiria and PG~Saffman.
\newblock The superharmonic instability of finite-amplitude surface waves on water of finite depth.
\newblock {\em Studies in Applied Mathematics}, 74(3):259--266, 1986.

\end{thebibliography}

\end{document}